\documentclass[oneside]{amsart}
\pdfoutput=1
\usepackage{microtype}
\usepackage{amsmath}
\usepackage{amsfonts}
\usepackage{amsthm}
\usepackage{amssymb}
\usepackage[hypertexnames=false]{hyperref}
\usepackage{amscd}
\usepackage{color}
\usepackage{enumerate}
\usepackage{xypic}
\usepackage{tikz}
\usepackage{tikz-cd}
\usetikzlibrary{arrows,automata,calc}
\def\centerarc[#1](#2)(#3:#4:#5)% Syntax: [draw options] (center) (initial angle:final angle:radius)
    { \draw[#1] ($(#2)+({#5*cos(#3)},{#5*sin(#3)})$) arc (#3:#4:#5); }

\usepackage{colortbl}
\usepackage[normalem]{ulem}
\usepackage{multirow}
\usepackage{makecell}
\usepackage{enumitem}
\usepackage{extarrows}
\usepackage{caption}
\usepackage{subcaption}

\usepackage{booktabs}
\usepackage{todonotes}

\usepackage{dsfont}

\makeatletter
\def\l@subsection{\@tocline{2}{0pt}{2.5pc}{5pc}{}}
\makeatother

\newcommand{\Art}{\mathbf{Art}}

\newcommand{\TT}{\mathbb{T}}

\newcommand{\ZZ}{\mathbb{Z}}
\newcommand{\KK}{\Bbbk}

\newcommand{\RR}{\mathbb{R}}
\newcommand{\GG}{\mathcal{G}}
\newcommand{\DD}{\mathbb{D}}

\newcommand{\QQ}{\mathbb{Q}}
\newcommand{\NN}{\mathbb{N}}
\newcommand{\CO}{\mathcal{O}}
\newcommand{\C}{\mathcal{C}}
\newcommand{\K}{\mathcal{K}}

\newcommand{\V}{\mathcal{V}}
\newcommand{\W}{\mathcal{W}}
\newcommand{\Q}{\mathcal{Q}}

\newcommand{\cB}{\mathcal{B}}

\newcommand{\cX}{\mathcal{X}}

\newcommand{\bu}{\mathbf{u}}
\newcommand{\bv}{\mathbf{v}}

\newcommand{\bt}{\mathbf{t}}
\newcommand{\bs}{\mathbf{s}}

\newcommand{\Aff}{\mathbb{A}}
\newcommand{\mfm}{\mathfrak{m}}
\newcommand{\compat}{\mathfrak{S}}

\newcommand{\mycat}{\mathcal{C}}
\newcommand{\bF}{\mathbf{F}}

\newcommand{\Set}{\mathbf{Set}}

\newcommand{\SP}{\mathrm{sp}}
\newcommand{\op}{\mathrm{op}}
\DeclareMathOperator{\LHilb}{Hilb}
\DeclareMathOperator{\Def}{Def}
\newcommand{\Hilb}{\mathcal{H}}
\newcommand{\U}{\mathcal{U}}
\newcommand{\A}{\mathcal{A}}
\newcommand{\B}{\mathcal{B}}
\newcommand{\I}{\mathcal{I}}

\newcommand{\bsg}{{\boldsymbol g}}

\newcommand{\bz}{{\mathbf{z}}}
\newcommand{\by}{{\mathbf{y}}}

\newcommand{\univ}{\mathrm{univ}}

\newcommand{\cA}{\mathcal{A}}
\newcommand{\cS}{\mathcal{S}}

\newcommand{\modA}{\operatorname{mod}A}

\newcommand{\prim}{\mathrm{prim}}
\DeclareMathOperator{\Frac}{Frac}
\DeclareMathOperator{\add}{add}
\DeclareMathOperator{\Tor}{Tor}

\DeclareMathOperator{\rad}{rad}
\DeclareMathOperator{\base}{base}
\DeclareMathOperator{\Star}{star}
\DeclareMathOperator{\link}{link}

\DeclareMathOperator{\Image}{Image}

\DeclareMathOperator{\spec}{Spec}
\DeclareMathOperator{\conv}{conv}
\DeclareMathOperator{\rank}{rank}

\DeclareMathOperator{\Hom}{Hom}
\DeclareMathOperator{\End}{End}

\DeclareMathOperator{\Der}{Der}
\DeclareMathOperator{\Proj}{Proj}
\DeclareMathOperator{\proj}{proj}

\DeclareMathOperator{\Mod}{mod}

\newtheorem*{thm*}{Theorem}
\newtheorem{thm}[equation]{Theorem}
\newtheorem{prop}[equation]{Proposition}
\newtheorem{lemma}[equation]{Lemma}
\newtheorem{cor}[equation]{Corollary}

\theoremstyle{definition}

\newtheorem{defn}[equation]{Definition}

\newtheorem{rem}[equation]{Remark}
\newtheorem{notation}[equation]{Notation}

\newtheorem{oldex}[equation]{Example}

\newenvironment{ex}
  {\pushQED{\qed}
  \oldex}
  {\popQED\endoldex}

\numberwithin{equation}{subsection}

\newcolumntype{g}{>{\columncolor{yellow}}c}
\title[Comm. counterparts for $\tau$-tilting finite algebras]{Cluster-like Commutative Counterparts for $\tau$-Tilting Finite Algebras}

\author{Nathan Ilten}
\address{Department of Mathematics, Simon Fraser University,
8888 University Drive, Burnaby BC V5A1S6, Canada}
\email{\href{mailto:nilten@sfu.ca}{nilten@sfu.ca}}

\author{Alfredo N\'ajera Ch\'avez}
\address{Instituto de Matem\'aticas, Universidad Nacional Aut\'onoma de M\'exico,
Le\'on 2, altos, Oaxaca de Ju\'arez, Centro Hist\'orico, 68000 Oaxaca, Mexico}
\email{\href{mailto:najera@im.unam.mx}{najera@im.unam.mx}}

\author{Hipolito Treffinger }
\address{Departamento de Matemática, Facultad de Ciencias Exactas y Naturales,
Universidad de Buenos Aires, and IMAS-CONICET, Pabellon I – Ciudad
Universitaria, Buenos Aires, 1428, Argentina}
\email{\href{mailto:htreffinger@dm.uba.ar}{htreffinger@dm.uba.ar}}

\begin{document}

\begin{abstract}
	Using tools from deformation theory, we associate to any $\tau$-tilting finite algebra $A$ a morphism of commutative algebras $\B(A)\to\cS(A)$ called the \emph{universal compatible algebra}. A basis for $\cS(A)$ over $\cB(A)$ is given by isomorphism classes of $\tau$-rigid pairs of $A$. In the case of a path algebra $A=\KK Q$ for a finite Dynkin quiver $Q$, this construction recovers the inclusion of the ring of universal coefficients in the cluster algebra with universal coefficients of type $Q$. We show that $\cS(A)$ possesses many desirable properties: it satisfies the Laurent phenomenon,  and under additional hypotheses, is a Gorenstein integral domain. When $A$ is locally representation directed (LRD), the universal compatible algebra possesses a canonical toric specialization. Moreover, the universal compatible algebra encodes simultaneously the Auslander-Reiten theory for all basic LRD algebras $A'$ whose indecomposable $\tau$-rigid pairs are in an $E$-invariant preserving bijection with those of $A$. Motivated by this observation, given an LRD algebra $A$ along with some additional data, we construct a category we call the \emph{pseudo cluster category}. When $A=\KK Q$ for $Q$ a finite Dynkin quiver, this construction recovers the classical cluster category, and suggests how cluster tilting might extend beyond the cluster setting.  
\end{abstract}
\maketitle

\tableofcontents

\section{Introduction}
\subsection{Background and motivation}
Let $A$ be a finite-dimensional algebra over an algebraically closed field $\KK$ of characteristic zero. The category $K^{[-1,0]}(\proj A)$ is the category whose objects are complexes of finite-dimensional projective (right) $A$-modules concentrated in degrees $0$ and $-1$; morphisms are given by maps of complexes up to homotopy. See \cite{tau-tilting,hipolito-survey} and \S\ref{sec:twoterm} for details. This category is a natural setting to study the category $\Mod A$ of right finite-dimensional $A$-modules, since $\Mod A$ arises as a quotient of $K^{[-1,0]}(\proj A)$, and the latter category has many desirable properties. In particular, it is is an extriangulated category, that is, it shares many characteristics of exact or triangulated categories, as well as being hereditary. Of special interest to us will be the \emph{presilting} objects of $K^{[-1,0]}(\proj A)$, that is, those objects $T$ with $\Hom(T,T[1])=0$, cf.~Definition~\ref{defn:presilting}.

Given a quiver $Q$ of Dynkin type and a base field $\KK$, there are two related algebraic objects one can construct. On the one hand, one may consider the path algebra $\KK Q$, an associative (but in general non-commutative) finite dimensional $\KK$-algebra, see \S\ref{sec:repintro}.
On the other hand, the quiver $Q$ also gives rise to a \emph{cluster algebra} $\cA(Q)$, a special type of integral domain over $\KK$ endowed with a combinatorial structure, see \cite{fzi} and \S\ref{sec:clusterintro}. Remarkably, these two algebras are intricately related. In particular, one has the following\footnote{Originally, a basis of $\cA(Q)$ was given in terms of the exceptional objects of the so-called cluster category of $\KK Q$ \cite{caldero-keller}. However, these exceptional objects correspond to the presilting objects of $K^{[-1,0]}(\proj \KK Q)$, see \cite{tau-tilting}.}
\cite[Corollary 3]{caldero-keller}:
\begin{enumerate}
	\item The cluster algebra $\cA(Q)$ has a distinguished finite set of $\KK$-algebra generators called cluster variables. These  are in bijection with isomorphism classes of indecomposable presilting objects in $K^{[-1,0]}(\proj \KK Q)$.
	\item The above bijection induces a $\KK$-basis of $\cA(Q)$ whose elements correspond to 
	isomorphism classes of presilting objects in $K^{[-1,0]}(\proj \KK Q)$.
\end{enumerate}
For more details, and further connections between the structure of $\KK Q$ and $\cA(Q)$, see e.g.~\cite{cluster_cats,clusters_reps,clusters_derived_cats}.

Consider more generally a finite-dimensional basic associative $\KK$-algebra $A$ such that there are only finitely many isomorphism classes of indecomposable presilting objects in $K^{[-1,0]}(\proj A)$; such an algebra is called \emph{$\tau$-tilting finite}. Can we find a commutative algebra $\cS(A)$ such that $A$ and $\cS(A)$ have a similar relationship as $\KK Q$ and $\cA(Q)$ above? The purpose of this paper is to give one potential answer to this question. In fact, our construction shares many more properties with cluster algebras that we will discuss in \S\ref{sec:introprop}.
See \S\ref{sec:related} below for a discussion of some alternative approaches that focuses on different aspects of the relationship between $\KK Q$ and $\cA(Q)$.

\subsection{Our construction}
In \cite{complex}, Demonet, Iyama, and Jasso introduce an abstract simplicial complex $\Delta(A)$ whose set of vertices $\V$ consists of the isomorphism classes of indecomposable presilting complexes, i.e.~indecomposable presilting objects of  $K^{[-1,0]}(\proj A)$. Faces of $\Delta(A)$ consist of collections of such presilting complexes whose direct sums remain presilting, see \S\ref{sec:twoterm} for details. We will call the complex $\Delta(A)$ the \emph{$\tau$-tilting complex of $A$}. This complex is always a flag complex that is homeomorphic to a sphere, see \S\ref{sec:sr} for an explanation of this terminology.
In the case of a Dynkin quiver $Q$, $\Delta(\KK Q)$ agrees with the \emph{cluster complex} of $\cA(Q)$, cf.~\cite{ysystems,fzii} (see also Theorem~\ref{thm:cluster-tilted-complex}). 

A natural candidate for the desired commutative algebra $\cS=\cS(A)$ is the Stanley-Reisner ring $S_{\Delta(A)}$ of $\Delta(A)$, see \S\ref{sec:sr}. By construction, this ring is the quotient of a polynomial ring $\KK[\bz]=\KK[\bz_v\ |\ v\in\V]$ with one variable for each indecomposable silting object, and the ring $S_{\Delta(A)}$ has a basis whose elements correspond to isomorphism classes of presilting objects of $K^{[-1,0]}(\proj A)$. However, $S_{\Delta(A)}$ is essentially never an integral domain. In particular, in the case of a Dynkin quiver $Q$, $S_{\Delta(\KK Q)}$ does not agree with $\cA(Q)$.

In our previous work \cite{clusterdef}, we showed that $\cA(Q)$ arises as a deformation of $S_{\Delta(\KK Q)}$. Thus, it seems reasonable to construct $\cS(A)$ as a deformation of $S_{\Delta(A)}$ as well. To do this, we need some way of choosing the ``correct'' directions in which to deform $S_{\Delta(A)}$. In \cite{clusterdef}, we found the correct deformation directions of $S_{\Delta(\KK Q)}$ by adding extra ``frozen'' variables $y_1,\ldots,y_k$ to the cluster algebra, determining a natural multigrading on the cluster and frozen variables for which the resulting cluster algebra is homogeneous, and then only considering deformation directions of $S_{\Delta(\KK Q)}[y_1,\ldots,y_k]$ that are also homogeneous with respect to this multigrading. It is not immediately clear how to generalize this.

In the present paper, we take a slightly different approach. We define a symmetric integral-valued pairing $\phi_A$ on $\V$ by setting
\begin{equation}\label{eqn:phiA}
	\phi_A(X,Y)=\dim_\KK \Hom(X,Y[1])+\dim_\KK \Hom(Y,X[1])
\end{equation}
for indecomposable presilting complexes $X$ and $Y$, see \S\ref{sec:twoterm} and \eqref{eqn:phiA2}.
This agrees with the generalized $E$-invariant of \cite[\S5]{tau-tilting}, see Remark~\ref{rem:E}.  When $A=\KK Q$ for a Dynkin quiver $Q$, $\phi_A$ agrees with the so-called compatibility degree of \cite[\S 3.1]{ysystems} under the identification of $\Delta(A)$ with the cluster complex, see Theorem~\ref{thm:cluster-tilted-complex}.

The pairing $\phi_A$ determines a system of inequalities on $\ZZ^\V$, and we call first-order deformations of $S_{\Delta(A)}$ whose $\ZZ^\V$-multidegrees satisfy these inequalities \emph{compatible deformations}, see \S\ref{sec:pairings}, \S\ref{sec:t1}, and \S\ref{sec:compat}. 
By considering the universal deformation of the canonical presentation $\KK[\bz]\to\cS_{\Delta(A)}$, restricted to the compatible deformation directions, we obtain a $\ZZ^\V$-graded $\KK$-algebra $\cB$ and a quotient algebra $\cS$ of $\cB[\bz]$ with $\cS$ a free $\cB$-module, and $\cS \otimes_\cB \KK=S_{\Delta(A)}$. Here, $\KK$ is the quotient of $\cB$ by its homogeneous maximal ideal.
See \S\ref{sec:universal} for the precise construction.
We note that $\cB$ comes with a canonical presentation as a $\KK$-algebra, so $\cS$ does as well; see \S\ref{sec:canonical}.

With $\cB(A)=\cB$ and $\cS(A)=\cS$, it is this homomorphism $\cB(A)\to \cS(A)$ that we claim should be viewed as the universal commutative counterpart of the associated algebra $A$.\footnote{See Theorem~\ref{thm:functorial} for the universal property satisfied by $\cB(A)\to \cS(A)$.}
We call this the \emph{universal compatible algebra} associated to $A$.

To begin with, the universal compatible algebra does recover $\cA(Q)$ in the Dynkin case:
\begin{thm}[Theorem~\ref{thm:clustercase} combined with Theorem~\ref{thm:cluster-tilted-complex}]\label{thm:introcluster}
Let $Q$ be a quiver of Dynkin type with no component of type $A_1$. Then $\cS(\KK Q)$ may be identified with the cluster algebra of type $Q$ with universal coefficients, $\cB(\KK Q)$ with the polynomial ring over $\KK$ generated by the universal coefficients, and $\cB(\KK Q)\to \cS(\KK Q)$ with the natural structure homomorphism. In particular, the cluster algebra $\cA(Q)$ may be obtained from $\cS(\KK Q)$ by setting all deformation parameters equal to $1$.
\end{thm}
\noindent In fact, a similar statement also holds true in the non-simply-laced cluster case. See \S\ref{sec:clusterrecover} and Theorem~\ref{thm:clustercase} for details on cluster algebras with universal coefficients and the precise version of the above theorem.  Theorems~\ref{thm:introcluster} and \ref{thm:clustercase} are already interesting purely in the context of cluster algebras, as they give a new and natural construction of cluster algebras with universal coefficients, and show how to recover a cluster algebra of finite cluster type solely from the cluster complex and the information of the compatibility degree. Moreover, the hypothesis that there is no $A_1$ component can be dropped after a slight modification of the construction, see Remark~\ref{rem:a1}.

\subsection{Properties of the universal compatible algebra}\label{sec:introprop}
Apart from the above fact that $\cB(A)\to \cS(A)$ recovers the cluster algebra with universal coefficients in the Dynkin case, why is $\cB(A)\to \cS(A)$ a convincing commutative counterpart to a $\tau$-tilting finite algebra $A$? 
We first have the following key property:
\begin{thm}[See Corollary~\ref{cor:SAprop}]
Let $A$ be a $\tau$-tilting finite algebra.  Then as a $\cB(A)$-module,  $\cS(A)$ has a basis whose elements are naturally in bijection with isomorphism classes of presilting complexes.
\end{thm}

In general, $\cB(A)$ need not be a polynomial ring as in the cluster case, see Example~\ref{ex:preprojective_A2_family}. However, we give straightforward sufficient conditions on the $\tau$-tilting complex $\Delta(A)$ guaranteeing that $\cB(A)$ will indeed be a polynomial ring, see  Remark~\ref{rem:unobstructed}. These conditions hold in a large number of interesting examples; in particular we will show in future work that they are satisfied for Nakayama algebras with $n$ distinct isomorphism classes of indecomposable projective modules, at most one of which has length larger than $n-1$ \cite{paper2}.
We show in Theorem~\ref{thm:gor} that if $\cB(A)$ is a polynomial ring, then $\cS(A)$ is Gorenstein, generalizing \cite[Corollary 5.2.13]{clusterdef} from the cluster case.

The second key property we desired is for $\cS(A)$ to be an integral domain. We do not know if this is true in general, but can prove that at least if
$\cB(A)$ has trivial nilradical, then $\cS(A)$ does as well (Theorem~\ref{thm:reduced}). 

One of the striking features of cluster algebras is that they satisfy the Laurent phenomenon: all cluster variables turn out to be Laurent polynomials in an ``initial'' set of algebraically independent cluster variables. It turns out that our rings $\cS(A)$ satisfy a similar property.
\begin{thm}[See Corollary~\ref{cor:SAprop}]
	Let $A$ be a $\tau$-tilting finite algebra. Then $\cS(A)$ satisfies the Laurent phenomenon in the sense of Definition~\ref{defn:laurent}.
\end{thm}

Our strongest results come when every indecomposable object of $K^{[-1,0]}(\proj A)$ is presilting; this is equivalent to $A$ being \emph{locally representation directed (LRD)}, see Definition~\ref{defn:lrd} and the following discussion. In this case, we can show the following:
\begin{thm}[See Corollary~\ref{cor:domain}]
	Let $A$ be a locally representation directed algebra. Suppose that $\cB(A)$ is an integral domain. Then $\cS(A)$ is also an integral domain.
\end{thm}

Another striking feature of cluster algebras is a bijection between maximal faces of the cluster complex and certain toric specializations of the (spectrum of the) cluster algebra. This bijection has lead us to investigate 
toric specializations of $\spec (\cS(A))$. As a starting point, we give a combinatorial characterization of toric specializations of $\spec (\cS(A))\to \spec \B(A)$, see Definition~\ref{defn:toric}, Theorem~\ref{thm:toric}, and Remark~\ref{rem:inversetoric}. 
	
We then show:
\begin{thm}[See Theorem~\ref{thm:toricdegen}]\label{thm:toricdegenintro}
	Let $A$ be a locally representation directed algebra. Then there is a canonical toric specialization $X_A$ of $\spec(\cS(A))$. 
\end{thm}
\noindent This canonical toric specialization $X_A$ of $\spec(\cS(A))$ is related to the toric variety $X(\Sigma_A)$ associated to the so-called $g$-fan $\Sigma_A$ of $A$: the variety $X(\Sigma_A)$ is obtained as a torus quotient of the toric variety $X_A^\vee$ ``dual'' to $X_A$, see Remark~\ref{rem:gpolytope}.

\subsection{Connections with Auslander-Reiten theory}
Recall that for a finite dimensional algebra $A$, the category $\Mod A$ comes with some distinguished short exact sequences called Auslander-Reiten sequences, or \emph{almost-split} sequences; these sequences encode much of the structure of $\Mod A$, see e.g.~\cite[IV]{ASS}.
In the extriangulated category $K^{[-1,0]}(\proj A)$, a similar role is played by the so-called \emph{almost-split conflations}, see \S\ref{sec:conflations} and \S\ref{sec:almost-split} and the references there. Piecing together the almost-split sequences (respectively almost-split conflations), one obtains the  \emph{Auslander-Reiten quiver} of $\Mod A$ (respectively $K^{[-1,0]} (\proj A)$), see \S\ref{sec:pseudo}.

For an LRD algebra $A$, to any almost-split conflation $\eta$ in $K^{[-1,0]}(\proj A)$ we can associate a vector $\deg_\V(\eta)\in\ZZ^\V$, see Definition~\ref{defn:degeta}. It turns out that when $\eta$ is a \emph{mutation conflation} (cf. Definition~\ref{defn:almostsplit}), the vector $\deg_\V (\eta)$ is the multidegree of one of the compatible deformations used to construct $\cS(A)$, see Theorem~\ref{thm:t1conflation}. Moreover, the set of torus weights of the canonical toric specialization $X_A$ of $\spec( \cS(A))$ from Theorem~\ref{thm:toricdegenintro} include the vectors $\deg_\V(\eta)$ as $\eta$ ranges over all almost-split conflations. Thus, the universal compatible algebra $\cS(A)$ ``sees'' the Auslander-Reiten theory of $A$.

The universal compatible algebra for $A$ does not depend on $A$ directly, but rather only on the $\tau$-tilting complex $\Delta(A)$ and the pairing $\phi_A$. It is thus possible for multiple $\tau$-tilting finite algebras to have the same universal compatible algebra $\cB\to\cS$. For instance, starting with $A=\KK Q$ for a Dynkin quiver, all the algebras obtained via cluster-tilting have the same universal compatible algebra (Remark~\ref{rem:cluster-tilted}).

It thus becomes interesting to fix a simplicial complex $\Delta$ on some vertex set $\V$, and a pairing $\phi:\V\times \V\to \ZZ_{\geq 0}$, and to ask for all LRD algebras $A$ 
such that $(\Delta(A),\phi_A)$ may be identified with $(\Delta,\phi)$. The natural notion we use here is that of a $\phi$-labeled algebra, see \S\ref{sec:pseudo} and Definition~\ref{defn:labeled} for a precise definition.

\begin{thm}[See Theorem~\ref{thm:pseudo}]
	Up to isomorphism and taking opposites, every $\phi$-labeled connected basic LRD algebra $A$ can be recovered from the associated toric specialization $X_A$ of $\spec \cS$.
\end{thm}
\noindent One may interpret this result as saying that the universal compatible algebra $\cB\to \cS$ contains simultaneously the Auslander-Reiten theory of \emph{all} $\phi$-labeled algebras.

With $\phi$ as above, how precisely are two $\phi$-labeled algebras $A$ and $A'$ related? In the case of cluster-tilted algebras $A$ and $A'$, the answer is given by the \emph{cluster category} $\C$ (see \S\ref{sec:cluster-tilted}): $A$ and $A'$ both arise as (opposites of) endomorphism algebras of so-called basic cluster-tilting objects in $\C$. In Theorem~\ref{thm:pseudocluster}, we generalize this beyond the cluster setting: given a choice of a maximal subset $\Omega$ of compatible deformations satisfying a certain property, we construct a category $\C_\Omega$ that we call a \emph{pseudo cluster category} and identify distinguished objects $T$ in $\C_\Omega$ that we call basic cluster-tilting. Then (the opposites of) the endomorphism algebras of such $T$ are $\phi$-labeled algebras, and every $\phi$-labeled basic LRD algebra with the property that all almost-split conflations are mutation conflations arises in this way. See Example~\ref{ex:introex} for a simple example of such a pseudo cluster category.

\subsection{Methodology, structure, and audience}
As noted above, our construction of the homomorphism $\cB(A)\to\cS(A)$ does not depend directly on the algebra $A$, but only on a simplicial complex $\Delta$ (satisfying some desirable properties) and a pairing $\phi$ on its set of vertices. We begin in this level of generality in \S\ref{sec:compatible}. We recall basics on simplicial complexes and Stanley Reisner rings (\S\ref{sec:sr}), introduce compatibility pairings (\S\ref{sec:pairings}), and briefly recall details on first order deformations for Stanley-Reisner rings (\S\ref{sec:t1}). The main new contributions of \S\ref{sec:compatible} are found in \S\ref{sec:compat}, where we give a precise description of compatible first order deformations of $S_\Delta$, when $\Delta$ is a flag complex that is also a sphere.

In \S\ref{sec:universal}, we continue in the general setting, with $\Delta$ any flag simplicial complex that is a sphere, and $\phi$ a pairing on its set of vertices. This section describes the universal compatible algebra $\cB\to \cS$ from a number of perspectives.
We give a functorial description (\S\ref{sec:functor}), relate this to a homogenized version (\S\ref{sec:homog}) using Gr\"obner bases (\S\ref{sec:grob}), and relate both of these to the universal family of a certain multigraded Hilbert scheme (\S\ref{sec:hilbert}).
For considerations later related to toric specializations, we actually are forced to also consider a second family of algebras, but show in \S\ref{sec:cchanges} that it can be obtained from $\cB\to \cS$ by acting via certain changes of coordinates.
In \S\ref{sec:unobstructed} we discuss criteria for $\cB$ to be a polynomial ring, and then show in \S\ref{sec:explicit} how the universal compatible algebra can be computed explicitly using standard methods from deformation theory.

We derive some properties of the universal compatible algebra $\cB\to \cS$ in \S\ref{sec:properties}: the base $\cB$ has a canonical presentation (\S\ref{sec:canonical}), 
$\cS$ satisfies a Laurent phenomenon-like property (\S\ref{sec:laurent}), $\cS$ has trivial nilradical if $\cB$ does (\S\ref{sec:reduced}), and $\cS$ is Gorenstein if $\cB$ is a polynomial ring (\S\ref{sec:gorenstein}). In fact, these latter three properties hold not only for the universal compatible algebra, but for any algebra parametrized by the functor $\bF_\phi$ of \S\ref{sec:functor} represented by $\cB\to\cS$. Additionally, we discuss toric specializations in this setting in \S\ref{sec:toric} and \S\ref{sec:toricconsequences}.

After dealing with the general construction and properties of universal compatible algebras, we turn our attention in \S\ref{sec:cluster} to the cluster situation. We briefly recall necessary notions about cluster algebras in \S\ref{sec:clusterintro} and \S\ref{sec:finitetype}, and discuss universal coefficients in \S\ref{sec:uc}.
In \S\ref{sec:clusterrecover}, we give the first interesting example of our universal compatible algebra construction, applying it to the cluster complex $\Delta$ of a cluster algebra of finite cluster type with $\phi$ the pairing given by compatibility degree. Our main result here is that this precisely recovers the cluster algebra with universal coefficients.

For the remainder of the paper, we focus on universal compatible algebras in the setting of representation theory of finite dimensional algebras. We recall various facts in this setting throughout \S\ref{sec:rep}. In \S\ref{sec:repintro} we discuss some basic notions from representation theory. We introduce the category $K^{[-1,0]}(\proj A)$ in \S\ref{sec:twoterm}; at this point, we have covered enough to be able to define the universal compatible algebra $\B(A)\to\cS(A)$ associated to a $\tau$-tilting finite algebra $A$. We cover conflations and almost-split conflations in \S\ref{sec:conflations} and \S\ref{sec:almost-split}, further discuss connections between $K^{[-1,0]}(\proj A)$ and $\Mod A$ in \S\ref{sec:modA}, and then recall facts about cluster-tilted algebras in
\S\ref{sec:cluster-tilted}.

Finally, in \S\ref{sec:AR} we fully explore the connections between the universal compatible algebra, Auslander-Reiten theory, and toric specializations.
In \S\ref{sec:stronglycompatible} we show how almost-split conflations in $K^{[-1,0]}(\proj A)$ are related to compatible deformations. In \S\ref{sec:canonicaldegen}, we use this and our earlier discussion of toric specializations to construct the canonical toric specialization $X_A$ of $\spec (\cS(A))$ associated to an LRD algebra $A$. We then show in \S\ref{sec:prescriptive} how, at least for representation directed algebras, the canonical toric specialization $X_A$ actually determines the pairing $\phi_A$ in a straightforward and explicit way.

In the remaining two subsections (\S\ref{sec:pseudo} and \S\ref{sec:pseudocluster}), instead of focusing on a single $\tau$-tilting finite algebra $A$, we simply fix a flag simplicial complex $\Delta$ that is a sphere, and a pairing $\phi$ on its set of vertices; this gives rise to a universal compatible algebra $\B_\phi\to\cS_\phi$. In \S\ref{sec:pseudo}, we define the notion of $\phi$-labeled algebras (i.e. algebras $A$ such that $(\Delta(A),\phi_A)$ may be identified with $(\Delta,\phi)$), and show how they may be recovered from toric specializations of $\spec (\cS_\phi)$. Finally, in \S\ref{sec:pseudocluster}, we define pseudo cluster categories and show how they generalize properties of cluster categories of finite cluster type to the setting of LRD algebras that are not necessarily cluster-tilted.

As is apparent from the above discussion, this paper draws on material from several areas: representation theory of finite-dimensional algebras, the theory of cluster algebras, and algebraic geometry. Similarly, we anticipate that this paper may be of interest to three different groups of mathematicians: representation theorists, experts on cluster algebras, and algebraic geometers. To aid the reader not versed in all three of the aforementioned areas, we offer some small guidance here.

\emph{Representation theory of finite-dimensional algebras}.
The reader only interested in the general universal compatible algebra construction (\S\ref{sec:universal}) and its properties (\S\ref{sec:properties}) requires no background in representation theory of finite-dimensional algebras. However, the main point of this paper is an application of ideas from algebraic geometry to the representation theory of finite-dimensional algebras. As such, we recommend that the reader looking for additional background on the representation theory of finite-dimensional algebras consults \cite[I-IV]{ASS} or \cite{schiffler}.

\emph{Cluster algebras}. Cluster algebras provide the primary motivation for our construction of the universal compatible algebra, and we view Theorem~\ref{thm:introcluster} as a significant result in the theory of cluster algebras. That being said, the remaining main results of the paper do not use cluster algebras at all, and the reader only interested in the representation theory of finite-dimensional algebras may simply choose to ignore \S\ref{sec:cluster}, \S\ref{sec:cluster-tilted}, and subsequent remarks about cluster algebras. On the other hand, the reader with no background in cluster algebras who wishes to understand \S\ref{sec:cluster} is recommended to read sections 2.4, 2.5, and 4.1 of our previous work \cite{clusterdef} for a quick introduction to the necessary concepts.

\emph{Algebraic geometry}. Wherever possible in the paper, we have attempted to use algebraic (as opposed to algebro-geometric) language. For a number of the proofs (e.g.~in \S\ref{sec:universal} and \S\ref{sec:properties}) we have used language from algebraic geometry since it streamlines arguments, but most of the statements being proven are stated with little or no terminology from algebraic geometry. 

We conclude this introduction with an example (\S\ref{sec:ex}), a brief discussion of related work (\S\ref{sec:related}), and some notation and conventions that are used throughout the paper (\S\ref{sec:notation}).

\subsection{An example}\label{sec:ex}
We illustrate the main results and constructions of the paper with a simple non-cluster example: the linearly oriented path algebra of type $A_3$, modulo the square of its radical.
\begin{figure}
	\[
\begin{tikzcd}[ampersand replacement=\&,
	execute at end picture={
	 \centerarc[gray,densely dashed](\tikzcdmatrixname-1-2)(180:0:.4)
 }]
	1 \& 2 \& 3 \& {xy=0}
	\arrow["x", from=1-1, to=1-2]
	\arrow["y", from=1-2, to=1-3]
\end{tikzcd}
	\]
	\caption{Quiver for Example~\ref{ex:introex}}\label{fig:introex}
\end{figure}
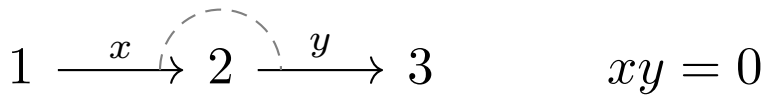
\begin{figure}
	\[
\begin{tikzcd}[ampersand replacement=\&]
	\& {P_2} \&\& {P_3[1]} \&\&  \& \\
	{P_3} \&\& {(P_3\to P_2)} \&\& {(P_2\to P_1)} \&\& {P_1[1]} \\
	\&\&\& {P_1} \&\& {P_2[1]}\\
	\arrow["\bu_2",dotted, no head, from=1-2, to=1-4]
	\arrow[from=1-2, to=2-3]
	\arrow["\bu_3",dotted, no head, from=3-4, to=3-6]
	\arrow[from=1-4, to=2-5]
	\arrow[from=3-6, to=2-7]
	\arrow[from=2-1, to=1-2]
	\arrow["\bu_1",dotted, no head, from=2-1, to=2-3]
	\arrow[from=2-3, to=1-4]
	\arrow["\bu_5",dotted, no head, from=2-3, to=2-5]
	\arrow[from=2-3, to=3-4]
	\arrow[from=2-5, to=3-6]
	\arrow["\bu_4",dotted, no head, from=2-5, to=2-7]
	\arrow[from=3-4, to=2-5]
\end{tikzcd}
\]
	\caption{Auslander-Reiten quiver for Example~\ref{ex:introex}}\label{fig:introex2}
\end{figure}
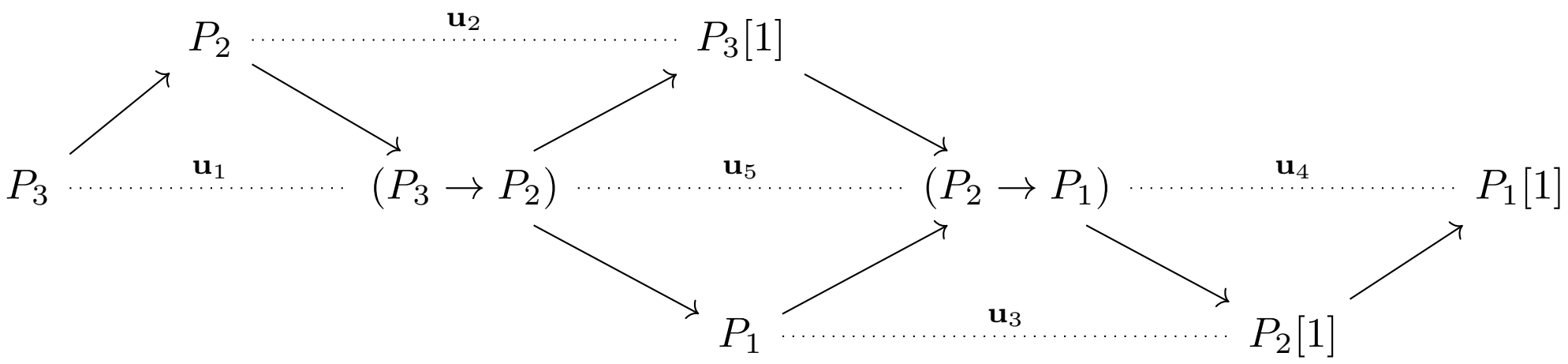
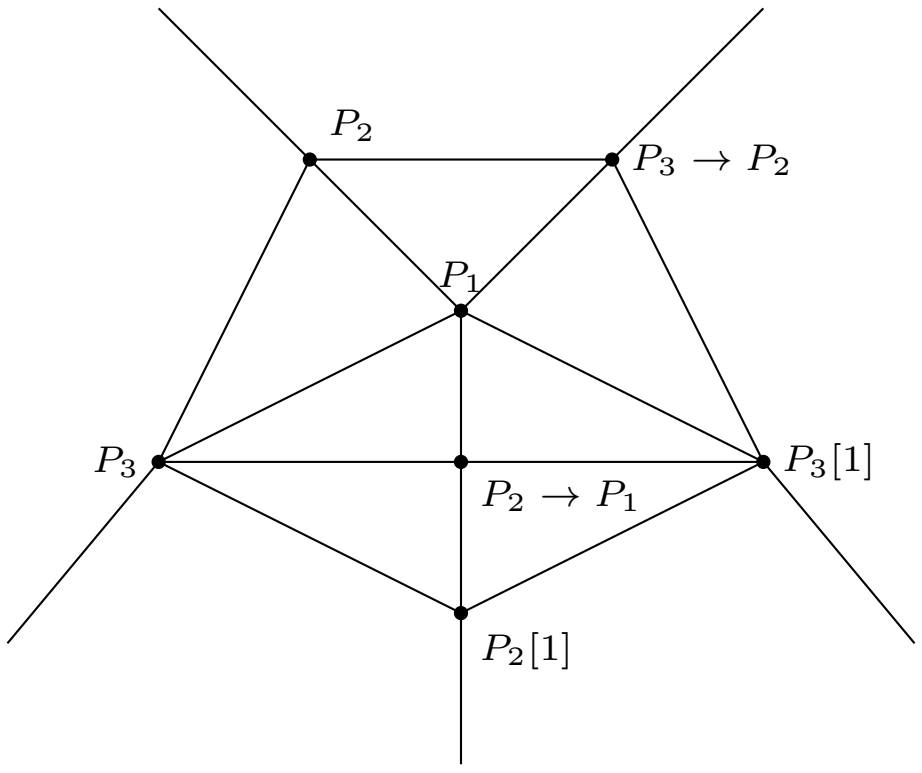
\begin{figure}
\begin{tikzpicture}[scale=2]
	\draw (-.5,1) -- (-1,1.5);
	\draw (.5,1) -- (1,1.5);
	\draw (-1,0) -- (1,0);
	\draw (0,.5) -- (0,-.5);
	\draw (-1,0) -- (-1.5,-.6);
	\draw (1,0) -- (1.5,-.6);
	\draw (-1,0) -- (0,-.5) -- (1,0);
	\draw (0,-.5) -- (0,-1);
		\draw (-.5,1) -- (.5,1) -- (0,.5) -- (-.5,1);
		\draw (-.5,1) -- (-1,0) -- (0,.5) -- (1,0) -- (.5,1);
		\draw[fill] (-.5,1) circle [radius=0.02] node[above right] {\scriptsize$P_2$}; 
		\draw[fill] (.5,1) circle [radius=0.02] node[right] {\scriptsize$P_3\to P_2$}; 
		\draw[fill] (0,.5) circle [radius=0.02] node[above] {\scriptsize $P_1$}; 
		\draw[fill] (-1,0) circle [radius=0.02] node[left] {\scriptsize $P_3$}; 
		\draw[fill] (1,0) circle [radius=0.02] node[right] {\scriptsize $P_3[1]$}; 
		\draw[fill] (0,-.5) circle [radius=0.02] node[below right] {\scriptsize $P_2[1]$}; 
		\draw[fill] (0,0) circle [radius=0.02]  node[below right] {\scriptsize $P_2\to P_1$}; 
	\end{tikzpicture}
	\caption{$\tau$-tilting complex for Example~\ref{ex:introex} ($P_1[1]$ is the point at infinity)}\label{fig:introex3}
\end{figure}
\begin{table}
	\begin{align*}
		&\bu_1=
		e_{_{P_3}}+e_{_{P_3 \to P_2}}
		-e_{_{P_2}}\\
		&\bu_2=
		e_{_{P_2}}+e_{_{P_3[1]}}
		-e_{_{P_3 \to P_2}}\\
		&\bu_3=
		e_{_{P_1}}+e_{_{P_2[1]}}
		-e_{_{P_2 \to P_1}}\\
		&\bu_4=
		e_{_{P_2 \to P_1}}+e_{_{P_1[1]}}
		-e_{_{P_2[1]}}\\
		&\bu_5=
		e_{_{P_2 \to P_1}}+e_{_{P_3 \to P_2}}
		-e_{_{P_1}}-e_{_{P_3[1]}}\\
		&\bu_6=
		e_{_{P_2[1]}}+e_{_{P_3 \to P_2}}
		-e_{_{P_1[1]}}-e_{_{P_3[1]}}\\
		&\bu_7=
		e_{_{P_2}}+e_{_{P_2[1]}}
		-e_{_{P_1[1]}}-e_{_{P_3}}\\
		&\bu_8=
		e_{_{P_2}}+e_{_{P_2 \to P_1}}
		-e_{_{P_1}}-e_{_{P_3}}
	\end{align*}
	\caption{Compatible degrees for Example~\ref{ex:introex}}\label{table:exdeg}
\end{table}
\begin{table}
\begin{align*}
	&\bz_{_{P_3[1]}}\bz_{_{P_3}}&-\quad&\bt_{1}\bt_{2}\\
	&\bz_{_{P_1}}\bz_{_{P_1[1]}}&-\quad&\bt_{3}\bt_{4}\\
	&\bz_{_{P_3\to P_2}}\bz_{_{P_3}}&-\quad&\bt_{1}\bz_{_{P_2}}\\
	&\bz_{_{P_3[1]}}\bz_{_{P_2}}&-\quad&\bt_{2}\bz_{_{P_3\to P_2}}\\
	&\bz_{_{P_1}}\bz_{_{P_2[1]}}&-\quad&\bt_{3}\bz_{_{P_2\to P_1}}\\
	&\bz_{_{P_2\to P_1}}\bz_{_{P_1[1]}}&-\quad&\bt_{4}\bz_{_{P_2[1]}}\\
	&\bz_{_{P_2[1]}}\bz_{_{P_3\to P_2}}&-\quad&\bt_{6}\bz_{_{P_3[1]}}\bz_{_{P_1[1]}}-\bt_{3}\bt_{5}\bz_{_{P_3[1]}}-\bt_{1}\bt_{7}\bz_{_{P_1[1]}}-\bt_{1}\bt_{3}\bt_{8}\\
	&\bz_{_{P_2\to P_1}}\bz_{_{P_3\to P_2}}&-\quad&\bt_{5}\bz_{_{P_1}}\bz_{_{P_3[1]}}-\bt_{1}\bt_{8}\bz_{_{P_1}}-\bt_{4}\bt_{6}\bz_{_{P_3[1]}}-\bt_{1}\bt_{4}\bt_{7}\\
	&\bz_{_{P_2[1]}}\bz_{_{P_2}}&-\quad&\bt_{7}\bz_{_{P_1[1]}}\bz_{_{P_3}}-\bt_{2}\bt_{6}\bz_{_{P_1[1]}}-\bt_{3}\bt_{8}\bz_{_{P_3}}-\bt_{2}\bt_{3}\bt_{5}\\
	&\bz_{_{P_2\to P_1}}\bz_{_{P_2}}&-\quad&\bt_{8}\bz_{_{P_1}}\bz_{_{P_3}}-\bt_{2}\bt_{5}\bz_{_{P_1}}-\bt_{4}\bt_{7}\bz_{_{P_3}}-\bt_{2}\bt_{4}\bt_{6}
      \end{align*}
	\caption{Syzygies of $\cS$ for Example~\ref{ex:introex}}\label{table:exR}
	\end{table}
\begin{figure}
	\[
\begin{tikzcd}[ampersand replacement=\&]
	\& {P_2} \&\& {P_3[1]} \&\&  \& \\
	{P_3} \&\& {(P_3\to P_2)} \&\& {P_2[1]} \&\& {P_1} \\
	\&\&\& {P_1[1]} \&\& {(P_2\to P_1)}\\
	\arrow["\bu_2",dotted, no head, from=1-2, to=1-4]
	\arrow[from=1-2, to=2-3]
	\arrow["\bu_4",dotted, no head, from=3-4, to=3-6]
	\arrow[from=1-4, to=2-5]
	\arrow[from=3-6, to=2-7]
	\arrow[from=2-1, to=1-2]
	\arrow["\bu_1",dotted, no head, from=2-1, to=2-3]
	\arrow[from=2-3, to=1-4]
	\arrow["\bu_6",dotted, no head, from=2-3, to=2-5]
	\arrow[from=2-3, to=3-4]
	\arrow[from=2-5, to=3-6]
	\arrow["\bu_3",dotted, no head, from=2-5, to=2-7]
	\arrow[from=3-4, to=2-5]
\end{tikzcd}
\]
	\caption{Modified Auslander-Reiten quiver for Example~\ref{ex:introex}}\label{fig:arq2}
\end{figure}
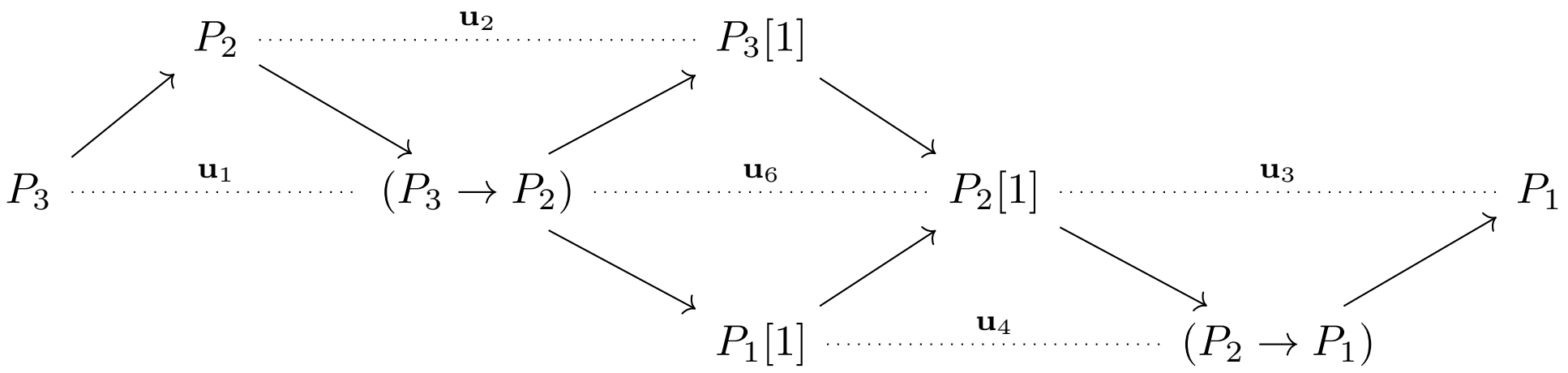
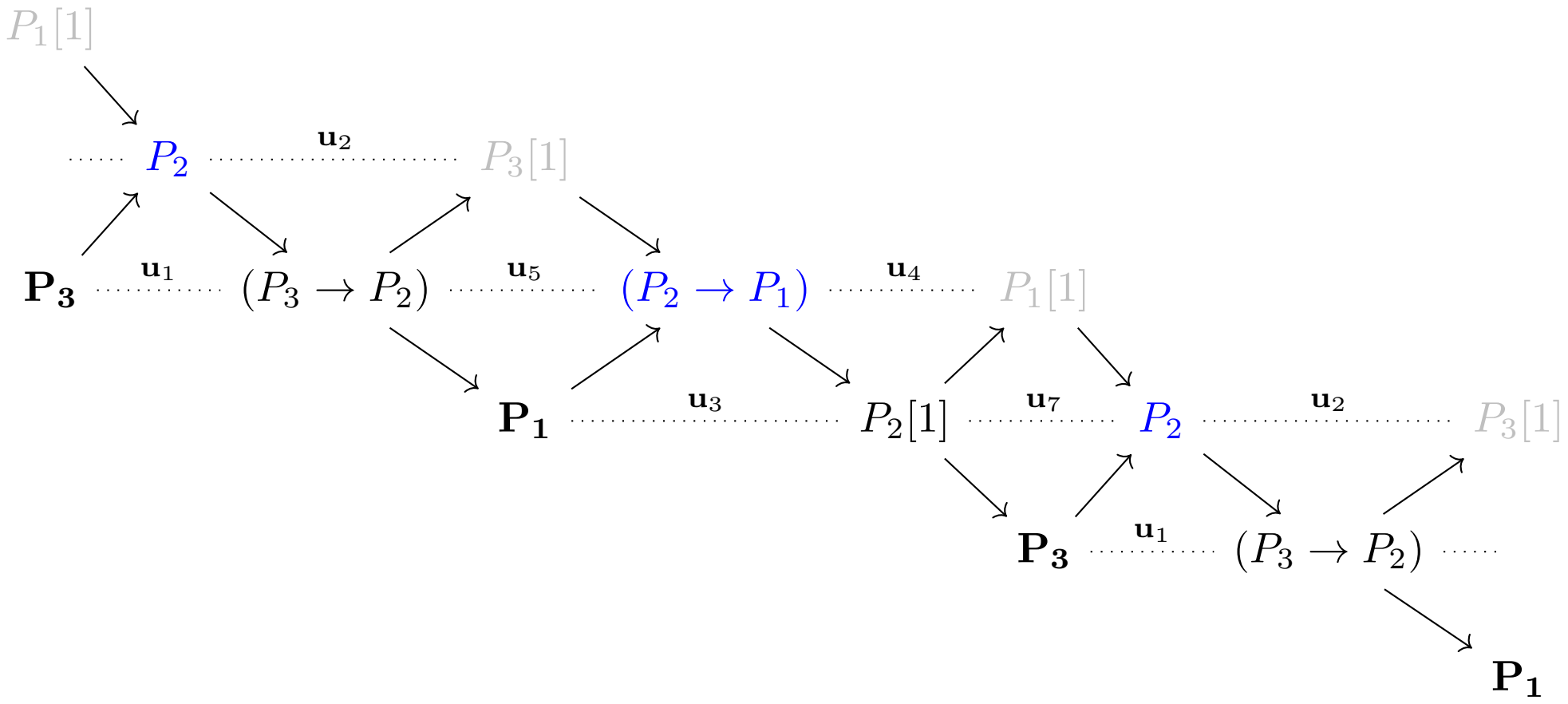
\begin{figure}
	\[
\begin{tikzcd}[ampersand replacement=\&,column sep=.1cm, row sep=scriptsize]
	\color{lightgray}{P_1[1]}\\
	{}\& \color{blue}{P_2} \&\& \color{lightgray}{P_3[1]} \&\&  \& \\
	\bf {P_3} \&\& {(P_3\to P_2)} \&\& \color{blue}{(P_2\to P_1)} \&\& \color{lightgray}{P_1[1]} \\
	\&\&\& \bf {P_1} \&\& {P_2[1]} \&\& \color{blue}{P_2} \&\&\color{lightgray} P_3[1]\\
	\&\&\&\&\&\&\bf P_3\&\&(P_3\to P_2)\&{}\\
	\&\&\&\&\& \&\&\&\&\bf {P_1} \\
	\arrow["\bu_2",dotted, no head, from=2-2, to=2-4]
	\arrow[from=2-2, to=3-3]
	\arrow["\bu_3",dotted, no head, from=4-4, to=4-6]
	\arrow["\bu_7",dotted, no head, from=4-6, to=4-8]
	\arrow["\bu_2",dotted, no head, from=4-8, to=4-10]
	\arrow["\bu_1",dotted, no head, from=5-7, to=5-9]
	\arrow[dotted, no head, from=5-9, to=5-10]
	\arrow[dotted, no head, from=2-1, to=2-2]
	\arrow[from=2-4, to=3-5]
	\arrow[from=4-6, to=3-7]
	\arrow[from=3-1, to=2-2]
	\arrow["\bu_1",dotted, no head, from=3-1, to=3-3]
	\arrow[from=3-3, to=2-4]
	\arrow["\bu_5",dotted, no head, from=3-3, to=3-5]
	\arrow[from=3-3, to=4-4]
	\arrow[from=3-5, to=4-6]
	\arrow["\bu_4",dotted, no head, from=3-5, to=3-7]
	\arrow[from=4-4, to=3-5]
	\arrow[from=3-7, to=4-8]
	\arrow[from=4-6, to=5-7]
	\arrow[from=5-7, to=4-8]
	\arrow[from=4-8, to=5-9]
	\arrow[from=5-9, to=4-10]
	\arrow[from=1-1, to=2-2]
	\arrow[from=5-9, to=6-10]
\end{tikzcd}
\]
	\caption{Pseudo cluster category for Example~\ref{ex:introex}}\label{fig:arq3}
\end{figure}
\begin{ex}\label{ex:introex}
Consider the algebra $A=\KK Q/I$, where $Q$ is the quiver pictured in Figure~\ref{fig:introex} and $I$ is the ideal generated by $xy$. The Auslander-Reiten quiver for $K^{[-1,0]}(\proj A)$ is pictured in Figure~\ref{fig:introex2}, and the $\tau$-tilting complex $\Delta(A)$ is pictured in Figure~\ref{fig:introex3}. This is a two-dimensional sphere; in the figure, the vertex at infinity is $P_1[1]$. The map $\phi_A$ is especially simple in this example: it takes value $0$ for pairs of vertices that are equal or connected by an edge, and $1$ otherwise.

	The compatible deformations in this example may be determined using Theorem~\ref{thm:compt1}, cf.~Example~\ref{ex:run1}.
	It turns out there are $8$ independent compatible deformations: they arise in the degrees\footnote{Throughout this paper, we use that convention that we will list the multidegrees $\bu$ of the deformation parameters as opposed to the multidegrees $-\bu$ of the corresponding $T^1$ elements, cf.~\S\ref{sec:t1}.}  listed in Table~\ref{table:exdeg}. We have chosen the ordering of the indices so that the first five degrees correspond to the almost-split conflations (see Definition~\ref{defn:degeta}).

In this example, $T^2(\Delta(A))=0$, so $\cB(A)=\KK[\bt_1,\ldots,\bt_8]$, see Remark~\ref{rem:unobstructed}. The universal compatible algebra $\cS(A)$ is the quotient of the ring $\cB[\bz_v\ |\ v\in \V]$ by an ideal $J$. Generators for the syzygies of $\cS(A)$, i.e. generators of $J$, are given by the polynomials listed in Table~\ref{table:exR}; one may compute this e.g.~using the \verb+VersalDeformations+ \cite{iltenjsag} package of Macaulay2 \cite{M2}.
The deformation parameters are indexed so that the $\ZZ^\V$-degree of $\bt_i$ is $\bu_i$.
Setting all deformation parameters $\bt_i$ to zero, one recovers the Stanley-Reisner ring $S_{\Delta(A)}$.

Either by analyzing the polynomials of Table~\ref{table:exR} or by using Theorem~\ref{thm:toric}, we see that there are four natural toric specializations of this example, corresponding to the collections of compatible degrees involving $\{\bu_1,\bu_2,\bu_3,\bu_4\}$ and one of $\bu_5$, $\bu_6$, $\bu_7$, $\bu_8$. These sets of degrees correspond to the deformation parameters \emph{not} being set equal to zero. With the choice of $\bu_5$, we are taking the degrees corresponding to the Auslander-Reiten sequences of $A$.

We could instead consider the collection of compatible degrees $\{\bu_1,\bu_2,\bu_3,\bu_4,\bu_6\}$, where we have replaced $\bu_5$ by $\bu_6$. Each degree in this set determines a mesh (cf. \S\ref{sec:pseudo}) and, up to reversing all the arrows, these meshes fit together uniquely to give the quiver depicted in Figure~\ref{fig:arq2}. In the mesh  category of this quiver, the projective objects are now $P_2$, $P_3$, and $P_1[1]$.  The opposite endomorphism algebra $\End(P_2\oplus P_3\oplus P_1[1])^\op$ ends up being isomorphic to the original algebra $A$. This is just a coincidence; see Example~\ref{ex:a4rad} for an example where this is not the case.

Choosing either $\bu_7$ or $\bu_8$ instead, one again obtains equivalent modified Auslander-Reiten quivers. We conclude by Theorem~\ref{thm:pseudo} that up to isomorphism (and taking the opposite), $A$ is the only basic LRD algebra whose universal compatible family is $\cB(A)\to\cS(A)$.

The set $\Omega=\{\bu_1,\bu_2,\bu_3,\bu_4,\bu_5,\bu_7\}$ is a \emph{maximal} set of compatible degrees that satisfies the property of being pseudo Auslander-Reiten, cf.~Definition~\ref{defn:pseudo}.
Taking the meshes for each of these degrees, we obtain the quiver pictured in Figure~\ref{fig:arq3}.
 The mesh category $\C_\Omega$ of this quiver is an example of a pseudo cluster category as in \S\ref{sec:pseudocluster}. Bold vertices are projective objects in $\C_\Omega$, and gray vertices are injective objects. The blue vertices are indecomposable objects that are part of a cluster tilting object; the two basic cluster tilting objects are $P_1\oplus P_2\oplus P_3$ and $P_1\oplus (P_2\to P_1)\oplus P_3$. By taking the opposite endomorphism algebras of these basic cluster tilting objects, one obtains our original algebra $A$, and another algebra $A'$ that happens to be isomorphic to $A$ (a coincidence, again see Example~\ref{ex:a4rad}). The other pseudo cluster category for this example arises by taking the chosen degrees $\bu_1,\bu_2,\bu_3,\bu_4,\bu_6,\bu_8$; the resulting Auslander-Reiten quiver will look identical to that of Figure~\ref{fig:arq3}, but with the vertices (and Auslander-Reiten translations) having different labels.
\end{ex}

\subsection{Related work}\label{sec:related}
This paper was born from an attempt to extend our previous work in \cite{clusterdef} beyond the cluster setting.
There have been several previous approaches to generalize cluster algebras. For instance, \emph{Laurent phenomenon} algebras \cite{laurent} generalize cluster algebras by allowing the terms appearing in exchange relations to be arbitrary polynomials instead of just binomials. Like our universal compatible algebras, they satisfy the Laurent phenomenon. \emph{Caldero-Chapoton} algebras  \cite{caldero-chapoton} also generalize cluster algebras by associating to any quiver with potential a commutative algebra constructed from functions determined by representations of the associated Jacobian algebra. It appears that both these notions are distinct from our universal compatible algebras.

We also mention \cite{configuration}, which associates to any representation finite algebra an affine variety called its \emph{configuration space}. In the cluster case, the coordinate ring of the configuration space is in a certain sense dual to the cluster algebra; it would be interesting to establish some relationship more generally with our universal compatible algebras.

Finally, the \emph{polyptych lattices} of \cite{polyptych} provide a framework with which one can study varieties admitting lots of toric deformations. We expect that in some situations (e.g.~when $\B(A)$ is a polynomial ring) this framework should apply to our universal compatible algebras.

\subsection{Notation and conventions}\label{sec:notation}
Throughout $\KK$ will be an algebraically closed field of characteristic zero.
All tensor (respectively fiber) products will be over $\KK$ (respectively $\spec \KK$) unless otherwise noted.

For a subset $\Omega$ of a real vector space, $\ZZ_{\geq 0} \Omega$ and $\RR_{\geq 0} \Omega$ respectively denote the semigroup and cone generated by $\Omega$.
A \emph{positively graded} $\KK$-algebra is a $\ZZ$-graded $\KK$-algebra $R=\bigoplus_{i\in \ZZ} R_i$ with $R_i=0$ for $i<0$ and $R_0=\KK$.
We say a $\ZZ^m$-graded $\KK$-algebra $R$ \emph{admits a positive grading} if there is a linear map $\ZZ^m\to \ZZ$ such that $R$ is a positively graded with respect to the induced $\ZZ$-grading.

\subsection*{Artificial intelligence use statement}
Apart from conducting basic literature searches, no generative AI tools were used by the authors.

\subsection*{Acknowledgements} NI~was partially supported by an NSERC Discovery Grant. ANC acknowledges support from SECIHTI project CF-2023-G-106. 
HT~was partially supported by CONICET by the PIP Nº11220250100001CO.
HT~also acknowledges that this work was completed in spite of Argentina’s current science policies, which severely hinder basic research in the country.

\section{Compatible deformations}\label{sec:compatible}
\subsection{Simplicial complexes and Stanley-Reisner rings}\label{sec:sr}
We recall concepts related to simplicial complexes and Stanley-Reisner rings, and fix notation.
Let $\V$ be a finite set. Recall that a \emph{simplicial complex} with vertex set $\V$ is a collection $\Delta$ of subsets of $\V$ such that $\Delta$ contains all single element subsets of $\V$, and if $f\in \Delta$ and $g\subseteq f$, then $g\in \Delta$. Elements $f\in\Delta$ are called \emph{faces} of $\Delta$. The dimension of a subset of $\V$ is one less than its cardinality. Zero-dimensional faces are called vertices and one-dimensional faces are edges. A complex $\Delta$ is a \emph{flag} complex if all minimal non-faces of $\Delta$ have dimension one.

A simplicial complex $\Delta$ determines a square-free monomial ideal
\[
	I_\Delta=\left\langle \prod_{v\in f} \bz_v\ |\ f\subset \V,\ f\notin \Delta\right\rangle\subseteq \KK[\bz]:=\KK[\bz_v\ |\ v\in\V]
\]
called its \emph{Stanley-Reisner ideal}, cf.~\cite[Chapter II]{stanley}. The ideal $I_\Delta$ is generated by quadrics if and only if $\Delta$ is a flag complex. The quotient ring
\[
S_\Delta=\KK[\bz_v\ |\ v\in\V]/I_\Delta
\]
is the \emph{Stanley-Reisner ring} of $\Delta$. The Krull dimension of $\spec S_\Delta$ is exactly $1+\dim \Delta$, where $\dim \Delta$ is the maximum of the dimensions of the faces of $\Delta$, see e.g.~\cite[\S II Theorem 1.3]{stanley}.

The ring $\KK[\bz]$ is $\ZZ^\V$-graded. 
We will denote the $\ZZ^\V$-degree of a homogeneous element $g\in\KK[\bz]$ by $\deg_\V (g)$, e.g. $\deg_\V(\bz_v)=e_v$, the $v$th standard basis vector.
The ideal $I_\Delta$ is homogeneous with respect to this grading, so $S_\Delta$ is also $\ZZ^\V$-graded. Geometrically, this corresponds to $\spec S_\Delta$ being a $\TT$-invariant subscheme of $\spec \KK[\bz]=\Aff^{\#\V}$, where $\TT$ is the top-dimensional torus $\spec \KK[\ZZ^\V]$.

Given simplicial complexes $\Delta,\Delta'$ on disjoint vertex sets, their \emph{join} is
\[
	\Delta *\Delta'=\{f\cup g\ |\ f\in\Delta,\ g\in\Delta'\}.
\]
For a face $f\in \Delta$, its \emph{link} is
\[
	\link(f,\Delta)=\{g\in \Delta\ |\ f\cap g=\emptyset\ \textrm{and}\ f\cup g\in\Delta\}.
\]
Likewise, its (closed) \emph{star} is
\[
	\Star(f,\Delta)=\{g\in \Delta\ |\ f\cup g\in\Delta\}.
\]
In other words, $\Star(f,\Delta)$ is the join of $\link(f,\Delta)$ with the simplicial complex consisting of all subsets of $f$.
For $v\in\V$, we will write $\link(v,\Delta)$ for $\link(\{v\},\Delta)$.
Finally, for $f\in\Delta$ of dimension at least $1$, its \emph{boundary} $\partial f$ is the simplicial complex on $f$ consisting of all proper subsets of $f$.

The topological realization of a simplicial complex $\Delta$ is
\[
	\bigcup_{f\in\Delta} \conv \{e_v\ |\ v\in f\}\subseteq \RR^\V.
\]
Here, $e_v$ denote the standard basis vectors of $\RR^\V$, and $\conv$ denotes the convex hull. We will be especially interested in simplicial complexes whose topological realizations are homeomorphic to a sphere.

For any $\bu\in \ZZ^\V$, we define $\bu^+,\bu^-\in \ZZ_{\geq 0}^\V$ to be such that $\bu^+,\bu^-$ have disjoint support and $\bu=\bu^+-\bu^-$. We denote the support of $\bu$ by $|\bu|\subseteq \V$.
We will use multi-index notation throughout, e.g.~for $\bu\in\ZZ^\V$,
\[
	\bz^\bu=\prod_{v\in\V}\bz_{v}^{\bu_v}.
\]
\begin{notation}
For any simplicial complex $\Delta$, we denote by $\GG_\Delta$ the set of minimal generators of $I_\Delta$.
\end{notation}

\subsection{Compatibility pairings}\label{sec:pairings}
We now introduce compatibility pairings and compatible degrees.
Let $\Delta$ be a simplicial complex on $\V$.
We say that $v,w\in \V$ are \emph{compatible} if $\{v,w\}\in\Delta$, and \emph{incompatible} otherwise.

A \emph{compatibility pairing} for $\Delta$ is a map
\begin{align*}
	\phi:\V\times \V&\to \ZZ_{\geq 0}\\
\end{align*}
such that $\phi(v,w)=0$ if and only if $v,w$ are compatible.

\begin{ex}\label{ex:trivial}
For any simplicial complex $\Delta$, there is a natural compatibility pairing defined by 
\[
	\phi(v,w)=\begin{cases}
		0 & \textrm{if }v,w\ \textrm{are compatible}\\
		1 & \textrm{if }v,w\ \textrm{are incompatible}.
	\end{cases}
\]
\end{ex}

We will see in \S\ref{sec:twoterm} that the map $\phi_A$ from \eqref{eqn:phiA} in the introduction is a compatibility pairing for the $\tau$-tilting complex $\Delta(A)$ of $A$. Similarly, we will see in \S\ref{sec:finitetype} that compatibility degree defines a compatibility pairing for the cluster complex of a cluster algebra of finite cluster type.

A compatibility pairing $\phi$ extends to a bilinear form on $\ZZ^\V$ via
\[
	\langle \bu,\bv\rangle=\sum_{v,w} \phi(v,w)\bu_v\cdot \bu_w.
\]
For any subset $f\subseteq \V$, we set
\begin{equation}\label{eqn:degf}
\phi_f(\bu)=\sum_{v\in f}\left\langle  e_v,\bu\right\rangle.
\end{equation}
For the special case $f=\V$ we then define $\deg_\phi(\bu)=\phi_f(\bu)$. 
This endows $\KK[\bz]$ with a non-negative grading which we also denote by $\deg_\phi$. Moreover, as long as there is no vertex $v\in \V$ that forms an edge in $\Delta$ with every single other vertex of $\V$, this grading is strictly positive. This will be the case if for instance $\Delta$ is a sphere.

\begin{defn}
Fix a compatibility pairing $\phi$ on $\Delta$. We say an element $\bu\in \ZZ^\V$ is \emph{compatible} if 
\begin{equation}\label{eqn:compat}
	\langle e_v,\bu\rangle \geq 0 \qquad\textrm{for all}\ v\in\V.
\end{equation}
Moreover, we say that a compatible element $\bu\in \ZZ^\V$ is \emph{strongly} compatible if 
\[
\langle e_v,\bu\rangle = 0
\]
for all $v\in \V$ satisfying $\bu_v\leq 0$.
We let \[\omega_\phi\subseteq \RR^\V\] be the cone generated by all compatible elements in $\ZZ^\V$.
\end{defn}

\noindent We note that in particular for $\bu$ compatible, $\deg_\phi \bz^\bu \geq 0$.

A given simplicial complex $\Delta$ might have more than one interesting compatibility pairing, as we now illustrate with an example.

\begin{ex} (The hexagon)
\label{ex:run_comp_matrices}
Let $\Delta$ be the hexagon with vertex set $\V=\ZZ/6\ZZ$ and edges $\{i,i+1\}_{i\in \ZZ/6\ZZ}$. We endow $\Delta$ with 3 different compatibility pairings.
In Table~\ref{table:compatibility_degree_hexagon} we have displayed three $6 \times 6 $ matrices, whose $ij$-entry is $\phi(i,j)$ for three different choices of $\phi$. These pairings arise naturally from the perspective of cluster algebras and representation theory; this is reflected in our names for the three cases, see Examples~\ref{ex:labelings_hexagon} and
\ref{ex:preprojective_A2_family} below.

    \begin{table}[htbp]
        \centering
\[
\begin{array}{c@{\qquad}c@{\qquad}c}

\overset{
\left(
\begin{array}{cccccc}
0&0&1&1&1&0\\
0&0&0&1&2&1\\
1&0&0&0&1&1\\
2&1&0&0&0&1\\
1&1&1&0&0&0\\
0&1&2&1&0&0
\end{array}
\right)
}{\begin{array}{c}\\ \text{Cluster type }{B_2}\end{array}}

&

\overset{
\left(
\begin{array}{cccccc}
0&0&1&2&1&0\\
0&0&0&1&1&1\\
1&0&0&0&1&2\\
1&1&0&0&0&1\\
1&2&1&0&0&0\\
0&1&1&1&0&0
\end{array}
\right)
}{\begin{array}{c}\\ \text{Cluster type }{C_2}\end{array}}

&

\overset{
\left(
\begin{array}{cccccc}
0&0&1&1&1&0\\
0&0&0&1&1&1\\
1&0&0&0&1&2\\
1&1&0&0&0&1\\
1&1&1&0&0&0\\
0&1&2&1&0&0
\end{array}
\right)
}{\begin{array}{c}\\ \text{Preprojective type }{A_2}\end{array}}
\end{array}
\]

        \caption{Three distinguished compatibility pairings for a hexagon.}
    \label{table:compatibility_degree_hexagon}
    \end{table}
    
In Table~\ref{table:compatibility_elements_hexagon} we display three matrices. In each case, it is straightforward to verify that every column of the corresponding matrix is a compatible element of $\ZZ^\V$. For the cluster type $B_2$ and $C_2$ cases, precisely the first $6$ columns are strongly compatible. 
In the preprojective type $A_2$ case, only the second and fifth columns are strongly compatible.
 \begin{table}[htbp]
	\begin{gather*}
\overset{
	{
\left(
\begin{array}{ccccccccc}
1&0&0&0&1&-1&1&0&1\\
-2&1&0&0&0&1&-1&0&0\\
1&-1&1&0&0&0&1&1&0\\
0&1&-2&1&0&0&0&-1&0\\
0&0&1&-1&1&0&0&1&1\\
0&0&0&1&-2&1&0&0&-1
\end{array}
\right)}
}{\begin{array}{c}\\ \text{Cluster type }{B_2}\end{array}}
\\ \\
\overset{
{\left(
\begin{array}{ccccccccc}
1&0&0&0&1&-2&0&0&-1\\
-1&1&0&0&0&1&1&0&1\\
1&-2&1&0&0&0&-1&0&0\\
0&1&-1&1&0&0&1&1&0\\
0&0&1&-2&1&0&0&-1&0\\
0&0&0&1&-1&1&0&1&1
\end{array}
\right)}
}{\begin{array}{c}\\ \text{Cluster type }{C_2}\end{array}}
\quad
\overset{
{\left(
\begin{array}{cccccc}
1&0&0&0&1&-1\\
-1&1&0&0&0&1\\
1&-1&1&0&0&0\\
0&1&-1&1&0&0\\
0&0&1&-1&1&0\\
0&0&0&1&-1&1
\end{array}
\right)}
}{\begin{array}{c}\\ \text{Preprojective type }{A_2}\end{array}}
\end{gather*}

        \caption{Compatible elements in $\ZZ^\V$. The first 6 columns are strongly compatible for types $B_2$ and $C_2$.}
\label{table:compatibility_elements_hexagon}
    \end{table}

\end{ex}

\subsection{First order deformations}\label{sec:t1}
We continue with a fixed simplicial complex $\Delta$ and compatibility pairing $\phi$. We will now additionally assume that $\Delta$ is a flag complex and a sphere.

For $i=1,2$, we denote the $i$th \emph{cotangent cohomology module} of the ring $S_\Delta$ by $T^i(\Delta)$. We refer the reader to \cite[\S 2.2]{clusterdef} and the references therein for details. For our purposes, we just remind the reader of several facts. Firstly, $T^1(\Delta)$ is in bijection with isomorphism classes of flat deformations of $S_\Delta$ over the ring $\KK[t]/\langle t^2\rangle $, and is isomorphic to the quotient
of $\Hom_{\KK[\bz]}(I_\Delta,S_\Delta)$ by the image of $\Der_\KK(\KK[\bz],\KK[\bz])$, that is, $\KK$-linear maps $\KK[\bz]\to\KK[\bz]$ satisfying the Leibniz rule. Moreover, both $T^1(\Delta)$ and $T^2(\Delta)$ are naturally graded by $\ZZ^\V$. For $\bu\in\ZZ^\V$, we denote the degree $-\bu$ piece of $T^i(\Delta)$ by $T_{-\bu}^i(\Delta)$.

Previous work of Altmann and Christophersen \cite{ac2} implies the following:
\begin{lemma}\label{lemma:t1a}
	Let $\Delta$ be a flag complex that is a sphere.
	Consider $\bu\in \ZZ^\V$. Then $T^1_{-\bu}(\Delta)$ is zero or one-dimensional. Moreover,
	$T^1_{-\bu}(\Delta)\neq 0$ if and only if  $|\bu^-|\in\Delta$, $\bu^+\in \{0,1\}^\V$, $\#|\bu^+|=2$, $|\bu^+|\notin \Delta$, and $\link(|\bu^-|,\Delta)=\partial |\bu^+|*\Delta'$ for some subcomplex $\Delta'\subseteq \Delta$.
\end{lemma}
\begin{proof}
	All the claims follow directly from \cite[Theorem 4.6]{ac2} except for the necessity that $\#|\bu^+|=2$ and $|\bu^+|\notin \Delta$. 
	Since $T^1(\Delta)$ is a quotient of $\Hom_{\KK[\bz]}(I_\Delta,S_\Delta)$ and $I_\Delta$ is generated by quadrics, the necessity of these conditions follows.
\end{proof}

\begin{rem}\label{rem:explicitt1}
	For $\bu\in\ZZ^\V$, define the map
\[\lambda_\bu:\GG_\Delta\to S_\Delta\]
by
\[
	g\mapsto \begin{cases} \bz^{\bu^-}&g=\bz^{\bu^+}\\
		0&\textrm{else}
	\end{cases}.
\]
When $T^1(\Delta)_{-\bu}\neq 0$ (cf.~Lemma~\ref{lemma:t1a}), the map $\lambda_\bu$
gives a well-defined element of $\Hom_{\KK[\bz]}(I_\Delta,S_\Delta)$, and its image in $T^1(\Delta)$ generates $T^1(\Delta)_{-\bu}$. See \cite[Theorem~4.6]{ac2}
\end{rem}
\subsection{Compatible first order deformations}\label{sec:compat}
We are interested in characterizing those \emph{compatible} degrees $\bu\in\ZZ^\V$ such that $T_{-\bu}^1(\Delta)\neq 0$. 
We will be able to make the criterion in Lemma~\ref{lemma:t1a} much more explicit.
\begin{defn}\label{defn:compatphi}
	We let $\compat_\phi$ be the set of all those compatible $\bu\in\ZZ^\V$ such that $T_{-\bu}^1(\Delta)\neq 0$.
We let $\omega_\phi^\circ\subseteq \omega_\phi$ be the cone generated by the elements of $\compat_\phi$.
\end{defn}
\noindent For $\bu\in \compat_\phi$, we will call
any element of $T_{-\bu}^1(\Delta)$ a compatible first order deformation.
While the cone $\omega_\phi$ seems to be a more natural cone to consider than $\omega_\phi^\circ$, we will see that for the purposes of constructing the universal compatible algebra in \S\ref{sec:universal}, the cone $\omega_\phi^\circ$ will be the correct one to use.

We first note the following:
\begin{lemma}\label{lemma:finite}
Let $\Delta$ be a flag complex that is a sphere, with fixed compatibility pairing $\phi$.
The set $\compat_\phi$ is finite.
Likewise, the set of compatible $\bu\in\ \ZZ^\V$ such that $T^2_{-\bu}(\Delta)\neq 0$ is also finite.
\end{lemma}
\begin{proof}
	For $i=1,2$, $T^i(\Delta)$ is generated as an $S_\Delta$-module by finitely many homogeneous generators. Since $\deg_\phi$ is positive on the generators of $S_\Delta$ and non-positive on $-\bu$ for $\bu$ compatible, the claim follows. 
\end{proof}

\begin{defn}
Given incompatible $v,w\in\V$, we define $\base(v,w)\in\Delta$ to be the intersection of all the maximal faces of the simplicial complex $\link(v,\Delta)\cap \link(w,\Delta)$. 
\end{defn}
\noindent In other words, $\base(v,w)$ is the largest face of $\link(v,\Delta)\cap \link(w,\Delta)$ such that $\link(v,\Delta)\cap \link(w,\Delta)$ can be realized as the join of the full simplex on $\base(v,w)$ with some other simplicial complex.

In the following theorem, we give a combinatorial description of the set $\compat_\phi$.
\begin{thm}\label{thm:compt1}
Let $\Delta$ be a flag complex that is a sphere, with fixed compatibility pairing $\phi$. Fix $\bu\in \ZZ^\V$.
\begin{enumerate}
	\item Suppose that $T^1_{-\bu}(\Delta)\neq 0$ and $\bu$ is compatible. Then there exist some incompatible $v,w\in\V$ such that $\bu^+=e_v+e_w$, $|\bu^-|=\base(v,w)$, and 

		\begin{equation}\label{eqn:base}
	\vspace{.1cm}
	\Star(\base(v,w),\Delta)=\partial\{v,w\}*\left(\link(v,\Delta)\cap \link(w,\Delta)\right).
	\vspace{.1cm}
\end{equation}

\item \label{item:compt12}Suppose conversely that $\bu^+=e_v+e_w$, \eqref{eqn:base} is satisfied, and $|\bu^-|=\base(v,w)$. Then $T^1_{-\bu}(\Delta)\neq 0$. 
\item If $T^1_{-\bu}(\Delta)\neq 0$ and $\bu$ is strongly compatible, then 
	for each $x\in\V$, 
	\[\bu_x=\min \{\bv_x\ |\ \bv\in\ZZ^\V\ \textrm{compatible, with}\ \bv^+=\bu^+\ \textrm{and}\ |\bv^-|=|\bu^-|\}.\]
	 In particular,
	$\bu^-$ is determined by $\bu^+$.
\end{enumerate}
\end{thm}

To prove Theorem~\ref{thm:compt1}, we first need several more lemmas.
\begin{lemma}\label{lemma:t1}
Consider $\bu\in\ZZ^\V$ with $\bu^+=e_v+e_w$ for incompatible $v,w$. Then
	$T^1_{-\bu}(\Delta)\neq 0$ implies that $\base(v,w)\subseteq |\bu^-|$.
\end{lemma}
\begin{proof}
	By Lemma~\ref{lemma:t1a}, we must have $\link(|\bu^-|,\Delta)=\partial |\bu^+|*\Delta'$ for some $\Delta'\subseteq \Delta$, and hence $|\bu^-|\in \link(v,\Delta)\cap \link(w,\Delta)$. 
We see moreover that $\Delta'\in \link(v,\Delta)\cap \link(w,\Delta)$. 

Suppose that $x\in\base(v,w)\setminus |\bu^-|$.
Then since $|\bu^-|\in \link(v,\Delta)\cap \link(w,\Delta)$, $x$ is a vertex of $\link(|\bu^-|,\Delta)$ by definition of $\base(v,w)$. It then follows that $x$ is a vertex of $\Delta'$. But since $\Delta' \in \link(v,\Delta)\cap \link(w,\Delta)$, it again follows by definition of $\base(v,w)$ that $\Delta'$ is the join of $x$ with some other complex, hence its topological realization is contractible. But this is impossible: since $\link(|\bu^-|,\Delta)$ is a sphere, $\Delta'$ must also be a sphere.
\end{proof}

\begin{lemma}\label{lemma:compat}
Let $\bu\in \ZZ^\V$ be compatible, with $\bu^+=e_v+e_w$ for incompatible $v,w$. Suppose that $|\bu^-| \in \link(v,\Delta)\cap \link(w,\Delta)$.
 Then
$|\bu^-|\subseteq \base(v,w)$.
\end{lemma}
\begin{proof}	Suppose not, and let $x\in |\bu^-|\setminus \base(v,w)$. Since $x\notin\base(v,w)$, there exists a vertex $x'$ in $\link(v,\Delta)\cap \link(w,\Delta)$ such that $x,x'$ are incompatible. We then see that \eqref{eqn:compat} is violated for $v=x'$, since 
	\[
		\phi(x',y)\ \textrm{is}\ 
		\begin{cases}
\geq 1& y=x\\
0& y=v,w\\
\geq 0 & \textrm{else}.
\end{cases}
	\]
\end{proof}

\begin{proof}[Proof of Theorem~\ref{thm:compt1}]
We start with the first claim. 	By Lemma~\ref{lemma:t1a} we know that $T^1_{-\bu}\neq 0$ implies $\bu^+$ has the claimed form. It follows that $|\bu^-|=\base(v,w)$ by Lemmas~\ref{lemma:t1} and \ref{lemma:compat}. By Lemma~\ref{lemma:t1a}, since $T^1_{-\bu}\neq 0$ we have 
	\[\link(\base(v,w),\Delta)=\partial\{v,w\}* \Delta'\] for some complex $\Delta'$. 
	Equation \eqref{eqn:base} then follows from the definition of $\base(v,w)$.

	We now prove the second claim.
With \eqref{eqn:base} satisfied,
	it follows that 
		\[\link(\base(v,w),\Delta)=\partial\{v,w\}* \Delta'\]
		for some complex $\Delta'$ and so the claim on $T^1$ follows by Lemma~\ref{lemma:t1a}.

	For the third claim, fix $\bu$ as in the statement of the claim. Suppose that there is some $x\in\V$ and compatible $\bv\in\ZZ^\V$ with $\bv^+=\bu^+$, $|\bv^-|=|\bu^-|$, but $\bu_x> \bv_x$.
	Let $x'$ be a vertex that is compatible with $|\bu^-|\setminus \{x'\}$ but not $x$. 
	Then since $\langle x',x\rangle >0$ and $\bu^+=\bv^+$, we obtain
\[
	0=\langle e_{x'},\bu\rangle  >\langle e_{x'},\bv\rangle
\]
which contradicts the compatibility of $\bv$.
\end{proof}

\begin{rem}\label{rem:negative}
	It follows from Theorem~\ref{thm:compt1} that for any $\bu\in \compat_\phi$, $\deg_\phi(\bu)>0$. Indeed, with $\bu_+=e_v+e_w$ we have $\langle e_v,\bu\rangle=\langle e_v,e_w\rangle >0$ and the claim follows from \eqref{eqn:compat}.
\end{rem}

\begin{ex}\label{ex:run1}
	We consider the simplicial complex $\Delta$  and compatibility pairing from Example~\ref{ex:introex}.
	To determine compatible first order deformations, we may apply Theorem~\ref{thm:compt1}. For instance, the only possibilities of $v,w$ as in the statement of the theorem with $v=P_1$ and $w$ incompatible with $v$ are $w=P_2[1]$ or $w=P_1[1]$. 
	The intersections $\link(v,\Delta)\cap\link(w,\Delta)$ are pictured in Figure~\ref{fig:linkintersect}.
	In the first case, $\link(v,\Delta)\cap \link(w,\Delta)$ contains the vertices $P_3$, $P_2\to P_1$, and $P_3[1]$, and $\base(v,w)$ consists exactly of $P_2\to P_1$. The star of $P_2\to P_1$
	is equal to $\partial\{v,w\}*(\link(v,\Delta)\cap \link(w,\Delta))$, so setting $\bu^+=e_{P_1}+e_{P_2[1]}$ and $\bu^-=e_{P_2\to P_1}$, Theorem~\ref{thm:compt1} implies $T^1_{-\bu}(\Delta)\neq 0$. Moreover, one may check that this element is compatible; in fact, it is strongly compatible.

	If we instead take $w=P_1[1]$, $\link(v,\Delta)\cap \link(w,\Delta)$ contains the vertices $P_3, P_2, P_3\to P_2$, $P_3[1]$, and $\base(v,w)=\emptyset$. In this case, \eqref{eqn:base} cannot be satisfied, so there can be no compatible degree with positive part supported on $P_1$ and $P_1[1]$.
\end{ex}
\begin{figure}
\begin{tikzpicture}[scale=1.8]
	\draw (-.5,1) -- (-1,1.5);
	\draw (.5,1) -- (1,1.5);
	\draw (-1,0) -- (1,0);
	\draw (0,.5) -- (0,-.5);
	\draw (-1,0) -- (-1.5,-.6);
	\draw (1,0) -- (1.5,-.6);
	\draw (-1,0) -- (0,-.5) -- (1,0);
	\draw (0,-.5) -- (0,-1);
		\draw (-.5,1) -- (.5,1) -- (0,.5) -- (-.5,1);
		\draw (-.5,1) -- (-1,0) -- (0,.5) -- (1,0) -- (.5,1);
		\draw[fill] (-.5,1) circle [radius=0.02] node[above right] {\scriptsize$P_2$}; 
		\draw[fill] (.5,1) circle [radius=0.02] node[right] {\scriptsize$P_3\to P_2$}; 
		\draw[fill] (0,.5) circle [radius=0.02] node[above] {\scriptsize $P_1$}; 
		\draw[fill] (-1,0) circle [radius=0.02] node[left] {\scriptsize $P_3$}; 
		\draw[fill] (1,0) circle [radius=0.02] node[right] {\scriptsize $P_3[1]$}; 
		\draw[fill] (0,-.5) circle [radius=0.02] node[below right] {\scriptsize $P_2[1]$}; 
		\draw[fill] (0,0) circle [radius=0.02]  node[below right] {\scriptsize $P_2\to P_1$}; 
		\draw[color=blue,thick] (-.5,1) -- (-1,.01) --(1,.01) -- (.5,1) -- (-.5,1);
		\draw[color=red,thick] (-1.5,-.6) -- (-1,-.01) --(1,-.01) --  (1.5,-.6);
		\draw (0,-1.5) node {$\link(P_1,\Delta)\cap \link(P_2[1],\Delta)$};
	\end{tikzpicture}\qquad
\begin{tikzpicture}[scale=1.8]
	\draw (-.5,1) -- (-1,1.5);
	\draw (.5,1) -- (1,1.5);
	\draw (-1,0) -- (1,0);
	\draw (0,.5) -- (0,-.5);
	\draw (-1,0) -- (-1.5,-.6);
	\draw (1,0) -- (1.5,-.6);
	\draw (-1,0) -- (0,-.5) -- (1,0);
	\draw (0,-.5) -- (0,-1);
		\draw (-.5,1) -- (.5,1) -- (0,.5) -- (-.5,1);
		\draw (-.5,1) -- (-1,0) -- (0,.5) -- (1,0) -- (.5,1);
		\draw[fill] (-.5,1) circle [radius=0.02] node[above right] {\scriptsize$P_2$}; 
		\draw[fill] (.5,1) circle [radius=0.02] node[right] {\scriptsize$P_3\to P_2$}; 
		\draw[fill] (0,.5) circle [radius=0.02] node[above] {\scriptsize $P_1$}; 
		\draw[fill] (-1,0) circle [radius=0.02] node[left] {\scriptsize $P_3$}; 
		\draw[fill] (1,0) circle [radius=0.02] node[right] {\scriptsize $P_3[1]$}; 
		\draw[fill] (0,-.5) circle [radius=0.02] node[below right] {\scriptsize $P_2[1]$}; 
		\draw[fill] (0,0) circle [radius=0.02]  node[below right] {\scriptsize $P_2\to P_1$}; 
		\draw[color=blue,thick] (-.5,1) -- (-1,.0) --(1,.0) -- (.5,1) -- (-.5,1);
		\draw[color=red,thick] (-.52,1.02) -- (-1.02,.0) -- (0,-.5)-- (1.02,.0) -- (.52,1.02) -- (-.5,1.02);
		\draw (0,-1.5) node {$\link(P_1,\Delta)\cap \link(P_1[1],\Delta)$};
	\end{tikzpicture}
	\caption{Link intersections for Example~\ref{ex:run1} ($P_1[1]$ is point at infinity)}\label{fig:linkintersect}
\end{figure}

\begin{ex}(Continuation of Example~\ref{ex:run_comp_matrices})
\label{ex:continuaiton_run_comp_matirces}
	Using Theorem~\ref{thm:compt1} we compute the sets $\compat_\phi$ for the three different compatibility pairings in Example~\ref{ex:run_comp_matrices}.
	These turn out to be exactly the columns of the matrices from Table~\ref{table:compatibility_elements_hexagon}. 
    Indeed, keeping the identification $\V=\ZZ/\ZZ_6$, for each of the matrices displayed in Table~\ref{table:compatibility_degree_hexagon} we have that $i\in \ZZ/\ZZ_6$ is compatible only with $ i-1, i $ and $i+1$. Hence, in all of the three cases item $(1)$ of Theorem~\ref{thm:compt1} implies that if $\bu\in \compat_\phi$ then $\bu$ is supported in 3 consecutive entries, say $ i-1, i $ and $i+1$, and moreover, $\bu_{i-1}=1=\bu_{i+1}$ and $ \bu_i<0$. 
    In each case, we can use this fact to produce all the elements of $\compat_{\phi} $. Arranging the elements of $\compat_{\phi} $ into a matrix we obtain the matrices in Table~\ref{table:compatibility_elements_hexagon}. 
    As expected, all such matrices satisfy that the non-zero entries of each column appear in 3 consecutive entries, in the cyclic order. 
    
\end{ex}
 
In \S\ref{sec:universal} we will need the following lemma:
\begin{lemma}\label{lemma:karolyn}
	Let $\Delta$ be a flag complex that is a sphere. 
	For any compatible degree $\bu\in\ZZ^\V$, the map \[\Hom_{\KK[\bz]}(I_\K,S_\K)_{-\bu}\to T^1(\Delta)_{-\bu}\] is an isomorphism unless $\bu=e_v$ for some $v\in\V$.
\end{lemma}
\begin{proof}
	This is inspired by \cite[Corollary 4.4.1]{karolyn}.
The map is always surjective for any $\bu\in\ZZ^\V$; the kernel 
 is generated by
\[
	\partial_v=\bz^{-\bu+e_v}\frac{\partial}{\partial \bz_v}\in \Hom_{\KK[\bz]}(I_\Delta,S_\Delta)_{-\bu}
\]
for $v\in \V$ with $-\bu+e_v=(-\bu+e_v)^+$. If $\bu_v\neq 1$, then $\partial_v$ acts on all elements of $I_\Delta$ as $0$, so we may assume that $\bu_v=1$. Suppose there exists $w\in \V$, $w\neq v$ such that $\bu_w\neq 0$. 

Since $\Delta$ is a sphere and a flag complex, there exists $x\in \V$ such that $x$ and $v$ are compatible, but $x$ and $w$ are not.
Indeed, if such $x$ does not exist, then $w$ belongs to, and is compatible with, every vertex of $\link(v,\K)$. Since $\Delta$ is a flag complex, this implies that $\link(v,\K)$ is contractible. But since $\Delta$ was a sphere, $\link(v,\K)$ is also a sphere, contradiction.

We now have $\langle e_x,-\bu\rangle >0$, implying that $\bu$ was not compatible.
The claim follows.
\end{proof}

We will also need the following in \S\ref{sec:laurent}:
\begin{lemma}\label{lemma:karolyn2}	
	Let $\Delta$ be a flag complex that is a sphere. 
	For any degree $\bu\in\ZZ^\V$ in the cone $\omega_\phi^\circ=\RR_{\geq 0}\compat_\phi$, we have
	\begin{equation}\label{eqn:karolyn}
\langle e_v,\bu \rangle-\bu_v \geq 0.
\end{equation}
\end{lemma}
\begin{proof}
	It suffices to show \eqref{eqn:karolyn} for $\bu\in\compat_\phi$. If $\bu_v\leq 0$, then the claim is immediate. If instead $\bu_v > 0$, Theorem~\ref{thm:compt1} implies $\bu_v=1$, $\bu^+=e_v+e_w$ for some $w\in \V$ with $\langle e_v,e_w\rangle >0$, and $\langle e_v,\bu^-\rangle =0$. Inequality \eqref{eqn:karolyn} then follows.
\end{proof}

We conclude the section with a result showing that strongly compatible elements of $\compat_\phi$ are especially nice:
\begin{cor}\label{cor:rays}
	Let $\Delta$ be a flag complex that is a sphere with fixed compatibility pairing $\phi$. Then any strongly compatible element $\bu\in\compat_\phi$ generates a ray of the cone $\omega_\phi^\circ=\RR_{\geq 0}\compat_\phi$, and is a primitive element of the semigroup $\ZZ_{\geq 0}\compat_\phi$.
\end{cor}
\begin{proof}
	Fix $\bu\in\compat_\phi$ strongly compatible.
	By Theorem~\ref{thm:compt1}, $\bu^+=e_v+e_w$ for some $v,w\in \V$.
	Suppose we have written
	\[
		\bu=\sum_{\substack{\bu'\in\compat_\phi\\ \bu'\neq \bu}} a_{\bu'} \bu'.
	\]
	for some $a_{\bu'}\in \RR_{\geq 0}$. Applying $\langle e_x,-\rangle$ to both sides for any $x\neq v,w$ and using the strong compatibility of $\bu$, we obtain $a_{\bu'}=0$ for any $\bu'$ whose positive part isn't $e_v+e_w$.

	For the $\bu'$ with positive part $\bu^+=e_v+e_w$, the supports of the negative part $\bu^-$ are all of $\base(v,w)$ by Theorem~\ref{thm:compt1}.
	For such $\bu'\neq \bu$, let $x\in \V$ be such that $\bu'_x\neq \bu_x$;
	by the third claim of Theorem~\ref{thm:compt1}, we have $\bu'_x>\bu_x$.

	Then there exists $y\in\V$ incompatible with $x$ with $y\neq v,w$, and with $y$ compatible with $|\bu^-|\setminus \{x\}$. Then
 $0=\langle e_y,\bu\rangle <\langle e_y,\bu'\rangle$, so it follows from our above expression for $\bu$ that 
also $a_{\bu'}=0$ for this $\bu'$.
\end{proof}

\section{The universal compatible algebra}\label{sec:universal}
\subsection{Functorial description}\label{sec:functor}
Given a flag complex $\Delta$ that is a sphere and a compatibility pairing $\phi$, we will now describe a ring homomorphism $\cB_\phi\to\cS_\phi$ that we call the \emph{universal compatible algebra}. We will first give a functorial description.
	
Let $\omega\subseteq \RR^\V$ be a polyhedral cone contained in $\omega_\phi$, the cone generated by all compatible degrees of $\ZZ^\V$.
Let $\mycat_\omega$ be the category whose objects are finitely generated $\ZZ^\V$-graded commutative $\KK$-algebras $\Lambda$ whose non-zero graded pieces have degrees contained in $\omega$, and such that there exists a linear map $\deg_\Lambda:\ZZ^\V\to \ZZ$ that makes $\Lambda$ into a positively $\ZZ$-graded $\KK$-algebra.
Morphisms are homogeneous $\KK$-algebra homomorphisms of $\ZZ^\V$-degree zero. 
For $\Lambda\in \mycat_\omega$, we denote its unique homogeneous maximal ideal by $\mfm_\Lambda$. 
Let $\Set$ be the category of sets. If $\omega'\subseteq \omega$, then $\mycat_{\omega'}$ is a full subcategory of $\mycat_\omega$.

We will primarily be interested in two choices of $\omega$, namely $\omega=\omega_\phi$,   and
$\omega=\omega_\phi^\circ\subseteq \omega_\phi$, the cone generated by the elements of $\compat_\phi$.
We will denote $\mycat_{\omega_\phi^\circ}$ simply by $\mycat_\phi$.

\begin{rem}\label{rem:omegaphi}
	We can and always will assume that the map $\deg_\Lambda:\ZZ^\V\to \ZZ$ is positive on $\ZZ_{\geq 0}^\V\setminus \{0\}$. Indeed, if $d:\ZZ^\V\to \ZZ$ induces a positive grading of $\Lambda$, then so does $d+k\cdot\deg_\phi$ for any $k\in \ZZ_{\geq 0}$, and for $k$ sufficiently large this will be positive on $\ZZ_{\geq 0}^\V\setminus\{0\}$.
\end{rem}

\begin{rem}
Consider the case $\omega=\omega_\phi^\circ=\RR_{\geq 0}\compat_\phi$. For any $\ZZ^\V$-graded commutative $\KK$-algebra $\Lambda$ whose non-zero graded pieces have degrees contained in $\omega$ and satisfies $\Lambda_0=\KK$, we have that $\Lambda$ belongs to $\mycat_\omega=\mycat_\phi$. Indeed, in this case we can take $\deg_\Lambda=\deg_\phi$ by Remark~\ref{rem:negative}.
\end{rem}

\begin{defn}\label{defn:functor}
With $\Delta,\omega$ as above, we define the functor
	\[
		\bF_{\Delta,\omega}:\mycat_\omega\to \Set
	\]
	as follows. For $\Lambda\in\mycat_\omega$, $\bF_{\Delta,\omega}(\Lambda)$ is the set of all 
	$\ZZ^\V$-homogeneous quotients $\Lambda[\bz]\to \Q$
such that $\Q$ is flat over $\Lambda$ and  $\Q\otimes_\Lambda \Lambda/\mfm_\Lambda= S_\Delta$.
Here, $\Lambda[\bz]=\Lambda[\bz_v\ |\ v\in\V]$.
The functor $\bF_{\Delta,\omega}$ operates on morphisms in the obvious manner.

\end{defn}
\begin{notation}
	When $\omega=\omega_\phi^\circ$, we will simply write $\bF_\phi:=\bF_{\Delta,\omega_\phi^\circ}$.
\end{notation}
\noindent
We will see in Lemma~\ref{lemma:basis} that for $\Q\in\bF_{\Delta,\omega}(\Lambda)$, the condition that $\Q$ is flat over $\Lambda$ is equivalent to $\Q$ being free over $\Lambda$.

The functor $\bF_\phi$ above is representable:
\begin{thm}\label{thm:functorial}
Let $\Delta$ be a flag complex that is a sphere, and $\phi$ a compatibility pairing.
	There exists $\cB_\phi\in \mycat_\phi$ and a free $\cB_\phi$-algebra $\cS_\phi\in\bF_\phi(\cB_\phi)$ such that
	the natural transformation $\Hom_{\mycat_\phi}(\cB_\phi,-)\to \bF_\phi(-)$ sending $\cB_\phi\to\Lambda$ to $\cS_\phi\otimes_{\cB_\phi}\Lambda$ is an isomorphism of functors.
\end{thm}
Theorem~\ref{thm:functorial} will follow from Theorem~\ref{thm:hilbert} below.
The functor $\bF_{\Delta,\omega_\phi}$ is also representable (Theorem~\ref{thm:hilbert}), and can be reconstructed from $\cB_\phi\to\cS_\phi$ as well, see Theorem~\ref{thm:functorial2}.

By general arguments, it follows that $\cB_\phi$ and $\cS_\phi$ are determined up to canonical isomorphism.
We will call $\cB_\phi\to\cS_\phi$ the \emph{universal compatible algebra} associated to $\phi$.
By construction, $\cS_\phi$ has a canonical presentation as a $\cB_\phi$-algebra. We will see below in \S\ref{sec:canonical} that $\cB_\phi$ also has a canonical presentation as a $\KK$-algebra (and hence $\cS_\phi$ does as well).

\subsection{Homogenization}\label{sec:homog}
We will also need homogenized versions of the functors $\bF_{\Delta,\omega}$. Fix some finite index set $\I$,
set $M=\ZZ^\I$, and fix a linear map $\deg_M:\ZZ^\V\to M$ such that for any $\bu\in\ZZ^\V\cap \omega$, $\deg_M(\bu)\in\ZZ_{\geq 0}^\I$.

For $\Lambda\in\C_\omega$, consider the rings 
\[
	\Lambda_M=\Lambda[\by_i\ |\ i\in\I]\qquad \Lambda_M[\bz]=\Lambda_M[\bz_v\ |\ v\in\V].
\]
We extend the $\ZZ^\V$-grading on $\Lambda[\bz]$ to $\Lambda_M[\bz]$ by setting $\deg_\V (\by_i)=0$.
We also define an $M$-grading on $\Lambda_M[\bz]$ 
taking the $M$-degree of any element of $\Lambda$ to be zero,
setting
\[
 \deg_{M}(\by_i)=e_i
\]
and defining the $M$-degree of $\bz_v$ to be $\deg_M (e_v)$.

We differentiate between these two gradings by calling the first the $\ZZ^\V$-grading, and the second the $M$-grading.
Let $I^M_\Delta$ be the ideal of $\KK_M[\bz]$ generated by $I_\Delta$, and set $S^M_\Delta=\KK_M[\bz]/I^M_\Delta$.

\begin{defn}\label{defn:functor2}
We define the functor
	\[
		\bF_{\Delta,\omega}^M:\mycat_\phi\to \Set
	\]
	as follows. For $\Lambda\in\mycat_\omega$, $\bF_{\Delta,\omega}^M(\Lambda)$ is the set of all 
	$\ZZ^\V\oplus M$-homogeneous quotients $\Lambda_M[\bz]\to \Q$
such that $\Q$ is flat over $\Lambda$ and $\Q\otimes_\Lambda \Lambda/\mfm_\Lambda= S_\Delta^M$.
The functor $\bF_{\Delta,\omega}^M$ operates on morphisms in the obvious manner.
\end{defn}
\noindent We note that in the special case $\I=\emptyset$ and $M=0$, $\bF_{\Delta,\omega}^0=\bF_{\Delta,\omega}$.

\begin{thm}\label{thm:functors}
	The map $\KK_M[\bz]\to \KK[\bz]$ given by setting $\by_i=1$ for all $i\in\I$ induces an isomorphism of functors $\bF_{\Delta,\omega}^M\to\bF_{\Delta,\omega}$.
\end{thm}
\noindent We will prove this theorem in the following section. 
\subsection{Gr\"obner bases}\label{sec:grob}
To compare $\bF_{\Delta,\omega}$ and $\bF_{\Delta,\omega}^M$, we will make use of Gr\"obner bases for polynomials with coefficients in rings other than fields, see e.g.~\cite{flag} for details. Consider $\Lambda\in \mycat_\omega$, and let $R$ be a polynomial ring with coefficients in $\Lambda$. Fix a monomial order $\prec$ on $R$, that is, a total order on the set of monomials of $R$ that respects multiplication and has $1$ as its least element. Just as in the classical setting, one can define the initial monomial of any non-zero element of $R$ with respect to $\prec$. Given an ideal $J\subseteq R$, we say that a finite set of \emph{monic} polynomials $\{g_1,\ldots,g_k\}\subseteq J$ is a monic Gr\"obner basis of $J$ with respect to $\prec$ if for every $f\in J$, the initial monomial of $f$ is divisible by the initial monomial of one of the $g_i$'s.

Similar to the classical setting, if $\{g_1,\ldots,g_k\}$ is a monic Gr\"obner basis for $J$, one may use polynomial division to show that $J$ is generated by $g_1,\ldots,g_k$, and $R/J$ is a free $\Lambda$-module with basis consisting of the monomials of $R$ that are not divisible by any of the initial monomials of the $g_i$. 

In the following lemma, we take $R=\Lambda_M[\bz]$. Let $\deg_\Lambda:\ZZ^\V\to \ZZ$ be any linear function inducing a positive grading on $\Lambda$ and which is non-negative on $\ZZ_{\geq 0}^\V$.
We consider any monomial order $\prec$ on $R$ refining the partial order induced by $\deg_\Lambda$: $\by^\bu\bz^\bv\prec \by^{\bu'}\bz^{\bv'}$ if $\deg_\Lambda (\bv) < \deg_\Lambda (\bv')$.

\begin{lemma}\label{lemma:basis}
	Consider $\Q\in \bF_{\Delta,\omega}^M(\Lambda)$. Let $J$ be the kernel of $\Lambda_M[\bz]\to \Q$.
	\begin{enumerate}
		\item \label{claim:1} There is a set of monic polynomials 
\begin{equation*}
	\{\widetilde g\ |\ g\in\GG_\Delta\}
\end{equation*}
forming a monic Gr\"obner basis for $J$ 
with the property that for each $g\in\GG_\Delta$, the initial monomial of $\widetilde g$ is $g$.
\item The algebra $\Q$ is free over $\Lambda_M$. A basis for $\Q$ over $\Lambda_M$ is given by the images of those monomials $\bz^\bv$ for $\bv\in\ZZ_{\geq 0}^\V$ with $|\bv|\in\Delta$.
\end{enumerate}
\end{lemma}
\begin{proof}
 Since $\Q\otimes_\Lambda \mfm_\Lambda=S_\Delta^M$, for any minimal generator $g\in\GG_\Delta$, there is a $\ZZ^\V$-homogeneous element $\widetilde g\in J$
with $\widetilde g\equiv g$ modulo $\mfm_\Lambda$. 
It follows from the $\ZZ^\V$-homogeneity of $\widetilde g$ and the positive grading of $\Lambda$ by $\deg_\Lambda$ that $g$ is the unique monomial of $\widetilde{g}$ of maximal $\deg_\Lambda$-degree. Thus, $\widetilde g$ has initial monomial $g$.
Since the degree zero part of $\Lambda$ is $\KK$, we may in fact take $\widetilde g$ to be monic.

Using polynomial division by the $\widetilde{g}$, we are able to reduce any element of $\Lambda_M[\bz]$ to a $\Lambda$-linear combination of the $\by^\bu\bz^\bv$ with $|\bv|\in \Delta$. Hence, the images of the monomials $\by^\bu\bz^\bv$ for $\bu\in\ZZ_{\geq 0}^\I$, $\bv\in\ZZ_{\geq 0}^\V$ with $|\bv|\in\Delta$ generate $\Q$. We now show that these monomials form a $\KK$-basis over $\Lambda$. 

For any $k\in\NN$, let $\Lambda_k=\Lambda/\mfm_\Lambda^k$; this is Artinian. Then 
$\Q\otimes_\Lambda \Lambda_k$ is flat over $\Lambda_k$, and hence free over $\Lambda_k$ by the vanishing of $\Tor_1^\Lambda(\Q,\Lambda/\mfm_\Lambda)$ and Nakayama's lemma. It follows from this freeness that the images of the above monomials $\by^\bu\bz^\bv$ form a basis of $\Q\otimes_\Lambda \Lambda_k$ over $\Lambda_k$ since they always generate, and form a basis when $k=1$.

We now claim that these monomials even form a basis over $\Lambda$.
Consider any $\ZZ^\V$-homogeneous relation
\[
	\sum_{\bu,\bv} c_{\bu,\bv}\by^\bu\bz^\bv \in J
\]
for $c_{\bu,\bv}\in \Lambda_M[\bz]$.
Then by freeness over $\Lambda_k$ for any $k$, $c_{\bu,\bv}\in \mfm_\Lambda^k+J$. Since $\Lambda$ is positively graded, we conclude that $c_{\bu,\bv}\in J$, and hence the monomials form a $\Lambda$-basis of $\Q$.
The second claim follows.

For the first claim, consider an arbitrary non-zero element $f\in \Lambda_M[\bz]$. Using polynomial division by the $\widetilde g$, we may express $f$ in terms of the $\Lambda_M$-basis above. If the initial monomial of $f$ is not divisible by any of the elements of $\GG_\Delta$, then it follows from the second claim that $f$ is not in $J$. This shows that the $\widetilde g$ form a monic Gr\"obner basis of $J$, i.e.~we have shown the first claim.
\end{proof}

\begin{rem}\label{rem:basis}
Assuming the validity of Theorem~\ref{thm:functorial}, we obtain that a $\cB_\phi$-basis for $\cS_\phi$ is given by the images of those monomials $\bz^\bv$ for $\bv\in\ZZ_{\geq 0}^\V$ with $|\bv|\in\Delta$.
Indeed, this follows from Lemma~\ref{lemma:basis} in the special case of $\omega=\omega_\phi^\circ$ and $M=0$. 
\end{rem}

We now show how to pass back and forth between elements of $\bF_{\Delta,\omega}^M (\Lambda)$ and $\bF_{\Delta,\omega}(\Lambda)$:
\begin{lemma}\label{lemma:homogenize}
Consider $\Lambda\in\mycat_\omega$.
\begin{enumerate}
	\item For $\Q'\in \bF_{\Delta,\omega}^M (\Lambda)$, setting $\by_i=1$ for all $i\in \I$ gives an element $\Q\in \bF_{\Delta,\omega}(\Lambda)$. This gives a map $\bF_{\Delta,\omega}^M(\Lambda)\to \bF_{\Delta,\omega}(\Lambda)$.
	\item For $\Q\in \bF_{\Delta,\omega}(\Lambda)$, let $J$ be the kernel of $\Lambda[\bz]\to \Q$, $J'\subseteq \Lambda_M[\bz]$ its $M$-homogenization, 
		and $\Q'=\Lambda_M[\bz]/J'$. Then $\Q'\in \bF_{\Delta,\omega}^M (\Lambda)$. This gives a map $\bF_{\Delta,\omega}(\Lambda)\to \bF_{\Delta,\omega}^M(\Lambda)$.
	\item These two maps are mutually inverse to one another.
\end{enumerate}
\end{lemma}
\begin{proof}
Throughout the proof, we use a monomial order as described prior to Lemma~\ref{lemma:basis}.
We begin with $\Q'\in \bF_{\Delta,\omega}^M (\Lambda)$. Since $\deg_\V(\by_i)=0$, setting $\by_1=\ldots=\by_m=1$ gives a $\ZZ^\V$-homogeneous $\Lambda[\bz]\to \Q$. By Lemma~\ref{lemma:basis}, the images of the $\bz^\bv$ with $\bv\in\ZZ^\V_{\geq 0}$ and $|\bv|\in\Delta$ form a $\Lambda_M$-basis of $\Q'$, so $\Q'$ is a free as a $\Lambda_M$-module. Hence, $\Q$ is free as a $\Lambda$-module, so $\Q\in \bF_{\Delta,\omega}(\Lambda)$. 

Consider instead $\Q\in \bF_{\Delta,\omega}(\Lambda)$ with $\Q'=\Lambda_M[\bz]/J'$ as described in the statement of the lemma. 
Clearly $\Q'$ is $\ZZ^\V\oplus M$-homogeneous.

Let
\begin{equation}\label{eqn:gb}
\{\widetilde g\ |\ g\in \GG_\Delta\}
\end{equation}
be a monic Gr\"obner basis for $J$ as in Lemma~\ref{lemma:basis} (applying the lemma to the $M=0$ case). 
Since $\deg_M$ is non-negative on the $\ZZ^\V$-degrees of $\Lambda$, and $\widetilde g$ is $\ZZ^\V$-homogeneous, the $M$-degree of $g$ is coordinatewise larger than or equal to the $M$-degree of all other terms of $\widetilde g$. It follows that $g$ is still the leading term of the $M$-homogenization of $\widetilde g$. Using arguments similar to those of \cite[Theorem 4, \S8.4]{clo} one can show that the $M$-homogenization of \eqref{eqn:gb} is a monic Gr\"obner basis for $J'$.
It follows that 
\begin{equation*}\label{eqn:Q'}\Q'\otimes_\Lambda \Lambda/\mfm_\Lambda=S_\Delta^M\end{equation*} 
and that $\Q'$ is a free $\Lambda_M$-module, hence free $\Lambda$-module. We conclude that $\Q'\in\bF_{\Delta,\omega}^M(\Lambda)$.

It is immediate that the induced composition $\bF_{\Delta,\omega}(\Lambda)\to \bF_{\Delta,\omega}^M(\Lambda)\to \bF_{\Delta,\omega}(\Lambda)$ is the identity. The other composition $\bF_{\Delta,\omega}^M(\Lambda)\to \bF_{\Delta,\omega}(\Lambda)\to \bF_{\Delta,\omega}^M(\Lambda)$ is also the identity due to the first claim of Lemma~\ref{lemma:basis} and the above observation that the leading term of $\widetilde g\in J$ remains unchanged under $M$-homogenization.
\end{proof}

We will refer to the maps $\bF_{\Delta,\omega}^M(\Lambda)\to \bF_{\Delta,\omega}(\Lambda)$ and $\bF_{\Delta,\omega}(\Lambda)\to \bF_{\Delta,\omega}^M(\Lambda)$ of Lemma~\ref{lemma:homogenize} as $M$-dehomogenization and $M$-homogenization.
We now prove Theorem~\ref{thm:functors}. 

\begin{proof}[Proof of Theorem~\ref{thm:functors}]
	The maps of $M$-dehomogenization and 	$M$-homogenization from Lemma~\ref{lemma:homogenize} are clearly functorial, and mutually inverse by Lemma~\ref{lemma:homogenize}.
\end{proof}

\subsection{The Multigraded Hilbert scheme}\label{sec:hilbert}
In order to prove the representability of $\bF_\phi$, we will give a different interpretation of the universal compatible algebra in terms of a multigraded Hilbert scheme. This generalizes an idea of Pinkham \cite[\S4]{pinkham}, and is more in line with our previous approach in \cite{clusterdef}.

We will now assume that $\I$ consists of a set of integral generators of the cone dual to $\omega\subseteq \omega_\phi$, and that $\deg_M:\ZZ^\V\to M=\ZZ^\I$ is given coordinatewise by evaluating $\bu\in\ZZ^\V$ at the elements of $\I$. We thus obtain that for $\bu\in\ZZ^\V$, $\deg_M(\bu)\in\ZZ_{\geq 0}^\I$ if and only if $\bu\in \omega$. We will call $M$ the \emph{homogenizing lattice}.

Since $\deg_\phi:\ZZ^\V\to \ZZ$ is in the cone dual to $\omega$ and is positive on the variables $\bz_v$, we conclude that the $M$-graded pieces of $\KK_M[\bz]$ are all finite dimensional, and that $\KK_M[\bz]$ admits a positive grading.
We may thus consider the multigraded Hilbert scheme $\Hilb_{\Delta,\omega}$ parametrizing $M$-homogeneous quotients of $\KK_M[\bz]$ with the same $M$-graded Hilbert function as $S_\Delta^M$, see \cite{HS}.
The scheme $\Hilb_{\Delta,\omega}$ is projective (cf.~\cite[Theorem 1.1]{HS}). It comes with a universal family $\U_{\Delta,\omega}\to\Hilb_{\Delta,\omega}$ whose geometric  fibers are the closed subschemes of $\spec\KK_M[\bz]$ determined by the corresponding point of $\Hilb_{\Delta,\omega}$.

The torus $\TT=\spec \KK[\ZZ^\V]$ acts on $\Hilb_{\Delta,\omega}$. Since $I_\Delta^M$ is a monomial ideal, the quotient $S_\Delta^M$ corresponds to a torus fixed point $[S_\Delta^M]\in \Hilb_{\Delta,\omega}$. 
We will show below in Lemma~\ref{lemma:unique} that  $[S_\Delta^M]\in \Hilb_{\Delta,\omega}$ is contained in a unique $\TT$-invariant affine open subscheme $Z\subseteq \Hilb_{\Delta,\omega}$.
For now, we let $\cB_{\Delta,\omega}$ be the affine coordinate ring of this $Z$; since $Z$ is $\TT$-invariant, $Z$ has a natural $\ZZ^\V$-grading.
Moreover, Lemma~\ref{lemma:unique} will imply that $\cB_{\Delta,\omega}\in\mycat_\omega$.
When we have chosen $\omega$ to be $\omega_\phi^\circ$, we simply write $\cB_\phi:=\cB_{\Delta,\omega_\phi^\circ}$.

Our main result of this section is:
\begin{thm}\label{thm:hilbert}
Let $\Delta$ be a flag complex that is a sphere, $\phi$ a compatibility pairing, $\omega$ a cone contained in $\omega_\phi$.
\begin{enumerate}
	\item The functor $\bF_{\Delta,\omega}$ is represented by $\cB_{\Delta,\omega}$.
	\item The universal object of $\bF_{\Delta,\omega}(\cB_{\Delta,\omega})$ is obtained from the ring of regular functions of the restriction of $\U_{\Delta,\omega}$ to $Z$ by setting $\by_i=1$ for all $i\in\I$.
\end{enumerate}
In particular, the functor $\bF_\phi$ is represented by $\cB_\phi$.
\end{thm}

In order to prove Theorem~\ref{thm:hilbert}, we first note:
\begin{lemma}\label{lemma:homiso}
	The $\ZZ^\V$-graded ring homomorphism $\KK_M[\bz]\to \KK[\bz]$ sending $\by_i$ to $1$ for all $i\in\I$ induces a $\ZZ^\V$-graded isomorphism
\[
	T_{\Hilb_{\Delta,\omega},[S_\Delta^M]}\cong \Hom_{\KK_M[\bz]}(I_\Delta^M,\KK_M[\bz]/I_\Delta^M)_0\cong \bigoplus_{\bu\in \ZZ^\V\cap \omega} \Hom_{\KK[\bz]}(I_\Delta,S_\Delta)_{-\bu}
\]
where the leftmost term is the tangent space of $\Hilb_{\Delta,\omega}$ at $[S_\Delta^M]$, and the $0$ in the second term means degree $0$ in the $M$-grading.
Moreover, the $\ZZ^\V$-degrees $-\bu$ of the non-zero graded pieces of $T_{\Hilb_{\Delta,\omega},[S_\Delta^M]}$ satisfy $\deg_\phi(\bu)>0$.
\end{lemma}
\begin{proof}
	This first isomorphism is 
	\cite[Proposition 1.6]{HS}. For the second isomorphism,
we use the natural isomorphism 
\[\Hom_{\KK_M[\bz]}(I_\Delta^M,\KK_M[\bz]/I_\Delta^M)\cong  \Hom_{\KK[\bz]}(I_\Delta,S_\Delta)\otimes \KK_M.\]
Taking the $M$-degree $0$ part of the right hand side, and then decomposing further by $\ZZ^\V$-degree, we obtain
\[\bigoplus_{\substack{\bu\in \ZZ^\V: \\ \deg_M(\bu)\in \ZZ_{\geq 0}^\I}} \Hom_{\KK[\bz]}(I_\Delta,S_\Delta)_{-\bu}\otimes \by^{\deg_M(\bu)}.
\]
	Using that $\bu\in\ZZ^\V\cap\omega$ if and only if $\deg_M (\bu)\in\ZZ_{\geq 0}^\I$ we obtain that the above is equal to
	\[	\bigoplus_{\bu\in \ZZ^\V\cap \omega} \Hom_{\KK[\bz]}(I_\Delta,S_\Delta)_{-\bu}\]
as desired.
	The claim about $\deg_\phi(\bu)$ follows from Lemma~\ref{lemma:karolyn} and Remark~\ref{rem:negative}.
\end{proof}

We next show:
\begin{lemma}\label{lemma:unique}
	The torus fixed point $[S_\Delta^M]\in \Hilb_{\Delta,\omega}$ is contained in a unique $\TT$-invariant affine open subset $Z\subseteq \Hilb_{\Delta,\omega}$. Moreover, the weights in $\ZZ^\V$ of the $\TT$-action are non-zero and are contained in $\omega$.
\end{lemma}
\begin{proof}
	Since $\Hilb_{\Delta,\omega}$ is projective, it has a $\TT$-invariant affine open cover. In particular, there exists a $\TT$-invariant affine open set $Z$ that contains $p=[S_\Delta^M]$. 

	By Lemma~\ref{lemma:homiso}, the $\TT$-action on the tangent space of $Z$ at $p$ has weights in $-\omega$. Dually, the $\TT$-action on $\mfm_p/\mfm_p^2$ has weights in $\omega$; here $\mfm_p$ is the maximal ideal of $H^0(Z,\CO_Z)$ corresponding to $p$.

Using the $\ZZ$-grading coming from $\deg_\phi$, we obtain a $\KK^*$-action on  
$\mfm_p/\mfm_p^2$, and hence $H^0(Z,\CO_Z)$, with strictly positive weights by Lemma~\ref{lemma:homiso}. 
It follows that any $\KK^*$-orbit of $Z$ contains $p$ in its closure, and $p$ is the unique torus fixed point of $Z$.

This implies the uniqueness of $Z$. The second claim follows from the weights of the $\ZZ^\V$-grading on $\mfm_p/\mfm_p^2$.
\end{proof}

\begin{proof}[Proof of Theorem~\ref{thm:hilbert}]
	We will first relate the functor $\bF_{\Delta,\omega}^M$ to $\Hilb_{\Delta,\omega}$. Let $\U=\U_{\Delta,\omega}$ and set \[\cS'=H^0(\U_{|Z},\CO_\U).\] This is a quotient of $(\cB_{\Delta,\omega})_M[\bz]$, and since $Z=\spec \cB_{\Delta,\omega}$ is $\TT$-invariant, it is $\ZZ^\V$-graded.

	Now consider any $\Lambda\in \mycat_\omega$ and $\Q'\in \bF_{\Delta,\omega}^M(\Lambda)$. Since $\Q'$ is $M$-homogeneous and free over $\Lambda$, by the universal property of the multigraded Hilbert scheme, there is a unique morphism $\spec \Lambda\to \Hilb_{\Delta,\omega}$ such that $\Q'$ consists of the global sections of the pullback of the structure sheaf of $\U$. Moreover, since $\Lambda\to \Q'$ is $\ZZ^\V$-homogeneous, the morphism $\spec \Lambda\to \Hilb_{\Delta,\omega}$ is $\TT$-equivariant. Since the closed point of $\spec \Lambda$ maps to $[S_\Delta^M]$, the image of $\spec \Lambda$ is contained in $Z$.
	In other words, there is a unique $\ZZ^\V$-homogeneous morphism of degree zero $\cB_{\Delta,\omega}\to \Lambda$ such that $\Q'=\cS'\otimes_{\cB_{\Delta,\omega}} \Lambda$.

	The claims of the theorem now follow from Theorem~\ref{thm:functors}.
\end{proof}

\subsection{Changes of coordinates}\label{sec:cchanges}
We have seen in Theorem~\ref{thm:hilbert} that both the functor $\bF_\phi$ and the functor $\bF_{\Delta,\omega_\phi}$ are representable. How is the latter functor related to the universal compatible algebra $\cB_\phi\to\cS_\phi$? We will see that any element of $\bF_{\Delta,\omega_\phi}(\Lambda)$ can be induced from  $\cB_\phi\to\cS_\phi$ after a change of coordinates.

For any $\ZZ^\V$-graded ring $\Lambda$, we let $\Lambda[\theta]=\Lambda[\theta_v\ |\ v\in \V]$ be the polynomial ring over $\Lambda$ with $\deg_\V (\theta_v)=e_v$. We define the $\ZZ^\V$-homogeneous $\Lambda[\theta]$-algebra automorphism $\Theta:\Lambda[\theta,\bz]\to \Lambda[\theta,\bz]$ to be the map sending $\bz_v$ to $\bz_v-\theta_v$. 
Let $\Theta(\cS_\phi[\theta])$ be the quotient of $\cB_\phi[\theta,\bz]$ by the image under $\Theta$ of the kernel of $\cB_\phi[\theta,\bz]\to \cS_\phi[\theta]$.

\begin{thm}\label{thm:functorial2}
Let $\Delta$ be a flag complex that is a sphere, and $\phi$ a compatibility pairing.
The natural transformation $\Hom_{\mycat_{\omega_\phi}}(\cB_\phi[\theta],-)\to \bF_{\Delta,\omega_\phi}$ sending $\cB_\phi[\theta]\to\Lambda$ to $\Theta(\cS_\phi[\theta])\otimes_{\cB_\phi[\theta]}\Lambda$ is an isomorphism of functors.
\end{thm}
Before starting on the proof of this theorem, we give a brief example for the purpose of illustration:
\begin{ex}\label{ex:coordchange}
	Let $\Delta$ be the simplicial complex consisting of two disconnected vertices $v$ and $w$; the corresponding Stanley-Reisner ideal is generated by $\bz_v\bz_w$. We may identify $\cB_\phi$ with the polynomial ring $\KK[t]$ in a single variable, and $\cS_\phi$ with 
	\[\KK[\bz_v,\bz_w]/\langle \bz_v\bz_w-t\rangle.\]

	On the other hand, $\cB_{\Delta,\omega_\phi}$ may be identified with $\KK[t,\theta_v,\theta_w]$, and the universal object in
	$\bF_{\Delta,\omega_\phi}(\cB_{\Delta,\omega_\phi})$ is 
\[\KK[\bz_v,\bz_w]/\langle \bz_v\bz_w-t-\theta_v\bz_w-\theta_w\bz_v+\theta_v\theta_w \rangle.\]
\end{ex}

For the proof of Theorem~\ref{thm:functorial2}, we will use standard results and terminology from deformation theory, such as deformation functors, tangent spaces, obstruction spaces, and smooth maps of functors, see e.g.~\cite[\S3]{manetti}.
	This subsection is unfortunately somewhat technical; the reader may safely skip it if not interested in the proof of Theorem~\ref{thm:functorial2}.

	We first set up some notation. Let $\Art$ be the category of local Artinian rings with residue field $\KK$. We will consider several deformation functors (see e.g.~\cite[\S3.2]{manetti}).
 With $M$ the homogenizing lattice for a cone $\omega\subseteq\omega_\phi$, let
	\[\LHilb_{\Delta,\omega}:\Art\to\Set\]
	be the functor defined on objects by $\LHilb_{\Delta}(\Lambda)$ consisting of $M$-homogeneous quotients $\Q$ of $\Lambda_M[\bz]$, flat over $\Lambda$, with $\Q\otimes_\Lambda (\Lambda/\mfm_\Lambda)=S_\Delta^M$. This is the $M$-homogeneous local Hilbert functor of $S_\Delta^M$; it acts on morphisms in the obvious way. Similarly, let
\[\Def_{\Delta,\omega}:\Art\to\Set\]
be the functor defined on objects by $\Def_{\Delta,\omega}(\Lambda)$ consisting of isomorphism classes of flat $M$-homogeneous $\Lambda$-algebras $\Q$ with a fixed isomorphism $\Q\otimes_\Lambda (\Lambda/\mfm_\Lambda)\cong S_\Delta^M$. This is the $M$-homogeneous deformation functor of $S_\Delta^M$.
We let $\cS_\phi^M$ denote the $M$-homogenization of $\cS_\phi$. By Lemma~\ref{lemma:homogenize}, this is flat over $\cB_\phi$.

When choosing $\omega=\omega_\phi$, we denote the corresponding lattice $M$ by $M_\phi$. Likewise, when choosing $\omega=\omega_\phi^\circ$, we denote the corresponding lattice by $M_\phi^\circ$.
For a $\ZZ^\V$-graded $\KK$-algebra $R$ admitting a positive grading, we let $\Hom_+(R,-)$ be the functor taking $\Lambda\in \Art$ to the set of $\KK$-algebra homomorphisms $R\to \Lambda$ with the preimage of $\mfm_\Lambda$ equal to the homogeneous maximal ideal of $R$.

There is a commutative diagram of deformation functors
\[\begin{tikzcd}
	{\Hom_+(\cB_\phi[\theta],-)} & {\Hom_+(\cB_\phi,-)} \\
	{\LHilb_{\Delta,\omega_\phi}} & {\Def_{\Delta,\omega_\phi}}
	\arrow["a", from=1-1, to=1-2]
	\arrow["c", from=1-1, to=2-1]
	\arrow["d", from=1-2, to=2-2]
	\arrow["b", from=2-1, to=2-2]
\end{tikzcd}\]
that we now describe.

The map $a$ is induced by the inclusion $\cB_\phi \hookrightarrow \cB_\phi[\theta]$. The map $b$ is the obvious forgetful map.
The map $c$ assigns to $\cB_\phi[\theta]\to \Lambda$ the quotient 
\[\Q=\Theta(\cS_\phi[\theta])^{M_\phi}\otimes_{\cB_\phi[\theta]}\Lambda,\]
where $\Theta(\cS_\phi[\theta])^{M_\phi}$ is the $M_\phi$-homogenization of $\Theta(\cS_\phi[\theta])$. This is flat over $\cB_\phi[\theta]$ via Lemma~\ref{lemma:homogenize}. 
Similarly, the map $d$ assigns to $\cB_\phi\to \Lambda$ the quotient
\[\Q=\cS_\phi^{M_\phi}\otimes_{\cB_\phi}\Lambda.\]
The commutativity of the diagram follows from these descriptions.

We also note that by Theorem~\ref{thm:hilbert} we have an isomorphism
\begin{align*}
&	&\psi_1:\Hom_+(\cB_\phi,-)&\to \LHilb_{\Delta,\omega_\phi^\circ}&
\end{align*}
sending $\cB_\phi\to \Lambda$ 
to \[\cS_\phi^{M_\phi^\circ}\otimes_{\cB_\phi}\Lambda 
.\]

\begin{lemma}\label{lemma:T1} The map $c:\Hom_+(\cB_\phi[\theta],-)\to \LHilb_{\Delta,\omega_\phi}$ induces an isomorphism on tangent spaces.
\end{lemma}
\begin{proof}
	On the one hand, by Lemma~\ref{lemma:homiso} applied with $\omega=\omega_\phi$ we may identify the tangent space of
	$\LHilb_{\Delta,\omega_\phi}$ with \[\bigoplus_{\bu\in\ZZ^\V\cap \omega_\phi} \Hom_+(I_\Delta,S_\Delta)_{-\bu}.\] On the other hand
the tangent space of $\Hom_+(\cB_\phi[\theta],-)$ may be identified with the direct sum 
\[\bigoplus_{\bu\in\ZZ^\V\cap \omega_\phi^\circ} \Hom_+(I_\Delta,S_\Delta)_{-\bu}\oplus \bigoplus_{v\in\V} \Hom_+(I_\Delta,S_\Delta)_{-e_v},\]
with the first summand coming from $\Hom_+(\cB_\phi,-)$, the isomorphism $\psi_1$, and Lemma~\ref{lemma:homiso} applied to $\omega=\omega_\phi^\circ$, and the second summand coming from the coordinates $\theta_v$. 
Using Lemma~\ref{lemma:karolyn} we obtain an isomorphism between these two tangent spaces; it is straightforward to check that it is compatible with the map $c$.
\end{proof}

Similar to in Lemma~\ref{lemma:homiso}, we have the following:
\begin{lemma}\label{lemma:T2a}
	For any cone $\omega\subseteq \omega_\phi$ with corresponding homogenizing lattice $M$, a complete obstruction space (cf.~\cite[\S3.6]{manetti})
	for both $\LHilb_{\Delta,\omega}$ and $\Def_{\Delta,\omega}$ is given by
\[
	T^2(S_\Delta^{M})_0\cong \bigoplus_{\bu\in \ZZ^\V\cap \omega_\phi} T^2(\Delta)_{-\bu},
\]
where the $0$ on the left hand side means degree $0$ with respect to the $M$-grading.
\end{lemma}
\begin{proof}
A complete obstruction space  for  both $\Def_{\Delta,\omega}$ and $\LHilb_{\Delta,\omega}$ is given by $T^2(S_\Delta^M)_0$, the $M$-degree $0$ piece of the second cotangent cohomology of the $\KK$-algebra $S_\Delta^M$, see e.g.~\cite[Proof of Proposition 3.1.12]{sernesi}.
The isomorphism in the lemma follows from e.g.~\cite[Proposition 1.3]{associahedron}.
\end{proof}
\begin{lemma}\label{lemma:T2}
	The map $d:\Hom_+(\cB_\phi[\theta],-)\to \Def_{\Delta,\omega_\phi}$ induces an injection on universal obstruction spaces (cf. \cite[Definition 3.6.6]{manetti}).
\end{lemma}
\begin{proof}
	By Lemma~\ref{lemma:T2a}, we have complete obstruction spaces for $\Hilb_{\Delta,\omega_\phi^\circ}$ and $\Def_{\Delta,\omega_\phi}$
	given by 
	\[\bigoplus_{\bu\in \ZZ^\V\cap \omega_\phi^\circ} T^2(\Delta)_{-\bu}\qquad\textrm{and}\qquad \bigoplus_{\bu\in \ZZ^\V\cap \omega_\phi} T^2(\Delta)_{-\bu}.\]
 
We claim that under these identifications and the isomorphism $\psi_1$, the inclusion induced by $\omega_\phi^\circ\subseteq \omega_\phi$
gives a map of obstruction spaces compatible with $d$. 
For any $\eta:\cB_\phi\to\Lambda$ and any principal extension $\Lambda'\to \Lambda$, the obstruction class for $\Hom_+(\cB_\phi,-)\cong \LHilb_{\Delta,\omega_\phi^\circ}$ is computed by 
taking the image in $T^2(\Delta)$ of the $M_\phi^\circ$-dehomogenization of the product of first and second syzygy matrices for $\cS_\phi^{M_\phi^\circ}$ after first base changing to $\Lambda$ and taking arbitrary lifts to $\Lambda'$.
The obstruction class of $d(\eta)$ along the extension $\Lambda'\to\Lambda$ for the functor $\Def_{\Delta,\omega_\phi}$ is computed in a similar fashion, but with $M_\phi$-homogenization and dehomogenization instead of $M_\phi^\circ$. See the description of the map $d$ above. 

Both of these classes agree with simply taking the class in $T^2(\Delta)$ of the product of first and  second syzygy matrices for $\cS_\phi$ after first base changing to $\Lambda$ and taking arbitrary lifts to $\Lambda'$. Indeed, by an argument similar to in the proof of Lemma~\ref{lemma:homogenize}, the $M$-homogenization of appropriately chosen first and second syzygy matrices for $\cS_\phi$ give first and second syzygy matrices for $\cS_\phi^M$, where $M=M_\phi,M_\phi^\circ$. The compatibility with $d$ follows.

The claim of the lemma now follows from the universal property of the universal obstruction space.
\end{proof}

\begin{proof}[Proof of Theorem~\ref{thm:functorial2}]
	We first observe that $a$ is smooth, since $B_\phi[\theta]$ is smooth over $\B_\phi$. This implies that the induced map of universal obstruction spaces is injective by \cite[Corollary 3.6.10]{manetti}. By Lemma~\ref{lemma:T2} and the commutativity of the diagram of functors, we obtain that $d\circ a=b\circ c$ induces an injection of universal obstruction spaces, hence so does $c$. But since $c$ had surjective differential by Lemma~\ref{lemma:T1}, we obtain again by \cite[Corollary 3.6.10]{manetti} that $c$ is a smooth map of functors. 

	Since $\Theta(\cS_\phi[\theta])$ is $\ZZ^\V$-homogeneous and flat over $\B_\phi[\theta]$, by Theorem~\ref{thm:hilbert} we have a corresponding $\ZZ^\V$-homogeneous homomorphism
	\[
		c^*:\B_{\Delta,\omega_\phi}\to \B_\phi[\theta].
	\]
The map of functors $c$ is obtained by precomposing with $c^*$, and then applying the isomorphism 
	\[
		\LHilb_{\Delta,\omega_\phi}\cong \Hom_+(\cB_{\Delta,\omega_\phi},-).
	\]
Since $c$ is smooth with bijective differential, it follows that the map induced by $c^*$ after completion at homogeneous maximal ideals is an isomorphism, see e.g. \cite[Proof of Theorem 2.11(2)]{schlessinger}. 

	By Lemma~\ref{lemma:completion} below, this implies that $c^*$ itself is an isomorphism.
Precomposing with $c^*$, we thus obtain an isomorphism
\[
	\Hom_{\C_{\omega_\phi}}(\B_\phi[\theta],-)\to \Hom_{\C_{\omega_\phi}}(\B_{\Delta,\omega_\phi},-)\cong \bF_{\Delta,\omega_\phi}
\]
as desired.
\end{proof}

	\begin{lemma}\label{lemma:completion}
Let $R_1,R_2$ be positively graded $\KK$-algebras with a $\ZZ$-homogeneous homorphism	$f:R_1\to R_2$.
Suppose that the induced map
\[
	\widehat{f}:\widehat{R_1}\to\widehat{R_2}
\]
between the completions at their homogeneous maximal ideals is an isomorphism. Then $f$ is an isomorphism.
	\end{lemma}
	\begin{proof}
		For $i=1,2$, let $\mfm_i$ denote the homogeneous maximal ideal of $R_i$. Since $R_i$ is positively graded, $\bigcap_{j\geq 0}\mfm_i^j=0$ so the natural map $R_i\to \widehat{R_i}$ is injective; we will identify $R_i$ with a subring of $\widehat{R_i}$.
	Moreover, since elements of $\mfm_i$ have positive degrees, the degree $k$ homogeneous piece of $\widehat{R_i}$ is exactly the degree $k$ homogeneous piece of $R_i$. The claim now follows from the assumption that $f$ is $\ZZ$-homogeneous.
	\end{proof}

	\subsection{Unobstructedness}\label{sec:unobstructed}
We now give a sufficient criterion for $\cB_\phi$ to be a polynomial ring:
\begin{prop}\label{prop:unobstructed}
	Suppose that for every $\bu\in\ZZ^\V\cap \omega_\phi^\circ$, $T^2_{-\bu}(\Delta)=0$. Then $\cB_\phi$ is a polynomial ring.
\end{prop}
\begin{proof}
	By Lemma~\ref{lemma:T2a}, 
	\[
		\bigoplus_{\bu\in \ZZ^\V\cap \omega_\phi^\circ} T^2_{-\bu}(\Delta)
	\]
	is an obstruction space for the local multigraded Hilbert functor $\LHilb_{\Delta,\omega_\phi^\circ}$. By hypothesis, this vanishes, which implies that
	 $\spec \cB_\phi$ is smooth at the homogeneous maximal ideal. Because $\deg_\phi$ gives $\cB_\phi$ a positive grading, it follows that $\cB_\phi$ must be a polynomial ring.
\end{proof}

\begin{rem}\label{rem:unobstructed}
As a special case of Proposition~\ref{prop:unobstructed}, $T^2(\Delta)=0$ implies that $\cB_\phi$ is a polynomial ring.

	In previous work, we showed that $T^2(\Delta)=0$ when $\Delta$ is the cluster complex of any skew-symmetric cluster algebra of finite cluster type \cite[Theorem 1.2.1]{clusterdef}, generalizing a result of \cite{associahedron}. 
	In future work, we will show that $T^2(\Delta(A))=0$ when $A$ is a Nakayama algebra with $n$ distinct isomorphism classes of indecomposable projective modules, at most one of which has length larger than $n-1$ \cite{paper2}.
\end{rem}
\subsection{Explicit construction}\label{sec:explicit}
We now partially describe a more explicit construction of the universal compatible algebra $\cB_\phi\to\cS_\phi$. Among other benefits, this will give us a canonical presentation $\KK[\bt]\to \cB_\phi$ of $\cB_\phi$.

Set 
\[
	\KK[\bt]=\KK[\bt_\bu\ |\ \bu\in \compat_\phi]
\]
equipped with the $\ZZ^\V$-grading $\deg_\V(\bt_\bu)=\bu$, and let $\mfm$ be the homogeneous maximal ideal.
We let $M$ be the homogenizing lattice with respect to $\omega_\phi^\circ$, and consider the trivial $M$-grading on $\KK[\bt]$.

For $g\in \GG_\Delta$, set
\[g_1:=g-\sum_{\bu\in\compat_\phi}\bt_\bu\cdot\lambda_\bu(g)\cdot \by^{\deg_M(\bu)},\]
see Remark~\ref{rem:explicitt1} for $\lambda_\bu$ and the start of \S\ref{sec:hilbert} for $\deg_M$. 
The element $g_1$ is homogeneous with respect to the $\ZZ^\V\oplus M$-grading, since $\deg_\V(\lambda_\bu(g))=\deg_\V(g)-\bu$.
Moreover, 
\[
	\KK[\bt]/\mfm^2\to \KK_M[\bt,\bz]/\langle g_1\rangle_{g\in\GG_\Delta}+\mfm^2 
\]
is a free homomorphism of $\KK$-algebras.

Following \cite{stevens,iltenjsag}, one can inductively construct $\ZZ^\V\oplus M$-homogeneous $g_k\in\KK[\bt,\by,\bz]$ and $J_k\subseteq\KK[\bt]$ so that 
$g_{k+1}\equiv g_k$ and $J_{k+1}\equiv J_k$ modulo $\mfm^{k+1}$,
		\[
			\KK_M[\bt,\bz]/\langle g_k\rangle_{g\in\GG_\Delta} + \langle J_k+\mfm^{k+1} \rangle
		\]
		is free over
			\[
				\KK[\bt]/(J_k+\mfm^{k+1}),
			\]
			and at each step $J_k$ is chosen minimally with respect to this property, with in particular $J_{1}=0$.
This is algorithmically implemented in the \verb+VersalDeformations+ package \cite{iltenjsag} of \emph{Macaulay2} \cite{M2}.

Fortunately, this process will terminate:
	\begin{lemma}\label{lemma:stabilize}
		For $k$ sufficiently large, $J_{k+1}=J_k$, and $g_{k+1}=g_k$ for $g\in\GG_\Delta$.
	\end{lemma}

	\begin{proof}
		By Hilbert's basis theorem for power series, it follows that $\ZZ^\V$-degrees of the minimal homogeneous generators of $J_k$ must be contained in some fixed finite set. Since $\KK[\bt]$ is positively graded by $\deg_\phi$, there are thus only finitely many possible monomials that can occur in the minimal homogeneous generators of $J_k$, regardless of $k$. It follows that $J_k$ must stabilize.

		The $\ZZ^\V\oplus M$-homogeneity and positive grading of $\KK[\bt]$ similarly force the $g_k$ to stabilize.
	\end{proof}
	We define $J_{\infty}$ and $g_{\infty}$ to be $J_k$ and $g_k$ for $k$ sufficiently large as in Lemma~\ref{lemma:stabilize}.

	\begin{prop}
		For $g\in\GG_\Delta$, let $\overline{g}_{\infty}$ be obtained from $g_{\infty}$ by $M$-dehomogenization, i.e. by setting $\by_i=1$ for all $i\in\I$. Then
\[
	\KK[\bt]/J_\infty\to \KK[\bt,\bz]/\langle \overline{g}_{\infty}\rangle_{g\in\GG_\Delta} + \langle J_\infty\rangle
\]
is the universal compatible algebra associated to $\phi$.
	\end{prop}
	\begin{proof}
		For every $k>0$, the freeness of the quotient \[\KK_M[\bt,\bz]/\langle g_k\rangle_{g\in\GG_\Delta} + \langle J_k+\mfm^{k+1} \rangle\] induces a $\ZZ^\V$-graded homomorphism $\B_\phi\to \KK[\bt]/J_\infty+\mfm^{k+1}$ by Theorem~\ref{thm:hilbert}; these homomorphisms are compatible with the natural projection maps as $k$ varies.
		Since these homomorphisms are $\ZZ^\V$-graded and $\B_\phi$ and $\KK[\bt]$ are both positively graded, this lifts to a 
$\ZZ^\V$-graded homomorphism
$f:\B_\phi\to \KK[\bt]/J_\infty$. Under this homomorphism, we have
 \[\KK_M[\bt,\bz]/\langle g_k\rangle_{g\in\GG_\Delta} + \langle J_\infty \rangle
=
H^0(\U_{|Z},\CO_\U)\otimes_{\cB_\phi} \KK[\bt]/J_\infty.
 \] 

		Following e.g.~\cite[Proof of Theorem 16.2]{hartshorne},  $\KK[\bt]/J_\infty$ pro-represents $\LHilb_{\Delta,\omega_\phi^\circ}$, the local multigraded Hilbert functor
		at $[S_\Delta^M]$. This means that the map induced by $f$ after completing at the homogeneous maximal ideals is an isomorphism. Lemma~\ref{lemma:completion} then implies that $f$ itself is an isomorphism.
We may now apply Theorem~\ref{thm:hilbert} to conclude.
	\end{proof}

	\begin{rem}
Above, we have explicitly constructed $\cB_\phi\to\cS_\phi$ by lifting $M$-homogenized first order deformations $g_1$ of the $g\in\GG_\Delta$, then dehomogenizing by setting $\by_i=1$. In fact, we could have saved ourselves the homogenization and dehomogenization, working instead with
\[\overline g_1:=g-\sum_{\bu\in\compat_\phi}\bt_\bu\cdot\lambda_\bu(g)\]
in $\KK[\bt,\bz]$ for $g\in\GG_\Delta$, and then lifting these to $\overline g_k\in\KK[\bt,\bz]$.

Indeed, this follows from Lemma~\ref{lemma:homogenize} applied in both directions at each stage of the lifting. We leave the details to the reader.
	\end{rem}

	\section{Properties of the universal compatible algebra}\label{sec:properties}
	\subsection{Canonical coordinates}\label{sec:canonical}
	We may use the explicit construction of \S\ref{sec:explicit} above to show that there is a \emph{canonical} presentation $\KK[\bt]\to \cB$. Indeed, the only choices made in the above construction of $\cB=\KK[\bt]/J_\infty$ were in the choice of each lift $g_{k+1}$ of $g_k$. Let $M$ be the homogenizing lattice for $\omega_\phi^\circ$.
We then have the following:

\begin{lemma}
Given $g_k$ for each $g\in \GG_\Delta$ such that 
$\KK_M[\bt,\bz]/\langle g_k\rangle_{g\in\GG_\Delta} + \langle J_k+\mfm^{k+1} \rangle
		$
		is free over
		$\KK[\bt]/\langle J_k+\mfm^{k+1}\rangle$,
		there is a unique choice of $g_{k+1}$ such that 
		$\KK_M[\bt,\bz]/\langle g_{k+1}\rangle_{g\in\GG_\Delta} + \langle J_{k+1}+\mfm^{k+2} \rangle
		$
		is free over
		$\KK[\bt]/\langle J_{k+1}+\mfm^{k+2} \rangle$ and each $g_{k+1}-g_k$ has the fewest possible number of terms.
\end{lemma}
\begin{proof}
Clearly we can replace any set of lifts of the $\{g_k\}_{g\in \GG_\Delta}$ by the lifts where we only include those terms not in the ideal generated by $\mfm^{k+2}$.
		Fix one such set of lifts $\{g'\}_{g\in \GG_\Delta}$. 
	Then any other set of lifts $\{g''\}_{g\in \GG_\Delta}$ is of the form
	\[
g''=g'+\sum_{
	\substack{
		\bv\in \ZZ_{\geq 0}^{\compat_\phi}\\
		\bt^\bv\in\mfm^{k+1}\setminus\mfm^{k+2}
	}}
	\bt^\bv\psi_\bv(g)
	\]
	where $\psi_\bv\in \Hom(I_\Delta^M,S_\Delta^M)$
	has $M$-degree zero and $\ZZ^\V$-degree $-\deg_\V (\bt^\bv)$, and we treat $\psi_\bv(g)$ as an element of $\KK_M[\bz]$ by writing it in its normal form, see e.g.~\cite[Theorem 6.2]{hartshorne}.

	Following the isomorphism from Lemma~\ref{lemma:homiso}, we have that
	\[\psi_\bv(g)=\overline \psi_\bv(g)\by^{-\deg_M(\deg_\V (\bt^\bv))},\]
	where 
$\overline\psi_\bv\in \Hom(I_\Delta,S_\Delta)$ also has $\ZZ^\V$-degree $-\deg_\V (\bt^\bv)$.
Such $\overline\psi_\bv$ thus must live in degrees $-\bu$ for $\bu\in\omega_\phi^\circ$. By Lemma~\ref{lemma:karolyn}, 
$\Hom(I_\Delta,S_\Delta)_{-\bu} \cong T^1(\Delta)_{-\bu}$ for such $\bu$, and by Remark~\ref{rem:explicitt1} such $\overline\psi_\bv$ only act on the lift of a single element $g$ of $\GG_\Delta$, and by changing a single monomial. It follows that we may start with a set of lifts $\{g'\}_{g\in\GG_\Delta}$ and act as appropriately by such $\overline\psi_\bv$ to remove as many terms as possible; the result is the unique set of lifts $\{g_{k+1}\}_{g\in\GG_\Delta}$ as desired.
	\end{proof}

	Our canonical choice of lifts $g_{k+1}$ of the $g_k$ 
	results in a canonical choice of generators for the ring $\cB_\phi$, that is, a canonical surjection $\KK[\bt]\to \cB_\phi$. 
In geometric terms, this gives a canonical embedding of $\spec \cB_\phi$ in $\Aff^{\#\compat_\phi}$.
Going forwards, we will consider this canonical surjection $\KK[\bt]\to \cB_\phi$ as part of the data of the universal compatible algebra $\cB_\phi\to\cS_\phi$.
\begin{rem}\label{rem:minimallift}
	Using the above canonical choice of lifts $g_{k+1}$ results in the following property of the polynomials $\overline g_\infty$ generating the kernel of $\cB_\phi[\bz]\to \cS_\phi$. Let $\bu\in \compat_\phi$ with $\bu^+=e_v+e_w$. Then for $g=\bz_v\bz_w\in \GG_\Delta$, the only monomial of $\overline g_\infty$ with $\bz$-part equal to $\bz^{\bu_-}$ is the monomial $\bt_\bu\bz^{\bu_-}$.
\end{rem}
\subsection{The Laurent phenomenon}\label{sec:laurent}
Let $\Delta$ be a flag complex that is a sphere. Let $\Lambda$ be a $\KK$-algebra.
\begin{defn}\label{defn:laurent}
	We say that a $\Lambda$-algebra $\Q$ arising as a quotient of $\Lambda[\bz_v\ |\ v\in\V]$ satisfies the \emph{Laurent phenomenon} (with respect to $\Delta$) if for every maximal  face $f\in \Delta$, the map
	\begin{equation}\label{eqn:laurent}
		\Lambda[\bz_v\ |\ v\in f]_{\bz^f}\to \Q_{\bz^f}
	\end{equation}
	is an isomorphism. Here, $\bz^f$ is the product of the variables corresponding to the vertices of $f$, and $\Q_{\bz^f}$ is the ring obtained from $\Q$ by inverting $\bz^f$.
\end{defn}

\begin{rem}
Suppose that $\Q$ is an integral domain.
For any maximal face $f\in \Delta$, the set $\{\overline{\bz}_v\ |\ v\in f\}$ is algebraically independent over $\Lambda$, where $\overline \bz_v$ denotes the image of $\bz_v$ in $\Q$ (cf.~Remark~\ref{rem:basis}). We may thus view the polynomial ring
$\Lambda[\bz_v\ |\ v\in f]$ as a subring of $\Q$, and hence the Laurent polynomial ring 
$\Lambda[\bz_v^{\pm 1}\ |\ v\in f]$ as a subring of $\Frac(\Q)$, the field of fractions of $\Q$. The map of \eqref{eqn:laurent} being an isomorphism is equivalent to $\Q$ being contained in $\Lambda[\bz_v^{\pm 1}\ |\ v\in f]$ (viewed as a subring of $\Frac(\Q)$).
This aligns with the more classical notion of the Laurent phenomenon from \cite{fzi}.
\end{rem}

\begin{thm}\label{thm:laurent}
	Let $\Delta$ be a flag complex that is a sphere, equipped with compatibility pairing $\phi$. Let 
$\Lambda\in\mycat_\phi$, and $\Q\in \bF_\phi(\Lambda)$. Then $\Q$ satisfies the Laurent phenomenon. In particular, for $\cB_\phi\to\cS_\phi$ the universal compatible algebra, $\cS_\phi$ satisfies the Laurent phenomenon.
\end{thm}
\begin{proof}
Fix a maximal face $f\in\Delta$.
We first show that \eqref{eqn:laurent} is injective. Indeed, since the images of $\{\bz_v\}_{v\in f}$ are part of a $\Lambda$-basis for $\Q$ by Lemma~\ref{lemma:basis}, the map
$\Lambda[\bz_v\ |\ v\in f]\to \Q$ is certainly injective. The injectivity of \eqref{eqn:laurent} follows, since localization is exact.

We now show surjectivity.
Let $\W\subseteq \V$ consist of those $w\in \V$ such that the image of $\bz_w$ in $\Q_{\bz^f}$ lies in the image of $\Lambda[\bz_v^{\pm 1}\ |\ v\in f]$. We need to show $\W=\V$.
For $k\in \ZZ_{\geq 0}$, set 
\[
	\V(f,k)=\{v\in \V\ |\ \phi_f(e_v) \leq k\},
\]
cf.~\eqref{eqn:degf}.
Clearly $f=\V(f,0)$ since $f$ is a facet, so $\V(f,0)\subseteq \W$.

We now show by induction that $\V(f,k)\subseteq \W$ for all $k$. Indeed, suppose that $\V(f,k)\subseteq \W$. Consider any $v\in \V(f,k+1)\setminus \V(f,k)$. 
Then there exists $v'\in f$ such that $v,v'$ are not compatible. Thus, $g=\bz_v\bz_{v'}\in\GG_\Delta$ and we may consider
$\widetilde g$ as in Lemma~\ref{lemma:basis} with initial monomial $g$ that is part of a monic Gr\"obner basis for $I$: 
\[
	\widetilde{g}=\bz_v \bz_{v'}-\sum_i c_i\bz^{\beta_i}
\]
where the $\beta_i\in\ZZ_{\geq 0}^\V$ and the $c_i\in\Lambda$ are homogeneous of $\ZZ^\V$-degree $e_v+e_v'-\beta_i\neq 0$.

Fix $i$, and let 
\[
	\gamma:=\deg_\V (c_i)=e_v+e_{v'}-\beta_i
\]
Then $\gamma$ is in $\omega_\phi^\circ$, so there are some $b_\bu\in \QQ_{\geq 0}$ such that 
\[
	\gamma=\sum_{\bu\in\compat_\phi} b_\bu \bu.
\]

Since $g=\bz_v\bz_{v'}$ is the initial monomial of $\widetilde g$, it does not divide $\bz^{\beta_i}$. We claim that in fact, $\bz_{v'}$ does not divide $\bz^{\beta_i}$. Suppose it does divide $\bz^{\beta_i}$. Then $\gamma_w\leq 0$ for all $w\neq v$. Moreover, $\bz_v$ cannot divide $\bz^{\beta_i}$, so $\gamma_v=1$. We compute
\[
	\langle e_{v},\gamma\rangle -\gamma_{v}\leq 0-1=-1.
\]
This contradicts \eqref{eqn:karolyn} of Lemma~\ref{lemma:karolyn2}.

By the previous paragraph and Theorem~\ref{thm:compt1}, it follows that 
there is some $\bu\in\compat_\phi$ with $\bu^+=e_y+e_{v'}$ and $b_\bu> 0$. We necessarily have that $y$ is not compatible with $v'$.
This means that 
\begin{align*}
	\phi_f(\beta_i) 
	&=\phi_f(e_v+e_{v'})-\phi_f(\gamma)\\
	&\leq \phi_f(e_v+e_{v'})-\phi_f(b_\bu \bu)\\
	&\leq (k+1)
	-\langle e_{v'},b_\bu \bu\rangle\\
	&\leq (k+1)-b_\bu < k+1.
\end{align*}
We conclude that the vertices of $\V$ corresponding to factors of $\bz^{\beta_i}$ must belong to $\V(f,k)\subseteq \W$. Applying to all $i$, the class of 
\[
\sum_i c_i\bz^{\beta_i}
\]
belongs to the image of $\Lambda[\bz_v^{\pm 1}\ |\ v\in f]$. But then so does
\[
	\bz_v\equiv \bz_{v'}^{-1}\left(\sum_i c_i\bz^{\beta_i}\right)
\]
so $v\in \W$ as desired.

Since $\V(f,k)\subseteq \W$ for all $k$ and $\V=\bigcup_k \V(f,k)$, we conclude that $\V=\W$.
\end{proof}

\begin{ex}
	We illustrate how the universal compatible algebra $\cS$ from Example~\ref{ex:introex} satisfies the Laurent phenomenon. Take for instance the face 
	\[
		\{P_2\to P_1, P_3[1], P_2[1]\}.
	\]
	Then in the localization of $\cS$ by $\bz_{_{P_2\to P_1}}\bz_{_{P_2[1]}}\bz_{_{P_3[1]}}$, we have 
\begin{align*}
	&\bz_{_{P_1}}&\equiv&\bt_{3}\bz_{_{P_2\to P_1}}\bz_{_{P_2[1]}}^{-1}\\
	&\bz_{_{P_3}}&\equiv&\bt_{1}\bt_{2}\bz_{_{P_3[1]}}^{-1}\\
	&\bz_{_{P_1[1]}}&\equiv&\bt_{4}\bz_{_{P_2[1]}}\bz_{_{P_2\to P_1}}^{-1}\\
	&\bz_{_{P_2}}&\equiv&(\bt_{7}\bz_{_{P_1[1]}}\bz_{_{P_3}}+\bt_{2}\bt_{6}\bz_{_{P_1[1]}}+\bt_{3}\bt_{8}\bz_{_{P_3}}+\bt_{2}\bt_{3}\bt_{5})\bz_{_{P_2[1]}}^{-1}\\
	&&\equiv&\bt_{1}
\bt_{2}\bt_{4}\bt_{7}\bz_{_{P_2\to P_1}}^{-1}
\bz_{_{P_3[1]}}^{-1}
	+\bt_{2}\bt_{4}\bt_{6}\bz_{_{P_2\to P_1}}^{-1}
	+\bt_{1}\bt_{2}\bt_{3}\bt_{8}\bz_{_{P_3[1]}}^{-1}\bz_{_{P_2[1]}}^{-1}
	+\bt_{2}\bt_{3}\bt_{5}\bz_{_{P_2[1]}}^{-1}\\
	&\bz_{_{P_3\to P_2}}&\equiv&(\bt_{6}\bz_{_{P_3[1]}}\bz_{_{P_1[1]}}+\bt_{3}\bt_{5}\bz_{_{P_3[1]}}+\bt_{1}\bt_{7}\bz_{_{P_1[1]}}+\bt_{1}\bt_{3}\bt_{8})\bz_{_{P_2[1]}}^{-1}\\
	&&\equiv&\bt_{4}\bt_{6}\bz_{_{P_3[1]}}\bz_{_{P_2\to P_1}}^{-1}
	+\bt_{3}\bt_{5}\bz_{_{P_3[1]}}\bz_{_{P_2[1]}}^{-1}
	+
	\bt_{1}\bt_{4}\bt_{7}\bz_{_{P_2\to P_1}}^{-1}
	+
	\bt_{1}\bt_{3}\bt_{8}\bz_{_{P_2[1]}}^{-1}
	      \end{align*}
	      For each variables listed, the first equality comes from the obvious choice of syzygy of $\cS$ from Table~\ref{table:exR}. For the last two variables, the second equalities come from substituting in our expressions for $\bz_{_{P_3}}$ and $\bz_{_{P_1[1]}}$.
\end{ex}

\begin{rem}
	Christopher Manon has communicated to us that the universal compatible algebra may fall within the framework of \cite{polyptych}, and that in this setting, there is a general argument showing the Laurent phenomenon.
\end{rem}

\begin{rem}
	The analog of Theorem~\ref{thm:laurent} need not hold for arbitrary $\Lambda\in \mycat_{\omega_\phi}$ and $\Q\in\bF_{\Delta,\omega_\phi}(\Lambda)$. Indeed, the $\KK[t,\theta_v,\theta_w]$-algebra 
\[\KK[\bz_v,\bz_w]/\langle \bz_v\bz_w-t-\theta_v\bz_w-\theta_w\bz_v +\theta_v\theta_w \rangle.\]
of Example~\ref{ex:coordchange} does not satisfy the Laurent phenomenon, since
\[
\bz_w=(t+\theta_w\bz_v-\theta_v\theta_w)/(\bz_v-\theta_v)
\]
is not in $\KK[t,\theta_v,\theta_w][\bz_v^\pm 1]$.

This failure of Theorem~\ref{thm:laurent} for $\mycat_{\omega_\phi}$ is one indication of how the cone $\omega_\phi^\circ$ is better behaved than the cone $\omega_\phi$.
\end{rem}

\subsection{Reducedness}\label{sec:reduced}
We show that $\cS_\phi$ frequently has trivial nilradical:
\begin{thm}\label{thm:reduced}
	Let $\Delta$ be a flag complex that is a sphere, equipped with compatibility pairing $\phi$. Let 
$\Lambda\in\mycat_\phi$, and $\Q\in \bF_\phi(\Lambda)$. If $\Lambda$ has trivial nilradical, then so does $\Q$. In particular, if $\cB_\phi$ has trivial nilradical, then so does $\cS_\phi$. This holds for instance when $T^2(\Delta)=0$.
\end{thm}
\begin{proof}
	The second claim is a direct consequence of the first. The second claim applies when $T^2(\Delta)=0$ by Remark~\ref{rem:unobstructed}. We now show the first claim.

	We argue geometrically, using the flat morphism $\pi:\spec \Q\to \spec \Lambda$. The fiber over $\mfm_\Lambda$ is $\spec S_\Delta$, which is reduced. The set of all $x\in \spec \Q$ for which the fiber $\pi^{-1}(\pi(x))$ is non-reduced at $x$ is closed (cf.~\cite[12.1.1.vii]{egaiv3}) and $\TT$-invariant. Hence, it must be empty, since the positive grading on $\Q$ implies that every closed $\TT$-invariant set intersects the fiber over $\mfm_\Lambda$. The claim now follows from \cite[3.3.5]{egaiv2}.
\end{proof}

\subsection{The Gorenstein property}\label{sec:gorenstein}
We show that $\cB_\phi\to \cS_\phi$ frequently has an additional desirable property.
\begin{thm}\label{thm:gor}
	Let $\Delta$ be a flag complex that is a sphere with, equipped with compatibility pairing $\phi$. Let 
$\Lambda\in\mycat_\phi$, and $\Q\in \bF_\phi(\Lambda)$. If $\Lambda$ is a polynomial ring, then $\Q$ is Gorenstein. In particular, if $\cB_\phi$ is a polynomial ring, then $\cS_\phi$ is Gorenstein. This holds for instance when $T^2(\Delta)=0$.
\end{thm}
\begin{proof}
	The second claim is a direct consequence of the first. The second claim applies when $T^2(\Delta)=0$ by Remark~\ref{rem:unobstructed}. We now show the first claim.

	The ring $S_\Delta$ is Gorenstein since $\Delta$ is a sphere, see e.g.~\cite[\S II.5]{stanley}. Since $\Lambda$ is a polynomial ring, $S_\Delta$ is the quotient of $\Q$ by a regular sequence, so $\spec \Q$ is also Gorenstein in a neighborhood of the fiber over $\spec \mfm_\Lambda$. The non-Gorenstein locus of $\spec \Q$ is $\TT$-invariant and closed (cf.~\cite[\href{https://stacks.math.columbia.edu/tag/0BFQ}{Tag 0BFQ}]{stacks-project}), but since $\Q$ is positively graded by $\deg_\phi$, every $\TT$-orbit closure must intersect the fiber over $\spec \mfm_\Lambda$. Hence the non-Gorenstein locus of $\spec \Q$ is empty, that is, $\Q$ is Gorenstein.
\end{proof}

\begin{rem}
	From the point of view of algebraic geometry, Theorem~\ref{thm:gor} and the arguments in its proof imply that we can associate a (possibly singular and reducible) Fano variety to the data of $\Delta,\phi$ whenever $\compat_\phi\neq \emptyset$ and $\cB_\phi$ is a polynomial ring. Indeed, 
	equipping $\cS_\phi$ with the positive $\ZZ$-grading given by $\deg_\phi$, we may consider the scheme $X=\Proj \cS_\phi$. By similar arguments as in the proof of \cite[Propositions 6.1 and 6.2]{iltenturo}, the canonical bundle on $X$ is given by $\CO_X(\sum_{\bu\in\compat_\phi} \deg_\phi(\bu))$ and is hence ample.
\end{rem}

\subsection{Toric specializations: existence}\label{sec:toric}
We now study certain toric specializations related to the universal compatible family $\cB_\phi\to \cS_\phi$.
\begin{defn}\label{defn:toric}
	We say that a finite subset $\Omega$ of $\omega_\phi\cap\ZZ^\V$ is \emph{toric} if:
	\begin{enumerate}
		\item	For every incompatible $v,w\in \V$, $e_v+e_w$ is the sum of an element of $\Omega$ with an element of the semigroup $\ZZ_{\geq 0}\Omega +\ZZ_{\geq 0}^\V$;\label{condition:one}
		\item For any non-zero $\bu\in \ZZ_{\geq 0}^\V$ with $|\bu|\in \Delta$, $\bu$ is not in the semigroup generated by $\Omega$;
		\label{condition:extra}
		\item The set $\Omega$ is linearly independent and has exactly $\#\V-(1+\dim \Delta)$ elements. \label{condition:two}
	\end{enumerate}
			A toric set is \emph{strongly compatible} if each element is strongly compatible.
		\end{defn}
		
		Given any finite set $\Omega\subseteq \ZZ^\V$, we denote by $\KK[\ZZ_{\geq 0}\Omega]$ the semigroup algebra of the semigroup $\ZZ_{\geq 0}\Omega$. 
		Notice that if $\Omega\subseteq \omega_\phi$ satisfies condition \eqref{condition:two} of Definition~\ref{defn:toric}, 
then there is a linear map $\ZZ^\V\to \ZZ$ that is positive on the elements of $\Omega$.
		It follows that $\KK[\ZZ_{\geq 0}\Omega]$ is an object of the category $\mycat_{\omega_\phi}$.
		\begin{rem}
			We will especially be interested in toric subsets of $\compat_\phi$. 
			In this case, condition \eqref{condition:extra} of Definition~\ref{defn:toric} is automatically satisfied. Indeed, consider some non-zero $\bu\in\ZZ_{\geq 0}$ satisfying $|\bu|\in\Delta$. For any $x\in |\bu|$, $\langle e_x,\bu\rangle=0$. On the other hand, by Theorem~\ref{thm:compt1}, for any  $\bv\in\compat_\phi$ with $x\in |\bv^+|$, $\langle e_x,\bv\rangle>0$. It follows that $\bu-\bv\notin \omega_\phi$, and hence $\bu$ is not a sum of elements of $\compat_\phi$.
		\end{rem}

		\begin{thm}\label{thm:toric}
	Let $\Delta$ be a flag complex that is a sphere, equipped with compatibility pairing $\phi$. Let $\Omega$ be a toric set, and define
	\[
		\Lambda=\KK[\ZZ_{\geq 0}\Omega],\qquad \Q=\KK[\ZZ_{\geq 0}\Omega+\ZZ_{\geq 0}^\V].
	\]
\begin{enumerate}\item\label{toric:one} The $\KK$-algebra $\Lambda$ is a polynomial ring. Moreover, with the $\Lambda$-algebra structure induced by the inclusion
$\Lambda\hookrightarrow\Q$,
we have  that $\Q\in \bF_{\Delta,\omega_\phi}(\Lambda)$.
\item\label{toric:two} There exists a unique $\ZZ^\V$-homogeneous map $\cB_\phi\to \Lambda$ such that 
\[\Q= \cS_\phi\otimes_{\cB_\phi} \Lambda.\]
	\end{enumerate}
\end{thm}
Before proving Theorem~\ref{thm:toric} below, we discuss its significance.
Suppose that $\Omega$ is a toric set. Taking the associated schemes arising from the algebras of Theorem~\ref{thm:toric}, we obtain a Cartesian diagram
\[
	\begin{tikzcd}[ampersand replacement=\&]
		{\spec(\Q)} \&\spec(\cS_\phi) \\
		{\spec(\Lambda)} \&\spec(\cB_\phi)
	\arrow[from=1-1, to=1-2]
	\arrow[from=1-1, to=2-1]
	\arrow[from=1-2, to=2-2]
	\arrow[from=2-1, to=2-2]
\end{tikzcd}.
\]
The schemes on the left are toric varieties, cf.~\cite[\S1.1]{CLS}, and the map between them is a flat toric morphism. We can thus view the left hand side as a toric specialization of the right column.
\begin{rem}\label{rem:onlyprimitive}
Suppose that each element of $\compat_\phi$ is primitive, that is, it cannot be decomposed non-trivially as a sum of elements of $\compat_\phi$. Then  for a toric set $\Omega\subseteq \compat_\phi$, the map $\cB_\phi\to \Lambda$ inducing a toric specialization as above via base change is necessarily especially simple: it is the map determined by
\[
	\bt_\bu\mapsto \begin{cases} \chi^{\bu} & \bu\in \Omega\\
		0 & \bu \in (\compat_\phi\setminus \Omega).
	\end{cases}
	\]
	for $\bu\in\compat_\phi$.
	Here, $\bt_\bu$ are the canonical generators of $\cB_\phi$, and $\chi^{\bu}$ is the element of $\KK[\ZZ_{\geq 0}\Omega]$ corresponding to $\bu$.

	Indeed, for $\bu \in (\compat_\phi\setminus \Omega)$, $\bt_\bu$ must be sent to zero for degree reasons. Similarly, for degree reasons, for $\bu\in \Omega$, $\bt_\bu$ must be sent to some constant multiple of $\chi^{\bu}$. By comparing the relations among generators of $\Q=\KK[\ZZ_{\geq 0}\Omega+\ZZ_{\geq 0}^\V]$ with the (dehomogenized) first order deformations $g_1$ of \S\ref{sec:explicit}, we see that the constant factor must in fact be $1$.

	Thus, in the case of $\compat_\phi$ consisting only of primitive elements, the toric specializations coming from subsets of $\compat_\phi$ can be thought of by simply specializing some of the deformation parameters to be zero. By Corollary~\ref{cor:rays}, this is in particular the case if every element of $\compat_\phi$ is strongly compatible.
\end{rem}
We now work towards proving Theorem~\ref{thm:toric}. 
\begin{lemma}\label{lemma:specialfiber}
Let $\Omega$ be a toric set, 
and let $\Lambda=\KK[\ZZ_{\geq 0}\Omega]$. Then 
\[
	\KK[\ZZ_{\geq 0}\Omega+\ZZ_{\geq 0}^\V]\otimes_\Lambda \Lambda/\mfm_\Lambda=S_\Delta.
\]
\end{lemma}
\begin{proof}
Let $J$ be the kernel of the quotient map 
\[
	\Lambda[\bz]\to \KK[\ZZ_{\geq 0}\Omega+\ZZ_{\geq 0}^\V].
\]
We need to show that $J$ modulo $\mfm_\Lambda$ agrees with $I_\Delta$.
Since $\Omega$ is a toric set (cf.~item \eqref{condition:one} of Definition~\ref{defn:toric}), for any incompatible $v,w\in \V$, $J$ contains a $\ZZ^\V$-homogeneous binomial of the form
\begin{equation}\label{eqn:binomial}
	\bz_{v}\bz_{w}-h
\end{equation}
where $h$ is in the ideal generated by $\mfm_\Lambda$. Hence, $\bz_{v}\bz_{w}$ belongs to $J$ modulo $\mfm_\Lambda$, and so $J$ modulo $\mfm_\Lambda$ contains $I_\Delta$.

Let $\deg_\Lambda:\ZZ^\V\to \ZZ$ be any linear map that is positive on the elements of $\Omega$; this exists by condition \eqref{condition:two} of Definition~\ref{defn:toric}. By Remark~\ref{rem:omegaphi} we may assume that $\deg_\Lambda$ is non-negative on $\ZZ_{\geq 0}^\V$.
Fix a monomial order on $\Lambda[\bz]$ as in \S\ref{sec:grob} obtained by refining the partial order 
coming from 
comparing the degree with respect to $\deg_\Lambda$.
Since $\deg_\Lambda$ is positive on the non-constant homogeneous elements of $\Lambda$, the leading monomial of \eqref{eqn:binomial} is $\bz_v\bz_w$.

We  need to show that $J$ modulo $\mfm_\Lambda$ is also contained in $I_\Delta$.
The ideal $J$ is generated by $\ZZ^\V$-homogeneous binomials; fix an arbitrary binomial generator $g$. 
We claim that the remainder of $g$ after polynomial division by all possible binomials of the form \eqref{eqn:binomial} vanishes modulo $\mfm_\Lambda$; this claim will complete the proof.

Without loss of generality, we may assume that $g$ is non-zero and neither term of $g$ is divisible by $\bz_v\bz_w$ for incompatible $v,w\in\V$; we may further assume that the two monomials of $g$ are relatively prime.
 Moreover, if the leading term of $g$ has coefficient in $\mfm_\Lambda$, then so does the other term since the term order refines $\deg_\Lambda$; in that case $g$ modulo $\mfm_\Lambda$ vanishes.
Hence, after rescaling, we may assume that $g$ has the form
\[
\bz^\bu-\gamma\bz^\bv
\]
with leading monomial $\bz^\bu$, $\gamma\in\Lambda$ homogeneous, $|\bu|,|\bv|\in\Delta$, and $|\bu|\cap |\bv|=\emptyset$. 
Moreover, by condition \eqref{condition:extra} of Definition~\ref{defn:toric}, we know that $\bv\neq 0$.

Let $f$ be a maximal face of $\Delta$ containing $|\bu|$ but not containing $|\bv|$; this exists since $\Delta$ is a sphere. Then $\phi_f(\bu)=0$ and $\phi_f(\bv)>0$ (see \eqref{eqn:degf}). But this is impossible, since
\[
\phi_f(\bu)=\phi_f(\deg_\V(\gamma))+\phi_f(\bv)
\]
and $\phi_f(\deg_\V(\gamma))\geq 0$. This second inequality follows from $\Omega\subseteq \omega_\phi$.

We conclude that $g$ must have already been zero.
\end{proof}

Armed with the lemma above, we can now prove Theorem~\ref{thm:toric}.
\begin{proof}[Proof of Theorem~\ref{thm:toric}]
	It follows immediately from condition \eqref{condition:two} of Definition~\ref{defn:toric} that $\Lambda$ is a polynomial ring. Moreover, the Krull dimension of $\Lambda$ is $\#\V-(1+\dim \Delta)$.
	By Lemma~\ref{lemma:specialfiber}, to prove part \eqref{toric:one} we just need to show that 
	\[\Q=\KK[\ZZ_{\geq 0}\Omega+\ZZ_{\geq 0}^\V]\]
	is flat over $\Lambda$.

We will find it simpler to phrase things geometrically, and show instead that the map $\pi:\spec \Q\to\spec \Lambda$ is flat.
For this, we first show that $\pi^{-1}(\mfm_\Lambda)$ is a complete intersection in $\spec \Q$. Indeed, by Lemma~\ref{lemma:specialfiber}, $\pi^{-1}(\mfm_\Lambda)=\spec S_\Delta$, so this has dimension $1+\dim \Delta$. Moreover, $\dim \spec \Q=\#\V$, so $\pi^{-1}(\mfm_\Lambda)$ has codimension $\#\V-(1+\dim \Delta)$ in $\spec \Q$. But this is exactly the Krull dimension of $\Lambda$, and since $\Lambda$ is a polynomial ring, $\pi^{-1}(\mfm_\Lambda)$ is cut out by exactly this number of regular functions. Hence, $\pi^{-1}(\mfm_\Lambda)$ is a complete intersection as desired.

We next claim that $\spec \Q$ is Cohen-Macaulay. Indeed, $\pi^{-1}(\mfm_\Lambda)=\spec S_\Delta$ is Cohen-Macaulay since $\Delta$ is a sphere, see e.g.~\cite[\S II.5]{stanley}. Since $\pi^{-1}(\mfm_\Lambda)$ is a complete intersection in $\spec \Q$, it follows that $\spec \Q$ is Cohen-Macaulay along $\pi^{-1}(\mfm_\Lambda)$. Since the non-Cohen-Macaulay locus of $\spec \Q$ is closed and $\TT$-invariant, it follows that it must be all of $\spec \Q$.

To finish the proof, we apply miracle flatness  (cf.~\cite[\href{https://stacks.math.columbia.edu/tag/00R4}{Tag 00R4}]{stacks-project}) to conclude that $\spec \Q\to \spec \Lambda$ is flat.

We now prove part \eqref{toric:two} of the theorem. 
Since $\Q\in \bF_{\Delta,\omega_\phi}(\Lambda)$, by Theorem~\ref{thm:functorial2} there is a unique map $\cB_\phi[\theta]\to \Lambda$ such that $\Q=\Theta(\cS_\phi[\theta])\otimes_{\cB_\phi[\theta]}\Lambda$.
We will show that the kernel of $\cB_\phi[\theta]\to \Lambda$ contains $\theta_v$ for all $v\in\V$. Then the map $\cB_\phi[\theta]\to \Lambda$
must factor through the map $\cB_\phi[\theta]\to \cB_\phi$ sending all $\theta_v$ to zero and the claim of the theorem follows.

To that end, let $\{\widetilde g\ |\ g\in \GG_\Delta\}$ be a $\ZZ^\V$-homogeneous monic Gr\"obner basis of the first syzygy module of $\cS_\phi$ as in Lemma~\ref{lemma:basis}. By possibly performing further polynomial divisions, we may assume that $\{\widetilde g\ |\ g\in \GG_\Delta\}$ is \emph{reduced}, that is, non-leading terms are not divisible by any of the leading terms. The images of the $\Theta(\widetilde g)$ in $\Lambda[\bz]$ (cf.~\S\ref{sec:cchanges})
form a $\ZZ^\V$-homogeneous reduced monic Gr\"obner basis of the first syzygy module of $\Q$. In particular, since $\Q$ is toric, these elements must all be binomials.

We first claim that for incompatible $v,w\in\V$ and $g=\bz_v\bz_w$, no term of $\widetilde g$ is of the form $\gamma\cdot\bz_v$ for $\gamma\in\cB_\phi$. Indeed, for $\bu=\deg_\V (\gamma)$ we have $\bu_w=1$ by $\ZZ^\V$-homogeneity. Then using Lemma~\ref{lemma:karolyn2} we have
\[
	\langle e_w,\deg_\V (\gamma\cdot \bz_v) \rangle \geq 1+	\langle e_w,\deg_\V( \bz_v) \rangle = 1+\langle e_w,\deg_\V (\bz_v\bz_w)\rangle 
\]
contradicting the $\ZZ^\V$-homogeneity of $\widetilde g$.

Now, suppose that there is some $w\in\V$ such that $\theta_w$ is not in the kernel of $\cB_\phi[\theta]\to \Lambda$, and let $v\in\V$ be incompatible with $w$. Then for $\widetilde g$ with initial term $\bz_v\bz_w$, we see by the discussion of the previous paragraph that the image $h$ of $\Theta(\widetilde g)$ in $\Lambda[\bz]$ must contain a term of the form $\gamma\cdot\bz_v$. But since $h$ is a binomial and also contains the term $\bz_v\bz_w$, we have $h=\bz_v\bz_w+\gamma\bz_v$. Since $\Q$ is a domain, it follows that either $\bz_v$ or $\bz_w$ belongs to $I_\Delta$, a contradiction.
\end{proof}

It is also interesting to understand something about the fibers of $\spec \Q\to \spec \Lambda$:
\begin{prop}\label{prop:fiber}
	Let $\Omega$ be a toric set, with $\Lambda,\Q$ as in Theorem~\ref{thm:toric}. 
	A general fiber of $\pi:\spec \Q\to\spec \Lambda$ is irreducible if and only if $\ZZ \Omega$ is a saturated sublattice of $\ZZ^\V$. In that case, a general fiber is isomorphic to the toric variety $\spec \KK[\ZZ_{\geq 0}\{\overline e_v\ |\ v\in\V\}]$, where $\overline e_v\in \ZZ^\V/\ZZ \Omega$ is the image of the standard basis vector  $e_v\in \ZZ^\V$.
\end{prop}
\begin{proof}
Consider the exact sequence
\[
0\to \ZZ \Omega \to \ZZ^\V\to  \overline{M} \to 0.
\]
The group $\overline{M}$ is free if and only if the lattice $\ZZ \Omega$ is saturated in $\ZZ^\V$; the map of tori
\[
\TT=	\spec \KK[\ZZ^\V]\to \spec \KK[\ZZ \Omega]
\]
has irreducible fibers if and only if $\overline{M}$ is free. It follows that if $\overline{M}$ is not free, a general fiber of $\pi$ cannot be irreducible.

Suppose instead that $\overline{M}$ is free. Then the torus $\TT=\spec \KK[\ZZ^\V]$ splits into a product of the torus acting on the base  and the torus $\overline \TT=\spec \KK[\overline{M}]$ acting on the fibers. Since $\spec \Q$ is the $\TT$-orbit closure of a general point, the fiber over a general point in $\spec \Lambda$ is the $\overline \TT$-orbit closure of a general point in $\spec \Q$, hence irreducible. The character lattice of $\overline\TT$ is $\overline{M}$, and the description of the fiber follows.
\end{proof}

\begin{rem}\label{rem:inversetoric}
	As a geometric converse to Theorem~\ref{thm:toric}, suppose that 
	$\TT=\spec \KK[\ZZ^\V]$ acts on $\Aff^r$ with a dense open orbit. Consider  a $\TT$-invariant closed subvariety $\cX\subset \Aff^{\#\V}\times \Aff^r$ with a dense open $\TT$-orbit, and suppose that the projection map $\pi:\cX\to \Aff^r$ is flat  and $\pi^{-1}(0)$ is the vanishing locus of $I_\Delta$. Then we claim $r=\#\V-(\dim \Delta+1)$ and the set of weights $\Omega$ of the $\TT$-action on $\Aff^r$ satisfies\footnote{Note that here we are not requiring $\Omega\subseteq \omega_\phi$.} the conditions of Definition~\ref{defn:toric}. Moreover, we may identify $\cX\to\Aff^r$ with $\spec \Q\to \spec \Lambda$, where $\Lambda,\Q$ are defined as in Theorem~\ref{thm:toric}.

Indeed,	 the descriptions of $\cX$ and $\Aff^r$ as $\spec \Q$ and $\spec \Lambda$ follow from the fact that any affine toric variety may be identified with the spectrum of the semigroup algebra generated by the weights of the action.

Equations for $\cX$ are given by $\ZZ^\V$-homogeneous polynomials that reduce to the generators of $I_\Delta$ modulo the maximal ideal $\mfm_0$ of the origin in $\Aff^r$. In particular, for any incompatible $v,w\in \Delta$, there is a $\ZZ^\V$-homogeneous polynomial in the ideal of $\cX$ that reduces modulo $\mfm_0$ to $\bz_v\bz_w$. Condition \eqref{condition:one} of Definition~\ref{defn:toric} follows.
	On the other hand, since $\bz^\bu\notin I_\Delta$ for $\bu\in\ZZ_{\geq 0}$ with $|\bu|\in\Delta$, condition \eqref{condition:extra} must hold.

By flatness  of $\pi$, $\dim \cX=\dim \spec S_\Delta+\dim \Aff^r=(\dim \Delta+1)+r.$ Since $\TT$ acts on $\pi^{-1}(0)$ with no kernel, we also have $\dim \cX=\dim \TT=\#\V$, so it follows that $r=\#\V-(\dim \Delta+1)$. Since $\TT$ acts on $\Aff^r$ with dense orbit, the $r$ weights $\Omega$ of the $\TT$-action are linearly independent, showing condition \eqref{condition:two}.
\end{rem}

\subsection{Toric specializations: consequences}\label{sec:toricconsequences}
Given a toric set $\Omega \subseteq\omega_\phi\cap \ZZ^\V$, what can we say about $\Delta$, $\phi$, and $\cS_\phi$?
Firstly, we can use toric specializations to obtain a sufficient criterion for $\cS_\phi$ to be an integral domain:
\begin{thm}\label{thm:domain1}
	Let $\Delta$ be a flag complex that is a sphere, equipped with compatibility pairing $\phi$. Let $\cB_\phi\to\cS_\phi$ be the universal compatible algebra.
	Suppose that there is a  toric set $\Omega \subseteq \omega_\phi\cap \ZZ^\V$ with $\ZZ \Omega$ a saturated sublattice of $\ZZ^\V$, and suppose $\cB_\phi$ is an integral domain. Then $\cS_\phi$ is also an integral domain.
\end{thm}
\begin{proof}
Let $\Lambda\to\Q$ be as Theorem~\ref{thm:toric}. By Proposition~\ref{prop:fiber}, a general fiber of $\spec \Q\to\spec \Lambda$ is integral, hence
$\pi:\spec \cS_\phi\to\spec \cB_\phi$ has an integral fiber. 
By e.g.~\cite[12.1.1.viii]{egaiv3} the locus of points $x$ in $\spec \cS_\phi$ with the fiber $\pi^{-1}(\pi(x))$ non-integral at $x$ is closed; it is also $\TT$-invariant. Since $\cB_\phi$ and $\cS_\phi$ are positively graded by $\deg_\phi$, $\pi$ takes closed $\TT$-invariant subsets of $\spec \cS_\phi$ to closed $\TT$-invariant subsets of $\spec \cB_\phi$. It follows that the locus of $\spec \cB_\phi$ with non-integral fibers of $\pi$ is a closed proper subset. In particular, a general fiber of $\pi$ is integral.

We have already seen in Theorem~\ref{thm:reduced} that $\spec \cS_\phi$ is reduced. We now claim that it is also irreducible. Indeed, any irreducible component of $\spec \cS_\phi$ must dominate $\spec \cB_\phi$. But since a general fiber is integral, and hence irreducible, the intersection of any two irreducible components of $\spec \cS_\phi$ with a general fiber have one contained in the other. It follows that the components must agree, so $\spec \cS_\phi$ has a single irreducible component.
\end{proof}

Next, we note that we can use any toric set $\Omega$ to recover the flag complex $\Delta$:
\begin{prop}\label{prop:Scomplex}
	Let $\Delta$ be a flag complex that is a sphere, equipped with compatibility pairing $\phi$, and let $\Omega\subseteq \omega_\phi\cap\ZZ^\V$ be a toric set. Then $v,w\in \V$ form an edge of $\Delta$ if and only if $e_v+e_w$ does not belong to the semigroup generated by $\Omega$ and $\{e_x\ |\ x\neq v,w\}$. In particular, the flag complex $\Delta$ is completely determined by $\Omega$.
\end{prop}
\begin{proof}
The vector $e_v+e_w$ belongs to the semigroup generated by $\Omega$ and $\{e_x\ |\ x\neq v,w\}$ if and only if the ideal $J$ of
\[
		\spec \KK[\ZZ_{\geq 0}(\Omega)+\ZZ_{\geq 0}^\V]
	\]
contains a $\ZZ^\V$-homogeneous binomial of the form \eqref{eqn:binomial}, with $h$ in the ideal generated by the maximal ideal of $\Lambda=\KK[\ZZ_{\geq 0}\Omega]$ and not divisible by $\bz_v$ or $\bz_w$. But since the ideal $J$ is necessarily prime
and cannot contain $\bz_v$ or $\bz_w$, this is simply equivalent equivalent to containing a $\ZZ^\V$-homogeneous binomial of the form \eqref{eqn:binomial}, with $h$ in the ideal generated by the maximal ideal of $\Lambda=\KK[\ZZ_{\geq 0}\Omega]$.

It follows by  Lemma~\ref{lemma:specialfiber} that this is the case if and only if $\bz_v\bz_w\in I_\Delta$, or equivalently, $v,w$ don't form an edge in $\Delta$.
\end{proof}

In some cases, a toric subset $\Omega\subseteq \compat_\phi$ consisting of strongly compatible degrees will completely determine the compatibility pairing $\phi$ up to scaling. We make this precise with a definition.
\begin{defn}\label{defn:prescriptive}
	Let $\Omega\subseteq \omega_\phi\cap \ZZ^\V$ be a toric set consisting of strongly compatible degrees $\bu$. We say that $\Omega$ is \emph{prescriptive} if  $\phi$ is determined up to non-zero constant multiple by the equations
arising from the conditions
	\begin{align*}
		\phi(v,w)&=0&\qquad \textrm{iff}\ \{v,w\}\in\Delta\\
	 \langle e_v,\bu\rangle &=0& \textrm{for all}\ \bu\in \Omega\ \textrm{and}\ v\in\V\setminus|\bu^+|
	\end{align*}
	and the condition that $\phi$ be symmetric.
\end{defn}
\noindent Theorem~\ref{thm:prescriptive} will provide examples of certain toric sets that are prescriptive.

\section{The cluster case}\label{sec:cluster}
\subsection{Introduction to cluster algebras}\label{sec:clusterintro}
The main ideas of this paper are inspired by and generalize the geometric approach to construct cluster algebras of finite cluster type with universal coefficients developed in \cite{clusterdef}.
Before applying our universal compatible algebra construction of \S\ref{sec:universal} in the $\tau$-tilting setting, we will show that this construction can be used to recover a cluster algebra of finite cluster type from its cluster complex.

In this subsection we summarize the relevant background related to cluster algebras; see \cite{fzi,fzii,ysystems,fziv} for a detailed treatment. Here we focus on those cluster algebras of \emph{finite cluster type} with \emph{non-invertible coefficients of geometric type}, in which setting a concise presentation of the necessary background may be found in \cite[\S2 and \S4]{clusterdef}. 

A skew-symmetrizable cluster algebra $\cA$ of geometric type is a commutative $\KK$-algebra endowed with a particular combinatorial structure; we will henceforth refer to such algebras simply as cluster algebras. We do not give a precise definition, but will recall the facts and notation necessary for our purposes. Two important numerical invariants of a cluster algebra are its \emph{rank} and its \emph{number of coefficients}, which we shall denote by $n$ and $m$ respectively. 
By construction, $\cA$ is a $\KK[t_1,\dots, t_m]$-subalgebra
of $\KK(t_1,\dots,t_m,x_1,\dots,x_n)$ generated by a distinguished set $\V\subset \KK[t_1,\dots,t_m,x_1^{\pm 1}, \dots, x_n^{\pm 1}]$, whose elements are called the \emph{cluster variables}.\footnote{The convention used in this paper, similar to \cite{clusterdef}, is that the elements $t_1,\dots,t_m$ are not invertible in $\cA$. However, in various references such as \cite{fziv}, these elements are assumed to be invertible.}
The elements $t_1,\dots, t_m$ are referred to as the \emph{coefficients} or \emph{frozen variables}, cf.~\cite[Section 3]{toric_degenerations} and $\KK[t_1,\dots, t_m]$ is the \emph{ring of coefficients} of $\cA$. 
We will often focus on the simpler case when $m=0$, in which situation we say $\A$ has trivial coefficients.

The cluster variables of $\cA$ are grouped into overlapping subsets of size $n$ called \emph{clusters}. There is a combinatorial procedure called \emph{mutation} that can be iterated to construct all the clusters from an initial one. 
A mutation exchanges a cluster variable $x$ from a cluster $\bf{x}$ with another cluster variable $x'$ to form a new cluster $\bf{x'}$. One can recover $x$ from $x'$ (and vice versa) via the associated \emph{exchange relation}. This is a relation in $\cA$ of the form
\begin{equation}
\label{eq:exchange_relation}
    xx'=y_1+y_2,
\end{equation}
where $y_1$ and $y_2$ are certain relatively prime monic monomials in the coefficients and the cluster variables in $\bf{x}\cap \bf{x'}$. More generally, a \emph{cluster monomial} is a monic monomial in the coefficients and the cluster variables of a cluster; the above expressions $y_1$ and $y_2 $ in \eqref{eq:exchange_relation} are particular instances of cluster monomials.

A special role for us will be played by \emph{primitive} exchange relations. These are exchange relations \eqref{eq:exchange_relation} where either $y_1$ or $y_2$ contains only coefficients, and no cluster variables.

The cluster monomials appearing in the exchange relations coming from mutations of a given cluster are determined by an $(m+n)\times n$-matrix called the \emph{extended exchange matrix}, that also transforms under mutation via \emph{matrix mutation}. A cluster algebra is called \emph{skew-symmetric} if the top $n\times n$ matrix of some (or equivalently all) extended exchange matrices is skew-symmetric. In the skew-symmetric case with trivial coefficients, i.e.~$m=0$, we can and will identify the exchange matrix with the quiver $Q$ whose signed adjacency matrix is the exchange matrix. From this point of view, any quiver $Q$ determines a skew-symmetric cluster algebra $\A(Q)$ with trivial coefficients, along with an initial cluster.

We will need two operations that replace a cluster algebra $\A$ with a simpler one.
Firstly, it is possible to \emph{freeze variables}, that is, declare a collection of cluster variables in the same cluster to be coefficients, preventing mutation at these frozen variables. This operation enlarges $m$ and decreases $n$. Secondly, it is possible to \emph{specialize coefficients to $1$}, that is,
set $t_1=\ldots=t_m=1$, reducing to the case of trivial coefficients.

\subsection{Finite cluster type, cluster complexes, and compatibility degree}\label{sec:finitetype}
The cluster algebras that fit the framework of this paper are those of \emph{finite cluster type}, that is, those for which $\V$ is a finite set. These have been classified in \cite[Theorem~1.4]{fzii}, and the classification is related to the classification of finite Dynkin diagrams.
In particular, to any cluster algebra $\cA$ of finite cluster type one may associate a corresponding Dynkin diagram, referred to as its \emph{type}. The rank of $\cA$ coincides with the number of vertices of its Dynkin diagram $\Gamma$, and there is an identification of $\V$ with the set of almost positive roots in the Lie algebra associated to $\Gamma$, see \cite[Theorem 1.9]{fzii}. 

A cluster algebra of finite cluster type remains so under the operation of freezing variables, and type is preserved when specializing coefficients to $1$.
The finite cluster type cluster algebras that are skew-symmetric are exactly those whose types are simply laced Dynkin diagrams.
We will also need to restrict to cluster algebras $\A$ whose type does not include a connected component of type $A_1$. In this case we will say that $\A$ has no $A_1$-component.\footnote{See Theorem~\ref{thm:clustercase} and Remark~\ref{rem:a1} for how this condition is used.}

For any two finite cluster type cluster algebras $\cA$ and $\cA'$ of the same type, there is a bijection $\varphi: \V \to \V'$ between their sets of cluster variables that induces a bijection between the exchange relations of $\cA$ and $\cA'$. This bijection takes an exchange relation \eqref{eq:exchange_relation}
and sends it to an exchange relation of $\cA'$ having the form $\varphi(x)\varphi(x')=y_1'+y_2'$, where each $y_i'$ may be recovered from $y_i$ by applying $\varphi $ to all the cluster variables in $y_i$ and multiplying the resulting expression by a monomial in the coefficients of $\cA'$. 

The global combinatorics of the clusters of a cluster algebra $\cA$ of finite cluster type is encoded by a flag complex $\Delta(\cA)$ called the \emph{cluster complex}. By definition, the set of vertices of $\Delta(\cA)$ is the set $\V$ of cluster variables, and its faces are the collections of \emph{compatible} cluster variables, that is, cluster variables that occur simultaneously in a cluster. In particular, the maximal faces of
$\Delta(\cA)$ correspond to the clusters of $\cA$.
The geometric realization of $\Delta (\A) $ is always a topological sphere of dimension one less than the rank $n$, see \cite[Corollary~1.11]{ysystems}. Moreover, $\Delta(\A)$ only depends on the type of $\A$, see \cite[Theorem 1.13]{fzii}.

For any $v\in\V$, we set $\deg_\V (v)=e_v\in\ZZ^\V$. This extends in the obvious way to give a $\ZZ^\V$-degree to any cluster monomial involving only cluster variables.

For a finite cluster type cluster algebra $\A$ with cluster variables $\V$,  Fomin and Zelevinsky define a \emph{compatibility degree}
\[
  (\ \mid \mid \ ): \V\times\V\longrightarrow \ZZ_{\geq 0};
\]
we refer the reader to \cite[Section~3.1]{ysystems} for the definition, see also \cite{compdegrees}. The compatibility degree may be defined using the identification of cluster variables with almost positive roots in the finite type classification, and is invariant under the piecewise-linear symmetries of the corresponding root system.

The compatibility degree refines the notion of compatibility: two cluster variables $v,v'$ are
compatible precisely when their compatibility degree is zero, while the positive value of $(v\mid \mid v')$ measures the extent to which the two variables fail to be compatible. 
Thus, the compatibility degree $(\ \mid \mid \ )$ is a compatibility pairing on the
simplicial complex $\Delta(\cA)$ in the sense of
\S~\ref{sec:pairings}.
We note that $(\ \mid \mid \ )$ is in general not symmetric, but it is whenever $\A$ is skew-symmetric.

\begin{ex}
\label{ex:labelings_hexagon}
The cluster complexes $\Delta(\A)$ in types $B_2$ and $C_2$ are both a hexagon. The cluster combinatorics in both cases is modelled by centrally symmetric triangulations of a $6$-gon, see e.g.~\cite[Proposition 3.3.1]{karolyn}. Vertices of the cluster complex, i.e.~cluster variables, may be identified with diameters or pairs of opposite chords. Cluster variables are compatible if the corresponding diameters and/or pairs of chords don't cross. The compatibility degree is related to the number of crossings, see \cite[Proposition 3.3.1(2)]{karolyn} for the precise statement.

Using this description, and ordering the vertices of the hexagon in cyclic order starting with a vertex corresponding to a pair of chords, one obtains that the compatibility pairings of Example~\ref{ex:run_comp_matrices} for types $B_2$ and $C_2$ are exactly the compatibility pairings coming from the compatibility degree. The fact that Dynkin types $B_2$ and $C_2$ are isomorphic (after permuting the simple roots) is reflected in the observation that the type $B_2$ compatibility pairing of Example~\ref{ex:run_comp_matrices} may be transformed to the type $C_2$ compatibility pairing after applying an automorphism of $\Delta(\A)$.
\end{ex}

\subsection{Universal coefficients}\label{sec:uc}
Let $\A$ be a cluster algebra of finite cluster type with trivial coefficients. 
Within the family of cluster algebras of the same type as $\cA$ there is a distinguished element $\cA^\univ$ called the \emph{cluster algebra with universal coefficients}, from which every cluster algebra of the same type can be obtained via base change \cite[\S12]{fziv}. In particular, $\cA$ is obtained from $\cA^\univ$ by specializing coefficients to $1$. The cluster algebra $\cA^\univ$ is characterized by a certain universal property, see \cite[Theorem 12.4]{fziv} for a precise statement.
Relevant for us here will instead be the following facts about its ring of coefficients $\Lambda^\univ$.

The commutative $\KK$-algebra $\Lambda^{\univ}$ has a canonical set of free generators called \emph{universal coefficients}.
The number of universal coefficients of $\cA^{\rm univ}$ is equal to the number of cluster variables of $\cA$.
Consider a primitive exchange relation \eqref{eq:exchange_relation} of $\cA^{\rm univ}$ such that (say) $y_2$ has no cluster variables.
By \cite[Lemma~12.8]{fziv}, there is a single universal coefficient of $\cA^{\rm univ}$ that appears in $y_1$ (with multiplicity 1), and moreover, every universal coefficient of $\cA^\univ$ shows up in a unique primitive exchange relation in this way.
Finally, if we assume that $\A$ has no $A_1$-component, then every primitive exchange relation contains at least one term $y_1$ or $y_2$ involving cluster variables. Hence, in this case, there is a bijection between universal coefficients and primitive exchange relations of $\A^\univ$.

The primitive exchange relations of $\A^\univ$ are also in bijection with the primitive exchange relations of $\A$, with the bijection given by specializing coefficients to $1$. Consider any primitive exchange relation \eqref{eq:exchange_relation} of $\A$ such that $y_2=1$. We define the $\ZZ^\V$-degree of this primitive relation of $\A$ to be $e_x+e_{x'}-\deg_\V (y_1)$.

Let $\compat_\prim\subseteq\ZZ^\V$ be the set of all degrees of primitive relations of $\A$.
Suppose now that $\cA$ has no $A_1$ component. By the above discussion, we may write
\[
	\Lambda^\univ=\KK[\bs]:=\KK[\bs_\bu\ |\ \bu\in\compat_\prim]
\]
where $\bs_\bu$ is the universal coefficient corresponding to the exchange relation of $\A$ of degree $\bu$. We endow $\Lambda^\univ$ with a $\ZZ^\V$-grading by setting $\deg_\V (\bs_\bu)=\bu$.
Combining this with the $\ZZ^\V$-degrees of cluster variables defined above, this makes the entire algebra $\A^\univ$ into a $\ZZ^\V$-graded algebra by \cite[Theorem 5.2.1(1)]{clusterdef}.

Since $\A^\univ$ is generated as a $\Lambda^\univ$-algebra by its cluster variables, and the cluster variables of $\A^\univ$ are in canonical bijection with the cluster variables $\V$ of $\A$, we may view $\A^\univ$ as a quotient of 
\[\Lambda^\univ[\bz]=\Lambda^\univ[\bz\ |\ \bz_v\ |\ v\in\V]\]
via the map sending $\bz_v$ to the cluster variable of $\A^\univ$ identified with $v$.

\subsection{Recovering cluster algebras from the cluster complex}\label{sec:clusterrecover}
Let $\cA$ be a cluster algebra of finite cluster type with trivial coefficients, $\Delta(\cA)$ its cluster complex, and $\phi$ the compatibility pairing coming from compatibility degree, see \S\ref{sec:finitetype}.
We let $\compat_\phi$ be as in Definition~\ref{defn:compatphi}.

We now have the input data necessary to construct the universal compatible algebra $\cB_\phi\to\cS_\phi$ as in \S\ref{sec:universal}.
How is this universal compatible algebra related to the cluster algebra $\A$? This question is answered by the following theorem.

\begin{thm}\label{thm:clustercase}
	Let $\A$ be a cluster algebra of finite cluster type with trivial coefficients and no $A_1$-component. Let $\cB_\phi\to\cS_\phi$ be the universal compatible algebra obtained from the compatibility degree $\phi$ as described above.
	\begin{enumerate}
		\item \label{claim:cluster1} The set $\compat_\prim$ consists of those elements of $\compat_\phi$ that are strongly compatible.
		\item \label{claim:cluster2} The map $\KK[\bt]\to \KK[\bs]$ defined by 
			\[
				\bt_\bu\mapsto \begin{cases}
					\bs_\bu & \bu\ \textrm{strongly compatible}\\
					0& \textrm{else}
				\end{cases}
			\]
			induces a surjective $\ZZ^\V$ graded homomorphism $\cB_\phi\to \Lambda^\univ$.
		\item \label{claim:cluster3} The homomorphism $\cB_\phi\to\Lambda^\univ$ induces a $\ZZ^\V$-graded isomorphism \[\cS_\phi \otimes_{\cB_\phi} \Lambda^\univ\to \A^\univ\] compatible with the surjections from $\Lambda^\univ[\bz]$.
		\item \label{claim:cluster4} If $\A$ is skew-symmetric, then every element of $\compat_\phi$ is strongly compatible, and $\cB_\phi\to\Lambda^\univ$ is an isomorphism. In particular, $\cS_\phi$ is isomorphic to $\A^\univ$.
	\end{enumerate}

\end{thm}

We split up the proof of the theorem into some smaller claims.
Before beginning, we mention that claim \eqref{claim:cluster4} of the theorem does not hold in the non-skew symmetric case; see e.g.~Examples~\ref{ex:continuaiton_run_comp_matirces} and \ref{ex:labelings_hexagon}.

\begin{lemma}\label{lemma:jointincompat}
	Let $x\cdot x'=y_1+y_2$ be a non-primitive exchange relation of a cluster algebra $\A$ of finite cluster type with trivial coefficients. Here, $x,x'$ are cluster variables and $y_1,y_2$ are cluster monomials. Then there exists a cluster variable $v$ that is incompatible with both $y_1$ and $y_2$.
\end{lemma}
\begin{proof}
	We consider a series of reductions. First, it suffices to show the claim in the case that the type of $\A$ is a connected Dynkin diagram, or equivalently, it has an associated Cartan matrix that is indecomposable, cf.~\cite[\S2.4]{clusterdef} for terminology. Indeed, the exchange relations of $\A$ are each governed by a single indecomposable block of the Cartan matrix.

	Secondly, it suffices to show the claim in the case that $\A$ has rank three. Indeed, let  $w_1,w_2$ be cluster variables appearing in $y_1,y_2$. These exist since the exchange relation is not primitive. Consider a seed whose cluster contains $x$ and from which $x'$ is obtained by mutating at $x$. We consider the cluster algebra $\A'$ obtained from $\A$ by freezing all variables of the cluster except for $x$, $w_1$, and $w_2$. 

	In the cluster algebra $\A'$, we still have the exchange relation
	\[
x\cdot x'=y_1+y_2
	\]
	except that now $y_1,y_2$ involve a mix of frozen and unfrozen variables. The unfrozen variables are precisely $w_1$ and $w_2$. We can thus reduce to showing the claim of the lemma for $\A'$, or equivalently, for the cluster algebra obtained from $\A'$ after setting all frozen variables to $1$.
	But this cluster algebra has rank three, since we froze all variables of the cluster except $x,w_1,w_2$.

	We have thus reduced to showing the lemma in the case that $\A$ has rank three and connected Dynkin type. By the classification of cluster algebras of finite cluster type\cite{fzii}, we need only consider cluster algebras of type $A_3$, $B_3$, and $C_3$. These three cases are easily checked by hand.  
\end{proof}

\begin{lemma}\label{lemma:primcontained}
	Every element of $\compat_\prim$ is a strongly compatible element of $\compat_\phi$.
\end{lemma}
\begin{proof}
	Consider an arbitrary element $\bu\in\compat_\prim$.
	Then there is a primitive exchange relation
	\[
	x\cdot x'=y+1
	\]
	with $x,x'$ exchangeable cluster variables and $y$ a cluster monomial such that
	\[
		\bu=e_x+e_{x'}-\deg_\V (y). 
	\]
	By \cite[Proposition 4.1.2]{karolyn}, for any vertex $v\in\Delta(\cA)$ distinct from $x,x'$, 
\[
	\langle e_v,\bu \rangle =0.
\]
On the other hand, for $v=x$ or $v=x'$, since $v$ is compatible with $y$ and exchangeable elements have compatibility degree $1$, we have
\[
	\langle e_v,\bu \rangle =1.
\]
Hence, $\bu$ is strongly compatible.
\end{proof}

\begin{prop}\label{prop:isstronglycompatible}
	If $\cA$ is skew-symmetric,
	then $\compat_\prim=\compat_\phi$. For an arbitrary cluster algebra of finite cluster type with trivial coefficients, $\compat_\prim$ consists precisely of the strongly compatible elements of $\compat_\phi$.
\end{prop}
\begin{proof}
	Consider an arbitrary element $\bu\in\ZZ^\V$ with $T^1_{-\bu}(\Delta(\A))\neq 0$.
	By \cite[Theorem 3.3.2]{clusterdef} there exists 
an exchange relation
\[
x\cdot x'=y_1+y_2
\]
with	exchangeable cluster variables $x,x'$ and (possibly trivial) cluster monomials $y_1,y_2$ such that $\bu^+=e_x+e_x'$, and 
$|\bu^-|$ is contained in a cluster, and contains the supports of $\deg_\V (y_1)$ and $\deg_\V( y_2)$.

We first suppose that the exchange relation $x\cdot x'=y_1+y_2$ is primitive. If $\bu$ is strongly compatible, then $\bu\in \compat_\prim$. Indeed, by Theorem~\ref{thm:compt1} there is at most one strongly compatible $\bu$ with $T^1_{-\bu}(\Delta(\A))\neq 0$ and $\bu^+=e_x+e_{x'}$, and by Lemma~\ref{lemma:primcontained} it belongs to $\compat_\prim$. Likewise, if $\A$ is skew-symmetric, then $\bu\in \compat_\prim$. This again follows from Theorem~\ref{thm:compt1} and Lemma~\ref{lemma:primcontained}, and the fact that both $y_1$ and $y_2$ are squarefree in the skew-symmetric case.

Henceforth, we will assume that we are in the case where $x\cdot x'=y_1+y_2$ is not primitive,  i.e.~both $y_1$ and $y_2$ are non-trivial cluster monomials. We will show that $\bu$ cannot be strongly compatible, and if $\A$ is skew-symmetric, $\bu$ cannot be compatible. Combining this with the previous paragraph and Lemma~\ref{lemma:primcontained}, we will obtain the claim of the proposition.

To that end, we will next show that 
\begin{equation}\label{eqn:bueq}
	\bu^--\deg_\V (y_1)-\deg_\V (y_2)\in\ZZ_{\geq 0}^\V
\end{equation}
holds if $\cA$ is skew-symmetric or $\bu$ is strongly compatible.
In the skew-symmetric case, $y_1$ and $y_2$ are squarefree, and hence determined by their support. Equation \eqref{eqn:bueq} follows.

In the case that $\bu$ is strongly compatible, we will show the stronger
\begin{equation}\label{eqn:y1y2}
	\bu^-=\deg_\V (y_1)+\deg_\V (y_2).
\end{equation}
For this, consider any cluster variable $v$ in the support of 
$\bu^-$. By mutating at $v$, we obtain a cluster variable $v'$ exchangeable with $v$, and compatible with all elements of the support of $\bu^-$ except for $v$.
By strong compatibility we have
\[
	\langle e_{v'},\bu\rangle =0
\]
so the coefficient of $v$ in $\bu^-$ is $\langle e_{v'},\bu^-\rangle =\langle e_{v'},e_x+e_{x'}\rangle$.
On the other hand, applying
\cite[Proposition 4.1.2]{karolyn} to the exchange relation, we obtain that
\[
	\langle e_{v'},e_x+e_{x'}\rangle
\]
is the coefficient of $v$ in $\deg_\V (y_1)+\deg_\V (y_2)$. By considering all possible $v$, Equation \eqref{eqn:y1y2} follows.

Having show \eqref{eqn:bueq} for $\bu$ strongly compatible or $\A$ skew-symmetric, let $v$ be any cluster variable incompatible with both $y_1$ and $y_2$; this exists by Lemma~\ref{lemma:jointincompat}.
We may assume without loss of generality that $\langle e_v,\deg_\V( y_1)\rangle \geq \langle e_v,\deg_\V (y_2)\rangle$. 
By \cite[Proposition 4.1.2]{karolyn},
\[
	\langle e_v,\deg_\V (y_1)-e_x-e_{x'}\rangle =0
\]
and so writing \[\bu=(-\bu^-+\deg_\V (y_1)+\deg_\V (y_2))+(-\deg_\V (y_1)+e_x+e_{x'})-\deg_\V (y_2)\] Equation~\eqref{eqn:bueq} would imply
\[
	\langle e_v,\bu\rangle
	\leq 0+0-\langle e_v,\deg_\V (y_2)\rangle <0.
\]
Hence, such $\bu$ cannot be strongly compatible, and if $\A$ is skew-symmetric, $\bu$ cannot be compatible.
\end{proof}

We now prove Theorem~\ref{thm:clustercase}:
\begin{proof}[Proof of Theorem~\ref{thm:clustercase}]
	Claim \eqref{claim:cluster1} of the theorem follows immediately from Proposition~\ref{prop:isstronglycompatible}. Claim \eqref{claim:cluster4} will likewise follow from Proposition~\ref{prop:isstronglycompatible} coupled with claims \eqref{claim:cluster2} and \eqref{claim:cluster3}.

	It remains to show claims \eqref{claim:cluster2} and \eqref{claim:cluster3}.
	By claim \eqref{claim:cluster1}, the weights of $\Lambda^\univ$ are contained in $\omega_\phi^\circ =\RR_{\geq 0}(\compat_\phi)$. Moreover, since $\Lambda^\univ$ is a polynomial ring and each variable has non-trivial weight, $\Lambda_0^\univ=\KK$.
	Hence, $\Lambda^\univ$ belongs to $\mycat_\phi$.
	Furthermore, it follows from \cite[Theorem 4.3.1]{clusterdef} and \cite[Theorem 5.2.1(3)]{clusterdef} that $\A^\univ\in \bF_\phi(\Lambda^\univ)$. 
	By the universal property of $\cB_\phi\to\cS_\phi$, there thus exists a $\ZZ^\V$ graded homomorphism $\eta:\cB_\phi\to\Lambda^\univ$ such that
	$\cS_\phi \otimes_{\cB_\phi} \Lambda^\univ$ is identified with $\A^\univ$.

To complete the proof the theorem, we need to show that the above homomorphism $\eta$ is induced by the map $\KK[\bt]\to \KK[\bs]$ described in claim \eqref{claim:cluster2} of the theorem.
Indeed, consider any $\bu\in\compat_\phi$; let $\bu^+=e_x+e_{x'}$. By 
\cite[Theorem 3.3.2]{clusterdef} there is an exchange relation
\[
	x\cdot x'=y_1+y_2
\]
in the cluster algebra $\A$ with the supports of $\deg_\V (y_1)$ and $\deg_\V (y_2)$ contained in $|\bu^-|$.
By Remark~\ref{rem:minimallift} and $\ZZ^\V$ homogeneity, the image of $\bt_\bu$ under $\eta$ is precisely the  element  of $\KK[\bs]$ appearing as the coefficient of the cluster monomial of $\ZZ^\V$-degree $\bu^-$ in the corresponding exchange relation of $\A^\univ$.

For $\bu\in\compat_\prim$, the corresponding exchange relation is a primitive exchange relation and we have $\eta(\bt_\bu)=\bs_\bu$. For $\bu\notin\compat_\prim$,
$\deg_\V (y_1)$ and $\deg_\V (y_2)$ both have nontrivial supports. Since these supports are disjoint, neither can contain $|\bu^-|$, and we must have $\eta(\bt_\bu)=0$.
\end{proof}

\begin{rem}\label{rem:a1}
	Even if $\A$ does have an $A_1$-component, the first claim of Theorem~\ref{thm:clustercase} is true. Moreover, it remains true that if $\A$ is skew-symmetric, then every element of $\compat_\phi$ is strongly compatible.
However, as soon as $\A$ has an $A_1$-component, the canonical generators of $\Lambda^\univ$ are no longer in bijection with $\compat_\prim$, and the remaining claims of the theorem fail.

Nonetheless, it is not difficult to repair things in this setting. Each $A_1$-component of $\A$ corresponds to a primitive exchange relation \eqref{eq:exchange_relation}
of $\A$  with $y_1=y_2=1$, which then corresponds to two universal coefficients instead of just one. For degrees $\bu\in\compat_\prim$ coming from these primitive exchange relations, we need to replace the universal coefficient $\bs_\bu$ with two coefficients $\bs_\bu',\bs_\bu''$, and have the map of
Theorem~\ref{thm:clustercase}\eqref{claim:cluster2} send $\bt_\bu$ to $\bs_\bu'+\bs_\bu''$. 

The resulting map $\cB_\phi\to\Lambda^\univ$ induces a $\ZZ^\V$-graded isomorphism of $\cS_\phi \otimes_{\cB_\phi}\Lambda^\univ$ with $\A^\univ$ compatible with the surjections from $\Lambda^\univ[\bz]$.  We leave the details to the reader.
\end{rem}

\section{Representation theory}\label{sec:rep}
\subsection{Finite dimensional algebras}\label{sec:repintro}
In this subsection we give a brief overview of some concepts coming for the representation theory of finite dimensional algebras; what we write here is well-known to the experts.

Throughout, $A$ will denote a finite dimensional associative $\KK$-algebra.
Instead of studying the algebra itself, we are interested in the representation theory of $A$. Typically, this means the study of the category of finite dimensional (right) $A$-modules, which we denote by $\Mod A$. 
 Recall that $A$ is \emph{representation finite} if there are only finitely many isomorphism classes of indecomposable objects in $\Mod A$.
 Likewise, $A$ is \emph{representation directed} if 
 the set of isomorphism classes of indecomposable objects in $\Mod A$ can be ordered so that if $X\preceq Y$ there are no morphisms $Y\to X$ that are not a scalar multiple of the identity.\footnote{This differs from the definition in \cite[IX.3.2]{ASS}, but using 
\cite[IX.3.5]{ASS} it is straightforward to see that it is equivalent.}
 Representation directed algebras are necessarily representation finite, see \cite[IX.3.4]{ASS}.
In this paper, we define the \emph{rank} of a finite dimensional algebra $A$ to be the number of isomorphism classes of indecomposable projective objects in $\Mod A$.
 A finite dimensional algebra $A$ is \emph{basic} if in the direct sum decomposition of $A$ into indecomposable projective modules, each isomorphism class appears only once.
 The algebra $A$ is \emph{connected} if it does not decompose as a product of two associative algebras.

 A special class of associative algebras are \emph{path algebras}. Given a finite quiver $Q$, the path algebra $\KK Q$ is the $\KK$-algebra with $\KK$-basis consisting of paths in $Q$, and multiplication given by concatenation of paths. See e.g.~\cite[\S4 and \S5]{schiffler} for details. The algebra $\KK Q$ is finite dimensional if and only if $Q$ has no oriented cycles. More generally, one may consider a \emph{path algebra with relations} $\KK Q/I$, where $I$ is an \emph{admissible ideal}, i.e.~an ideal satisfying $R_Q^m \subseteq I \subseteq R_Q^2$ for some integer $m \geq 2$, where $R_{Q}$ is the two-sided ideal of $\KK Q$ generated by all arrows. Path algebras with relations are always basic. They are connected if and only if the quiver $Q$ is connected.

We remind the reader of two famous results of Gabriel. Firstly, for every finite-dimensional algebra $A$ over an algebraically closed field $\KK$ there is a quiver $Q$ and an admissible ideal $I \subset \KK Q$ of the path algebra such that $\modA$ is equivalent to the category $\Mod \KK Q/I$ \cite{Gabriel73}. Secondly, for any quiver $Q$, the path algebra $\KK Q$ is representation finite if and only if $Q$ is a quiver whose underlying undirected graph is a finite union of finite Dynkin diagrams \cite{Gabriel72}.

\subsection{Two-term presilting complexes}\label{sec:twoterm}
Let $K^b(\proj A)$ be the category whose objects are bounded complexes of finite dimensional projective (right) $A$-modules, and with morphisms given by maps of complexes up to homotopy. We denote by $K^{[-1,0]}(\proj A)$ the full subcategory of $K^b(\proj A)$ whose objects are those complexes concentrated in (cohomological) degrees $-1$ and $0$.
In the remainder of \S\ref{sec:rep}, whenever we write $\Hom(-,-)$, we are considering morphisms in the category $K^b(\proj A)$, that is, morphisms of complexes up to homotopy. By contrast, we write e.g. $\Hom_A(-,-)$ for morphisms in the category $\Mod A$.
Since $K^{[-1,0]}(\proj A)$ is an extension-closed subcategory of the triangulated category $K^b(\proj A)$, it inherits the structure of an extriangulated category, which we will discuss more in \S\ref{sec:conflations}.

The category $K^{[-1,0]}(\proj A)$ arises naturally in the context of so-called \emph{$\tau$-tilting theory} \cite{tau-tilting}, a particularly powerful tool introduced by Adachi, Iyama, and Reiten to study the category $\modA$. Originally, the objects of study in $\tau$-tilting theory were the so-called support $\tau$-tilting modules. 
However, the use of these objects is somehow awkward, since one needs to artificially add a second (projective) module to keep track of the support of the said module. In loc.~cit., the authors gave an alternative by showing that support $\tau$-tilting modules are in bijection with the so-called silting objects in $K^{[-1,0]}(\proj A)$.

The category $K^{[-1,0]}(\proj A)$ is intimately related with the category $\Mod A$. The projective objects of $K^{[-1,0]}(\proj A)$ are exactly of the form $0\to P$ for $P$ projective in $\Mod A$, and the injective objects of $K^{[-1,0]}(\proj A)$ are exactly of the form $P\to 0$ for $P$ projective in $\Mod A$. Moreover, by mapping any two-term complex in  $K^{[-1,0]}(\proj A)$ to its $0$th cohomology (i.e. cokernel), we obtain that $\Mod A$ is equivalent to the quotient of the category $K^{[-1,0]}(\proj A)$ by all morphisms factoring through its injective objects \cite[\S 4]{PPPP}.
In particular, we have an essentially surjective functor
\[
H^0:K^{[-1,0]}(\proj A)\to \Mod A.
\]
This induces a bijection between isomorphism classes of indecomposable non-injective objects in $K^{[-1,0]}(\proj A)$ and indecomposable objects in $\Mod A$.

\begin{defn}\label{defn:presilting}
	An object $T$ in $K^{[-1,0]}(\proj A)$ is \emph{presilting} if $\Hom(T,T[1])=0$.
	A presilting object $T$ is \emph{silting} if it contains $\rank A$-many non-isomorphic indecomposable objects as direct summands.
\end{defn}

Recall that an object $T$ in any Krull-Schmidt category (such as $K^{[-1,0]}(\proj A)$) is \emph{basic} if in its decomposition into a sum of indecomposable objects, no two summands are isomorphic. Hence, a basic presilting object $T$ in $K^{[-1,0]}(\proj A)$ is silting if and only if it decomposes as a sum of $\rank A$-many indecomposables.

The algebra $A$ is called \emph{$\tau$-tilting finite} if there are only finitely many isomorphism classes of indecomposable presilting objects in $K^{[-1,0]}(\proj A)$, cf.~\cite[Definition 1.1]{complex}. This is in particular true if $A$ is representation finite.
We will often be interested in a more restrictive class of algebras:

\begin{defn}\label{defn:lrd}
	We call a finite dimensional algebra $A$ \emph{locally representation directed} (abbreviated LRD) if every indecomposable object in $K^{[-1,0]}(\proj A)$ is presilting.
\end{defn}
\noindent This differs from the original definition of being locally representation directed \cite{draxler}, which is in terms of so-called $i$-paths. However, it is equivalent by e.g.~\cite[Theorem 1.1]{LRD}. Being LRD automatically implies being representation finite \cite{draxler}, hence in particular $\tau$-tilting finite. Moreover, it implies (in fact is equivalent to) that for any indecomposable $M$ in $\Mod A$, $\Hom_A(M,M)\cong \KK$ \cite{draxler}.

It is clear from the original definition of LRD that representation directed algebras are LRD. We will see (\S\ref{sec:cluster-tilted} and Lemma~\ref{lemma:cluster-tilted}) that cluster-tilted algebras of finite cluster type are also LRD.

Given a $\tau$-tilting finite algebra $A$, its \emph{$\tau$-tilting complex} (see \cite[\S5]{complex}) is the abstract simplicial complex $\Delta(A)$ whose vertex set $\V$ is the set of isomorphism classes of indecomposable presilting objects in $K^{[-1,0]}(\proj A)$, and the non-empty faces of $\Delta(A)$ are given by the subsets $f\subseteq \V$ with
\[
	\bigoplus_{T \in f} T
\]
being presilting. It is immediate from this definition that $\Delta(A)$ is a flag complex. Moreover, the topological realization of $\Delta(A)$ is homeomorphic to a sphere of dimension equal to one less than the rank of $A$ \cite[Theorem 1.7]{complex}. Maximal simplices in $\Delta(A)$ correspond exactly to isomorphism classes of basic silting objects in $K^{[-1,0]}(\proj A)$.

\begin{lemma}\label{lemma:connectedjoin}
Let $A$ be $\tau$-tilting finite.
	The simplicial complex $\Delta(A)$ is a non-trivial join of lower-dimensional complexes if and only if $A$ is not connected.
\end{lemma}
\begin{proof}
If $A$ is disconnected, say $A=A_1\times \ldots \times A_k$, it is straightforward to see that 
\[\Delta(A)=\Delta(A_1)*\ldots * \Delta(A_k).\]

Suppose instead that $A$ is connected, but that $\Delta(A)$ is the join of $\Delta_1$ and $\Delta_2$. Let $P_1,\ldots P_n$ be the indecomposable projectives in $\Mod A$ and suppose without loss of generality that $P_1$ is a vertex of $\Delta_1$. Then not all $P_i$ can be vertices of $\Delta_1$, since otherwise the union of $\{P_1,\ldots,P_n\}$ with an arbitrary vertex of $\Delta_2$ would be an $n$-dimensional simplex of $\Delta(A)$, contradicting that $\Delta(A)$ has dimension $n-1$.

Since $A$ is connected, there must exist some $i,j$ with $P_i$ in $\Delta_1$ and $P_j$ in $\Delta_2$, and a nontrivial morphism from either $P_i$ to $P_j$ or $P_j$ to $P_i$; without loss of generality assume we have a nontrivial morphism $P_i\to P_j$. Since for $X=P_i$, $Y=P_i[1]$ we have  $\Hom(Y,X[1])\neq 0$, it follows that $Y$ must belong to $\Delta_1$. But for $Z=P_j$ we have $\Hom(Y,Z[1])=\Hom(P_i,P_j)\neq 0$, hence $Z=P_j$ must also belong to $\Delta_1$, a contradiction.
\end{proof}

The simplicial complex $\Delta(A)$ comes equipped with a natural compatibility pairing: for $X,Y\in \V$, we set
\begin{equation}\label{eqn:phiA2}
	\phi_A(X,Y)=\dim_\KK \Hom(X,Y[1])+\dim_\KK\Hom(Y,X[1]).
\end{equation}
In view of \S\ref{sec:compatible}, we will say that objects $X,Y$ in $K^{[-1,0]}(\proj A)$ are compatible if $X\oplus Y$ is presilting.
The quantity $\phi_A(X,Y)$ agrees with the so-called $E$-invariant of the corresponding $\tau$-rigid pairs, see Remark~\ref{rem:E}.

Given a $\tau$-tilting finite algebra $A$, the data of  the $\tau$-tilting complex $\Delta(A)$ and the compatibility pairing $\phi_A$ give us the input data we need to construct a universal compatible algebra. We thus define $\B(A)\to \cS(A)$ to be the universal compatible algebra $\B_{\phi_A}\to \cS_{\phi_A}$.
We record the following easy corollaries of Remark~\ref{rem:basis} and Theorem~\ref{thm:laurent}:

\begin{cor}\label{cor:SAprop}
Let $A$ be a $\tau$-tilting finite algebra.
\begin{enumerate}
	\item The $\B(A)$-algebra $\cS(A)$ satisfies the Laurent phenomenon in the sense of Definition~\ref{defn:laurent}.
	\item As a $\B(A)$-module, $\cS(A)$ has a basis given by isomorphism classes of presilting objects in $K^{[-1,0]}(\proj A)$.
\end{enumerate}
\end{cor}
\begin{proof}
	The first claim follows immediately from Theorem~\ref{thm:laurent}. The second claim follows from Remark~\ref{rem:basis}, along with the easy observation that presilting objects in $K^{[-1,0]}(\proj A)$ are in bijection with monomial $\bz^\bv$ for $\bv\in\ZZ_{\geq 0}^\V$ with $|\bv|\in\Delta(A)$.
\end{proof}

\begin{ex}[Preprojective algebra of type $A_2$]\label{ex:preprojective_A2_family}
We let $ A$ be the preprojective algebra of type $A_2$. In other words, $A$ is the path algebra of a two cycle modulo the second power of its arrow ideal. We proceed to describe the universal compatible algebra $ \B(A)\ \to \cS(A)$ for this algebra. 
This example is notable in that $\B(A)$ is not a polynomial ring, although it is still an integral domain.

    In this case, up to isomorphism we only have 6 indecomposable presilting complexes:
    \begin{equation}
    \label{eq:A2_preprojective:V}
    P_1, \ P_2, \ P_1\to P_2, \ P_1[1], \ P_2[1] \text{ and } P_2\to P_1.
    \end{equation}
Here, $P_1,P_2$ are the indecomposable projective modules of $A$.
    We order the elements of $\V$ as in equation \eqref{eq:A2_preprojective:V}. It is straightforward to check that the matrix recording $\phi_A(X,Y)$ for all $X,Y\in \V$ is precisely the last matrix of Table~\ref{table:compatibility_degree_hexagon}.

    Since $\compat_{\phi}\subset\ZZ^6$ consists of the 6 columns of the final matrix of Table~\ref{table:compatibility_elements_hexagon}, see Example~\ref{ex:continuaiton_run_comp_matirces}, we know that $ \B(A)$ is generated by $6$ deformation parameters $\bt_1, \ldots, \bt_6$.
    One may compute $ \B(A)$ and $\cS(A) $ explicitly as described in \S\ref{sec:explicit} (e.g.~ using the Macaulay2
package \verb+VersalDeformations+ \cite{iltenjsag}) to obtain
\[
\B(A)=
\KK[t_1,\ldots,t_6]/
{\bigl(
\bt_3\bt_4-\bt_1\bt_6,\;
\bt_2\bt_3-\bt_5\bt_6,\;
\bt_4\bt_5-\bt_1\bt_2
\bigr)}
\]
and
\[
\cS(A)
=\B(A)[\bz_{v}\mid v\in \V]/\langle f_1,\dots,f_9\rangle,
\]
where
\begin{align*}
	f_1 &= \bz_{_{P_1[1]}}\bz_{_{P_2\to P_1}}
	-\bz_{_{P_2[1]}}\bt_4,\\
f_2 &= \bz_{_{P_1\to P_2}}\bz_{_{P_2\to P_1}}
       -\bt_1\bt_6,\\
f_3 &= \bz_{_{P_2}}\bz_{_{P_2\to P_1}}
       -\bz_{_{P_1}}\bt_6,\\
       f_4 &= \bz_{_{P_1\to P_2}}\bz_{_{P_2[1]}}
       -\bz_{_{P_1[1]}}\bt_3,\\
       f_5 &= \bz_{_{P_2}}\bz_{_{P_2[1]}}
       -\bt_2\bt_3,\\
       f_6 &= \bz_{_{P_1}}\bz_{_{P_2[1]}}
       -\bz_{_{P_2\to P_1}}\bt_5,\\
       f_7 &= \bz_{_{P_2}}\bz_{_{P_1[1]}}
       -\bz_{_{P_1\to P_2}}\bt_2,\\
       f_8 &= \bz_{_{P_1}}\bz_{_{P_1[1]}}
       -\bt_1\bt_2,\\
f_9 &= \bz_{_{P_1}}\bz_{_{P_1\to P_2}}
       -\bz_{_{P_2}}\bt_1.
\end{align*}
  Here, the $\ZZ^{\V}$-degree of the deformation parameters is given by the corresponding columns of the last matrix in Table~\ref{table:compatibility_elements_hexagon}, that is,
\begin{eqnarray*}
\deg_\V(\bt_1) &=&
e_{_{P_1}}+e_{_{P_1 \to P_2}}
-e_{_{P_2}},\\
\deg_\V(\bt_2) &=& 
e_{_{P_2}}+e_{_{P_1[1]}}
-e_{_{P_1\to P_2}},\\
\deg_\V(\bt_3) &=& 
e_{_{P_1\to P_2}} +  e_{_{P_2[1]}}
-e_{_{P_1[1]}},\\
\deg_\V(\bt_4) &=& 
e_{_{P_1[1]}} + e_{_{P_2 \to P_1}}
-e_{_{P_2[1]}},\\
\deg_\V(\bt_5) &=& 
e_{_{P_2[1]}} +  e_{_{P_1}}
-e_{_{P_2 \to P_1}},\\
\deg_\V(\bt_6) &=& 
e_{_{P_2 \to P_1}}+ e_{_{P_2 }}
-e_{_{P_1}}.
\end{eqnarray*}
\end{ex}
\subsection{Conflations}\label{sec:conflations}
Since $K^{[-1,0]}(\proj A)$ is an extension-closed subcategory of the triangulated category $K^b(\proj A)$, it follows by work of Nakaoka and Palu that 
$K^{[-1,0]}(\proj A)$ has the structure of a so-called \emph{extriangulated category} \cite[Remark 2.18]{extriangulated_cats}. We refer the reader to \cite[Definition 2.12]{extriangulated_cats} for the precise definition of an extriangulated category; here we will simply state the facts about the extriangulated structure of  $K^{[-1,0]}(\proj A)$ that are relevant for us.

Firstly, there are distinguished sequences 
\begin{equation}\eta:\qquad X\rightarrowtail Y \twoheadrightarrow Z\label{eqn:eta}\end{equation}
in $K^{[-1,0]}(\proj A)$ called \emph{conflations} that share many of the properties of short exact sequences in exact categories and distinguished triangles in triangulated categories. Concretely, 
a conflation $\eta$ is a sequence of objects in $K^{[-1,0]}(\proj A)$ as above such that there is a short exact sequence of complexes $0\to X'\to Y'\to Z'\to 0$ with entries in $\proj A$ along with homotopy equivalences $X'\to X$, $Y'\to Y$, and $Z'\to Z$ making the obvious diagram commute.
In particular, for such a conflation $\eta$ and any object $W$ in $K^{[-1,0]}(\proj A)$ there are long exact sequences
\[
	\begin{tikzcd}
	{\Hom(Z,W)} & {\Hom(Y,W)} \arrow[d, phantom, ""{coordinate, name=Z}] & \Hom(X,W) \arrow[dll, rounded corners,
to path={ -- ([xshift=2ex]\tikztostart.east)
|- (Z) [near end]\tikztonodes
-| ([xshift=-2ex]\tikztotarget.west)
-- (\tikztotarget)}] \\
	{\Hom(Z,W[1])} & {\Hom(Y,W[1])} & {\Hom(X,W[1])} & 0
	\arrow[from=1-1, to=1-2]
	\arrow[from=1-2, to=1-3]
	\arrow[from=2-1, to=2-2]
	\arrow[from=2-2, to=2-3]
	\arrow[from=2-3, to=2-4]
\end{tikzcd}
\]
and
\[
	\begin{tikzcd}
	{\Hom(W,X)} & {\Hom(W,Y)} \arrow[d, phantom, ""{coordinate, name=Z}] & \Hom(W,Z) \arrow[dll, rounded corners,
to path={ -- ([xshift=2ex]\tikztostart.east)
|- (Z) [near end]\tikztonodes
-| ([xshift=-2ex]\tikztotarget.west)
-- (\tikztotarget)}] \\
	{\Hom(W,X[1])} & {\Hom(W,Y[1])} & {\Hom(W,Z[1])} & 0
	\arrow[from=1-1, to=1-2]
	\arrow[from=1-2, to=1-3]
	\arrow[from=2-1, to=2-2]
	\arrow[from=2-2, to=2-3]
	\arrow[from=2-3, to=2-4]
\end{tikzcd}
\]
see \cite[Corollary 3.12]{extriangulated_cats}.

Secondly, equivalence classes of conflations $X\rightarrowtail Y \twoheadrightarrow Z$ for fixed $X,Z$ are in bijection with elements of $\Hom(Z,X[1])$. In particular, if $\Hom(Z,X[1])=0$, then every such conflation splits, i.e. is equivalent to the conflation $X\rightarrowtail X\oplus Z \twoheadrightarrow Z$ (with obvious maps).

\begin{defn}
	We will call a conflation $\eta$ as in \eqref{eqn:eta} \emph{compatible} if $X\oplus Y$ and $Y\oplus Z$ are presilting.
\end{defn}

\subsection{Almost-split conflations and mutations}\label{sec:almost-split}
We will be interested in certain conflations in $K^{[-1,0]}(\proj A)$ that are close to being split.
We single out two classes of conflations:
\begin{defn}\label{defn:almostsplit}
	Consider a conflation $\eta$ in $K^{[-1,0]}(\proj A)$ as in \eqref{eqn:eta}. Assume that $\eta$ is not split and $X$ and $Z$ are indecomposable.
	\begin{enumerate}
		\item\label{item:almostsplit} The conflation $\eta$ is \emph{almost-split} (\cite[Definition~2.8 and Proposition~2.10]{AR_extriangulated}) if for every indecomposable $W$, any non-isomorphism $W\to Z$ factors through $Y \twoheadrightarrow Z$
			and any non-isomorphism $X\to W$ factors through $X\rightarrowtail Y$.

			This implies in particular that for any indecomposable $W$,
			\begin{equation}\label{eqn:as1}
\Hom(W,Y)\to \Hom (W,Z)
\end{equation}
is an epimorphism if $W$ is not isomorphic to $Z$, and 
\begin{equation}\label{eqn:as2}
\Hom(Y,W)\to \Hom (X,W)
\end{equation}
is an epimorphism if $W$ is not isomorphic to $X$.
		\item The conflation $\eta$ is a \emph{mutation conflation} (\cite[Definition 4.42]{PPPP}) if there exist indecomposable presilting objects $T_i$, $i=1,\ldots,\rank A-1$, such that 
			\[X\oplus \bigoplus_{i=1}^{\rank A-1} T_i\qquad\textrm{and}\qquad Z\oplus \bigoplus_{i=1}^{\rank A-1} T_i\] are basic silting objects, $Y$ is a direct sum of (copies of some of) the $T_i$, and \eqref{eqn:as1} and  \eqref{eqn:as2} are epimorphisms when $W=T_i$ for every $i=1,\ldots, \rank A-1$.
	\end{enumerate}
\end{defn}

Almost-split conflations play an essential role in \emph{Auslander-Reiten theory}, which we now briefly discuss.
Namely, for any indecomposable non-projective $Z$ in $K^{[-1,0]}(\proj A)$, there is an almost-split conflation 
$X\rightarrowtail Y \twoheadrightarrow Z$ that is unique up to isomorphism \cite[Example 5.19]{AR_extriangulated}.  The object $X$ is non-injective and indecomposable, and is called the Auslander-Reiten translate of $Z$. We can thus define a map $\tau$ called \emph{Auslander-Reiten translation} on the isomorphism classes of indecomposable objects of $K^{[-1,0]}(\proj A)$ that takes any non-projective $Z$ to its Auslander-Reiten translate, and takes projective objects to $0$.
This induces a bijection between non-projective and non-injective objects of $K^{[-1,0]}(\proj A)$.

\begin{rem}\label{rem:aslrd}
	When $A$ is LRD, we have an even more straightforward characterization of a conflation $\eta$ as in \eqref{eqn:eta} being almost-split: $\eta$ is not split, $X$ and $Z$ are indecomposable, and respectively \eqref{eqn:as1} (and \eqref{eqn:as2}) are epimorphisms for $W$ not isomorphic to $Z$ (and to $X$).
Indeed, since $A$ is LRD, there are no non-zero maps $Z\to Z$ or $X\to X$ that are not isomorphisms.
\end{rem}

Mutation conflations play an essential role in $\tau$-tilting theory, see \cite{tau-tilting,PPPP}. We will not discuss this in depth here, but note the following \cite[Proposition 4.44]{PPPP}: for any basic silting object $T=\bigoplus_{i=1}^{\rank A} T_i$, and any fixed summand $T_j$ of $T$, there is a unique mutation conflation of the form 
\[T_j\rightarrowtail \widetilde T \twoheadrightarrow T_j'\qquad\textrm{or}\qquad T_j'\rightarrowtail \widetilde T \twoheadrightarrow T_j,\]
where $T_j'$ is an indecomposable presilting object compatible with $T_i$ for all $i\neq j$,  and $\widetilde T$ is a direct sum whose summands are among the $T_i$, $i\neq j$.
From the point of view of the $\tau$-tilting complex $\Delta(A)$, the collection $\{T_i\}_{i\neq j}$ gives a codimension-one face $f$ of $\Delta(A)$, and $T_j$ and $T_j'$ are the two unique vertices of $\Delta(A)$ in the link of $f$.

We have the following relationship between compatible almost-split conflations and mutation conflations:
\begin{prop}\label{prop:mutation}
An almost-split conflation $\eta$ is compatible if and only if it is a mutation conflation.
\end{prop}
\begin{proof}
It follows  immediately from the definitions that a mutation conflation is compatible. 
For the converse, let $T_1,\ldots,T_j$ be representatives of isomorphism classes of the indecomposable direct summands of $Y$. By assumption, the $T_i$, $i=1,\ldots,j$ are compatible with each other, and also with $X$ and $Z$.
Since $\eta$ is non-split, $X$ and $Z$ are not compatible with each other, hence none of the $T_1,\ldots,T_j$ are isomorphic to $X$ or $Z$.

It follows that $X\oplus_{i=1}^j T_i$ can be completed to a basic silting object $X\oplus_{i=1}^{\rank A-1} T_i$, with the $T_1,\ldots,T_{\rank A-1}$ non-isomorphic to $X$. By the surjectivity of  \eqref{eqn:as2} for indecomposable $W\not\cong X$, it follows that every $X\to T_i$ factors through $f:X\to Y$, that is, $f$ is a so-called left $(\add \bigoplus T_i)$-approximation. Moreover, $f$ is minimal in the sense that for any $g:Y\to Y$ satisfying $g\circ f=f$, it follows that $g$ is an automorphism; indeed, this follows from $\eta$ being almost-split \cite[Theorem 2.9]{AR_extriangulated}.

Looking at the triangle
\[
X\xrightarrow{f}Y\longrightarrow Z\longrightarrow X[1]
\]
in $K^b(\proj A)$ corresponding to $\eta$, we see that it is precisely the triangle defining left silting mutation of $X\oplus \bigoplus_{i=1}^{\rank A-1}T_i$ at $X$, see \cite[Definition 2.30]{silting_mutation}. Theorem 2.31 of loc. cit.~gives that $Z\oplus \bigoplus_{i=1}^{\rank A-1}T_i$ is also a basic silting object.  In particular, $Z$ is not isomorphic to any of the $T_i$, and so again by virtue of $\eta$ being almost-split we obtain the surjectivity of \eqref{eqn:as1} for any one of the $T_i$.
\end{proof}
\noindent In many cases of interest, every almost-split conflation is compatible, that is, is a mutation conflation, see Theorem~\ref{thm:directed} in the following section.

\subsection{Connections with $\Mod A$}\label{sec:modA}
As mentioned in \S\ref{sec:twoterm}, the essentially surjective functor
\[
H^0:K^{[-1,0]}(\proj A)\to \Mod A.
\]
has kernel given by the injective objects of $K^{[-1,0]}(\proj A)$ and gives a close relationship between the two categories. Just as we defined Auslander-Reiten translation in $K^{[-1,0]}(\proj A)$, there is a natural notion of Auslander-Reiten translation $\tau$ in $\Mod A$, see \cite[IV.2]{ASS}.\footnote{By abuse of notation, we will use $\tau$ to denote Auslander-Reiten translation in both $K^{[-1,0]}(\proj A)$ and $\Mod A$.}
In particular, for any non-projective indecomposable $M$ in $\Mod A$, there is a distinguished exact sequence $0\to \tau M \to Z \to M\to 0$ 
in $\Mod A$ satisfying a similar property to Definition~\ref{defn:almostsplit}\ref{item:almostsplit}.

For any indecomposable $X$ in $K^{[-1,0]}(\proj A)$ that is not injective, we have
\begin{equation}\label{eqn:tautau}
\tau H^0(X)=H^0(\tau X),
\end{equation}
see e.g.~\cite[Lemma 4.50]{PPPP}.
Moreover, for $X$ and $Y$ indecomposable in $K^{[-1,0]}(\proj A)$
\begin{equation}\label{eqn:homtau}
	\Hom(X,Y[1])=\Hom_\KK(\Hom_A(H^0(Y), H^0(\tau X)),\KK),
\end{equation}
see  \cite[Theorem~3.6]{AR_extriangulated}.

There is a useful characterization of locally representation directed algebras where every almost-split conflation is a mutation conflation:
\begin{thm}[{cf. \cite[Theorem 4.46]{PPPP}}]\label{thm:directed}
	Suppose that $A$ is LRD. Then every almost-split conflation in $K^{[-1,0]}(\proj A)$ is a mutation conflation if and only if for every indecomposable non-injective module $X$ in $\Mod A$, $\Hom_A(X,\tau^2 X)=0$. In particular, if $A$ is representation directed, then every almost-split conflation is a mutation conflation.
\end{thm}
\begin{proof}
	If $A$ is LRD, then every indecomposable $Y$ in $\Mod A$ satisfies
	$\Hom(Y,\tau Y)=0$ and $\Hom_A(Y,Y)\cong \KK$, see e.g.~\cite[Proposition 4.1]{LRD}.
The primary claim is then just the content of \cite[Theorem 4.46]{PPPP} adapted to the terminology we use here. 

	For the case when $A$ is representation directed, we know that $A$ is LRD.
	The claim then follows from the fact that for any order $\prec$ on the indecomposable modules in $\Mod A$ as in the definition of representation directed in \S\ref{sec:repintro}, we we must have $\tau X \prec X$ for any indecomposable module $X$.
This case then follows from the main claim.
\end{proof}

Finally, we can use the connection between $K^{[-1,0]}(\proj A)$ and $\Mod A$ to show the following:
\begin{rem}\label{rem:E}
	The quantity $\phi_A(X,Y)$ agrees with the so-called $E$-invariant of the corresponding $\tau$-rigid pairs introduced in \cite[Section 5]{tau-tilting}. Indeed, if $(\mathsf M, \mathsf P)$ is a $\tau$-rigid pair, then the corresponding 2-term complex is $X:= P_1^{\mathsf M}\oplus \mathsf P\to P_0^{\mathsf M}$, where $ P_{\mathsf M}:=P_1^{\mathsf M}\to P_0^{\mathsf M}\to {\mathsf M}\to 0$ is a minimal projective presentation of $\mathsf M$. So we have that $ X=P_{\mathsf M}\oplus \mathsf P[1]$. Next, if we consider another $\tau$-rigid pair $(\mathsf N, \mathsf Q) $ with associated 2-term complex $Y:= P_{\mathsf N}\oplus \mathsf Q[1]$ then by definition
    \[
    E((\mathsf M, \mathsf P),(\mathsf N, \mathsf Q))= E'((\mathsf M, \mathsf P),(\mathsf N, \mathsf Q)) + E'((\mathsf N, \mathsf Q),(\mathsf M, \mathsf P)),
    \]
    where 
     \[
     E'((\mathsf M, \mathsf P),(\mathsf N, \mathsf Q))= \dim_\KK \Hom_A(\mathsf M,\tau \mathsf N) + \dim_\KK\Hom_A(\mathsf P,\mathsf N).
     \]

     Hence, it is enough to show\footnote{Notice that we are \emph{not} showing that $\dim_k\Hom (X,Y[1])= E'((\mathsf M, \mathsf P),(\mathsf N, \mathsf Q))$.}
     that 
     \begin{equation*}
         \dim_\KK\Hom (X,Y[1])
=
\dim_\KK\Hom_A(\mathsf N,\tau \mathsf M)
+
\dim_\KK\Hom_A(\mathsf P,\mathsf N).
     \end{equation*}
But
\[         
	\Hom (X,Y[1])=\Hom(P_M,Y[1])\oplus \Hom(\mathsf P[1],Y[1])
\]
so the claim follows by applying \eqref{eqn:homtau} to the first term on the right hand side and using that
\[
\Hom(\mathsf P[1],P_N[1])
\simeq \Hom_A(\mathsf P, \mathsf N).
\]\qed
\end{rem}

\subsection{Cluster-tilted algebras}\label{sec:cluster-tilted}

In this subsection we explain how the setting discussed in \S\ref{sec:cluster} fits into the representation-theoretic framework introduced in \S\ref{sec:twoterm}. 

Let $Q$ be a quiver whose underlying unoriented graph is a Dynkin diagram and $\cA(Q)$ the corresponding cluster algebra (\S\ref{sec:clusterintro}).
There is a category $\C_Q$ called the  \emph{cluster category} of $\cA(Q)$ that encapsulates many of the combinatorial features of $\cA(Q)$, see \cite{cluster_cats,keller_orbit,Keller-Reiten-acyclic}. We will not define $\C_Q$ here, but note that it is a Hom-finite $2$-Calabi--Yau triangulated category obtained as an orbit category from the bounded derived category of $\Mod \KK Q$.

An object $T\in\C_Q$ is called \emph{cluster-tilting} if
\[
\add T
=
\{X\in\mathcal C_Q\mid
	\Hom_{\mathcal C_Q}(T,X[1])=0\},
\]
where $\add T$ is the additive closure of $T$ in $\C_Q$.
An algebra of the form
\[
A_T=\operatorname{End}_{\mathcal C_Q}(T)^\op
\]
for a cluster-tilting object $T$ is called a \emph{cluster-tilted algebra} (of finite cluster type); see \cite{cluster-tilted}.
As a special case, the direct sum of the indecomposable projective modules of $\KK Q$ thought of as an object of $\C_Q$ gives a basic cluster-tilting object $T$, and the corresponding cluster-tilted algebra $A_T$ is just $\KK Q$.
Remarkably, cluster-tilted algebras also admit a particularly useful description in terms of quivers with potentials, see \cite{QP1,QP2} for a detailed discussion.

It was shown in \cite[Theorem 4]{caldero-kellerII} that there is a bijection
\begin{equation}\label{eq:bij_alg_cat}
\{\text{cluster variables of }\A(Q)\}
\longleftrightarrow
\{\text{indecomposable rigid objects of }\C_Q\}/\text{iso}
\end{equation}
under which clusters correspond bijectively to the isomorphism classes of basic cluster-tilting objects.\footnote{Recall that $X$ is \emph{rigid} if $\Hom_{\C_Q}(X,X[1])=0$.}  
Moreover, there is a notion of mutation of cluster-tilting objects which is compatible with this last bijection. It follows from \cite[Proposition~4.6 and Theorem~4.7]{tau-tilting} that there is a bijection 
\begin{equation}\label{eq:bij_cat_2-terms}
\{\text{objects of }\mathcal C_Q\}/\text{iso}
\longleftrightarrow
\{\text{objects of } K^{[-1,0]}(\proj A) \}/\text{iso}
\end{equation}
that preserves indecomposability and direct sums, takes rigid objects to presilting objects, and takes cluster-tilting objects to silting complexes. Moreover, this bijection respects mutation of cluster-tilting objects and of silting complexes.

The following folklore result is well-known to experts. For the convenience of the reader we provide a proof here.
\begin{thm}\label{thm:cluster-tilted-complex}
Let $\cA(Q)$ be a skew-symmetric cluster algebra of finite cluster type, 
$T$ a cluster-tilting object of $\C_Q$ and $A_T$ the corresponding cluster-tilted algebra.
Then the bijections \eqref{eq:bij_alg_cat} and \eqref{eq:bij_cat_2-terms} determine an isomorphism of simplicial complexes
\[
\Delta(A_T)
\simeq
\Delta(\cA(Q)).
\]
Under this isomorphism, the compatibility pairing $\phi_{A_T}$ defined in
\eqref{eqn:phiA2} agrees with the compatibility degree of cluster variables. More precisely, if $V,W$ are indecomposable presilting complexes
corresponding to cluster variables $v,w$, then
\[
	\phi_{A_T}(V,W)
=
(v\Vert w).
\]
\end{thm}

\begin{proof}
The bijections \eqref{eq:bij_alg_cat} and \eqref{eq:bij_cat_2-terms} induce bijections between the set of (unlabeled) seeds of $\cA$, the set of isomorphism classes of cluster-tilting objects of $\C_Q$ and the set of isomorphism classes of silting complexes of $K^{[-1,0]}(\proj A)$. Since these bijections are compatible with the different notions of mutations of these sets, we obtain the desired isomorphism of complexes.

We proceed to compare the compatibility pairing with the compatibility degree. For an indecomposable rigid object $\widetilde{V}$ of $\C_Q$ we let $ V$ (respectively $v$) be the corresponding indecomposable presilting complex of $K^{[-1,0]}(\proj A_T)$ (respectively cluster variable of $\cA$), under the bijection \eqref{eq:bij_cat_2-terms} (respectively \eqref{eq:bij_alg_cat}).

It was shown in \cite[Corollary 4.3]{cluster_cats} that for every pair $(\widetilde{V}, \widetilde{W}) $ of indecomposable rigid objects of $\C_Q$ we have that
\[
	(v \Vert w)=\dim_{\KK}\Hom_{\C_Q}(\widetilde{V}, \widetilde{W}[1]).
\]

So we only need to check that 
\[
	\dim_{\KK}\Hom_{\C_Q}(\widetilde{V}, \widetilde{W}[1])= \phi_{A}(V,W).
\]
Under the identification of presilting complexes in $K^{[-1,0]}(\proj A)$ and $\tau$-rigid pairs of $\Mod A$ given in \cite{tau-tilting}, we have by Remark~\ref{rem:E} that
\[
E((M_{V},P_V),(M_W,P_W))= \phi_{A}(V,W),
\]
where $(M_{V},P_V)$ (respectively $(M_{W},P_W)$) is the $\tau$-rigid pair associated to $V$ (respectively $W$) and $E$ is the $E$-invariant of \cite[\S5]{tau-tilting}.

Finally, \cite[Proposition 5.6]{tau-tilting} gives that 
\[
	E((M_{V},P_V),(M_W,P_W))= \dim_{\KK}\Hom_{\C_Q}(\widetilde{V}, \widetilde{W}[1]),
\]
which completes the proof.
\end{proof}

\begin{rem}\label{rem:cluster-tilted}
Although the cluster-tilted algebra $A_T$ depends on the choice of
$T$, by the theorem above, its $\tau$-tilting complex together with its compatibility pairing do not. This implies that all cluster-tilted algebras $A_T$ associated to $Q$ determine the same universal compatible algebra $\B(A_T)\to\cS({A_T})$.  By Theorem~\ref{thm:clustercase}, $\cS({A_T})$ agrees with the cluster algebra with universal coefficients $\A(Q)^\univ$ as long as $Q$ has no $A_1$ component.
This shows in particular that $\cS(\KK Q)$ may be identified with the cluster algebra with universal coefficients of type $Q$ as long as $Q$ has no $A_1$ component.\footnote{See Remark~\ref{rem:a1} for how to deal with the case of an $A_1$ component.}
\end{rem}

\begin{rem}
	The cluster category $\C_Q$ may be viewed as a \emph{categorification} of the cluster algebra $\A(Q)$, which has trivial coefficients. There is also a theory for categorifying cluster algebras in the case of non-trivial coefficients; in particular, see \cite{NC_cat_univ} for a categorification of the cluster algebra $\A(Q)^\univ$ with universal coefficients.
\end{rem}

We note that cluster-tilted algebras of finite cluster type are LRD:

\begin{lemma}\label{lemma:cluster-tilted}
	A cluster-tilted algebra $A$ of finite cluster type is LRD.
\end{lemma}
\begin{proof}
Suppose that $A$ is a cluster-tilted algebra of finite cluster type coming from the Dynkin quiver $Q$.
We first claim that $\KK Q$ is LRD. Indeed, $\KK Q$ is representation directed by \cite[Theorem 5.13]{ASS}.

Since $\KK Q$ also arises as a cluster-tilted algebra from $\C_Q$, the bijection \eqref{eq:bij_cat_2-terms}
induces bijections between the isomorphism classes of indecomposable objects of $K^{[-1,0]}(\proj A)$ and $K^{[-1,0]}(\proj \KK Q)$, and the isomorphism classes of indecomposable presilting objects of these two categories. Hence, since every indecomposable in $K^{[-1,0]}(\proj \KK Q)$ is presilting, the same is true for the category $K^{[-1,0]}(\proj A)$. In other words, $A$ is LRD.
\end{proof}

Using this, we also show:

\begin{lemma}\label{lemma:clustermutation}
	For a cluster-tilted algebra $A_T$ of finite cluster type, every almost-split conflation of $K^{[-1,0]}(\proj A_T)$ is a mutation conflation.
\end{lemma}
\begin{proof}
	Since $A_T$ is locally representation directed by Lemma~\ref{lemma:cluster-tilted}, by \cite[Theorem 4.46]{PPPP} it is enough to show that $\Hom_{A_T}(M, \tau^2M)=0$ for every indecomposable non-projective $A_T$-module $M$.
Consider the functor $F=\Hom_{\C_Q}(T,-): \C_Q \to \mod A_T$. Recall that $F$ induces an equivalence
\[
    \C_Q/\add(T[1])\simeq \mod A_T
\]
and satisfies $F(U[1])\cong\tau(F(U))$ whenever $U$ is indecomposable and $F(U)$ is non-zero.

Choose an indecomposable object $U\in\C_Q$ such that $F(U)\cong M$.  Since $M$ is non-projective we have that $U\notin\add T$.
Furthermore, $\text{End}_{\C_Q} U \cong \KK$. Indeed, this follows from combining e.g.~\cite[Proposition 1.7(d)]{cluster-tilted}, Lemma~\ref{lemma:cluster-tilted}, the fact that every indecomposable object in $\C_Q$ is in the $\tau$-orbit of a projective, and the fact that $\tau$ induces an autoequivalence of $\C_Q$.
Applying this, we see that for any morphisms $a:U\to T$ and $b:T\to U$, we have $ba=0$ (otherwise $ba$ would be invertible, making $U$ a direct summand of $T$).

Let $h:U\to U[2]$ be any morphism.
By definition, the $2$-Calabi--Yau property of $\C_Q$ gives a perfect pairing
\[
    \Hom_{\C_Q}(T,U[2])
    \times \Hom_{\C_Q}(U,T)
    \longrightarrow \KK
\]
that is natural on $T$ and $U$. By naturality, for every $a:U\to T$ and $b:T\to U$,
\[
    \langle hb,a\rangle=\langle h,ba\rangle=0.
\]
Non-degeneracy implies that $hb=0$ for every $b:T\to U$, and hence $F(h)=0$. Finally, fullness of $F$ implies that every morphism $M\to\tau^2M$ is induced by some $h:U\to U[2]$. Thus $\Hom_{A_T}(M,\tau^2M)=0$.
\end{proof}

\section{Almost-split conflations and toric specializations}\label{sec:AR}
\subsection{Compatible conflations and strongly compatible deformations}\label{sec:stronglycompatible}
We fix a $\tau$-tilting finite algebra $A$, and let $\phi=\phi_A$ be the associated compatibility pairing as in \S\ref{sec:twoterm}.
What are the elements of $\compat_\phi$, i.e.~the degrees of the compatible first order deformations of $S_{\Delta(A)}$? It turns out that there is a strong connection between strongly compatible first order deformations of $S_{\Delta(A)}$ and compatible almost-split conflations in $K^{[-1,0]}(\proj A)$.

\begin{defn}\label{defn:degeta}
Given an object $X$ in $K^{[-1,0]}(\proj A)$ that is a direct sum of presilting objects, we let $\deg_\V (X)\in \ZZ^\V$ be the vector whose $v$th entry is the number of direct summands of $X$ isomorphic to the indecomposable presilting object $v\in \V$.
	
Consider a conflation $\eta$ as in \eqref{eqn:eta} where $X,Y,Z$ are all direct sums of presilting objects. We define the \emph{$\ZZ^\V$-degree} of $\eta$ to be 
\[\deg_\V (\eta)=\deg_\V (X\oplus Z)-\deg_\V (Y).
\]
\end{defn}

\begin{lemma}\label{lemma:compatible}
Consider a conflation $\eta$ as in \eqref{eqn:eta}, where $X,Y,Z$ are all direct sums of presilting objects. Then 
for any $W\in \V$,
\begin{align}
	\dim \Hom(X\oplus Z,W[1])\geq \dim \Hom(Y,W[1])\label{eqn:1}\\
	\dim \Hom(W,X[1]\oplus Z[1])\geq \dim \Hom(W,Y[1])\label{eqn:2},
\end{align}
and $\deg_\V (\eta)$ is compatible.

Moreover, if $\eta$ is almost-split, equality holds in \eqref{eqn:1} (respectively \eqref{eqn:2}) unless $W=X$ (respectively $W=Z$), and $\deg_\V (\eta)$ is strongly compatible.
\end{lemma}
\begin{proof}
The inequalities follow immediately from the long exact sequences of \S\ref{sec:conflations} and  the additivity of $\Hom$. The compatibility of $\deg_\V (\eta)$ follows by definition of $\phi_A$.

Let us now assume that $\eta$ is presilting almost-split.
This implies the exactness of
\[
	0\to  \Hom(W,X[1]) \to \Hom(W,Y[1]) \to  \Hom(W,Z[1]) \to 0
\]
if $W\not\cong Z$, and 
\[
	0\to  \Hom(Z,W[1]) \to \Hom(Y,W[1]) \to  \Hom(X,W[1]) \to 0
\]
if $W\not\cong X$,
which implies the desired equalities.
Again by definition of $\phi_A$, this shows  that $\deg_\V (\eta)$ is strongly compatible.
\end{proof}

\begin{thm}\label{thm:t1conflation}
	Consider a compatible conflation 
\begin{equation*}\eta:\qquad X\rightarrowtail Y \twoheadrightarrow Z\end{equation*}
with $X$ and $Z$ indecomposable.	
\begin{enumerate}
	\item If $\eta$ is almost-split then $\deg_\V (\eta)$ is a strongly compatible element of  $\compat_\phi$. \label{confl1}
	\item Conversely, if $\deg_\V (\eta)$ is a strongly compatible element of  $\compat_\phi$ and $A$ is LRD, then $\eta$ is almost-split.\label{confl2}
\end{enumerate}
	\end{thm}
\begin{proof}
	We begin by noting that if $\eta$ is non-split, then the positive part of $\deg_\V (\eta)$ is $\deg_\V (X)+\deg_\V (Z)$.
Indeed, since $\eta$ is non-split, $X$ and $Z$ are not compatible. Since we assume that $\eta$ is compatible, then neither $X$ nor $Z$ can appear as a direct summand of $Y$.

	We now show claim \eqref{confl1}. Assume that $\eta$ is almost-split; this implies in particular that $\eta$ is non-split.
It follows from Lemma~\ref{lemma:compatible} that $\deg_\V (\eta)$ is strongly compatible.
To show that $\deg_\V (\eta)\in\compat_\phi$, we thus need to show that $T^1_{-\deg_\V(\eta)}(\Delta(A))\neq 0$. By Lemma~\ref{lemma:t1a}, it suffices to show that the link of $f:=|\deg_\V (Y)|$ is the join of $\partial\{X,Z\}$ with some other simplicial complex, in other words, $X$ and $Z$ are compatible with $f$, and with every $W$ in the link of $f$ (except $X$ and $Z$).
	But this follows from $X\oplus Y$ and $Z\oplus Y$ being presilting, and the versions of \eqref{eqn:1} and \eqref{eqn:2} with equality.
Hence, we conclude that $\eta\in\compat_\phi$.

	We now show claim \eqref{confl2}. Assume that $\deg_\V(\eta)$ is a strongly compatible element of $\compat_\phi$  and $A$ is LRD. Since $\deg_\V (\eta)\in\compat_\phi$, then $\deg_\V(\eta) \neq 0$ by Theorem~\ref{thm:compt1}, and so again $\eta$ is non-split.
Set $\bu=\deg_\V (\eta)$. As noted at the start of the proof, $\bu^{+}=\deg_\V (X)+\deg_\V (Z)$, so by Theorem~\ref{thm:compt1} $X$ and $Z$ must be indecomposable.

We will use the characterization of almost-splitness in the LRD case from Remark~\ref{rem:aslrd}: we just need to show that 
\eqref{eqn:as1} (respectively \eqref{eqn:as2}) are epimorphisms for indecomposable $W$ not isomorphic to $Z$ (respectively to $X$). Furthermore, since $A$ is LRD, we only need to consider $W$ corresponding to elements of $\V$.

Consider $W\in \V$ not isomorphic to either $X$ or $Z$. By strong compatibility, we have
\begin{align*}
	\dim \Hom(Y,W[1])+\dim \Hom(W,Y[1])&=
	\dim \Hom(X,W[1])+\dim \Hom(W,X[1])\\&+
	\dim \Hom(Z,W[1])+\dim \Hom(W,Z[1]).
\end{align*}
It follows from the long exact sequences of \S\ref{sec:conflations} that 
\[
	0\to \Hom(W,X[1])\to \Hom(W,Y[1])\to \Hom(W,Z[1])\to 0
\]
\[
	0\to \Hom(Z,W[1])\to \Hom(Y,W[1])\to \Hom(X,W[1])\to 0
\]
are short exact sequences. This in turn implies that
\begin{equation*}
\Hom(W,Y)\to \Hom (W,Z)\qquad\textrm{and}\qquad \Hom(Y,W)\to \Hom (X,W)
\end{equation*}
are both epimorphisms.

It remains to consider the cases $W=X$ and $W=Z$.
But since $X$ is presilting, $\Hom(X,X[1])=0$ and so $\Hom(X,Y)\to \Hom (X,Z)$ is an epimorphism. Similarly, since $Z$ is presilting,  $\Hom(Z,Z[1])=0$ and so $\Hom(Y,Z)\to \Hom (X,Z)$ is an epimorphism.
\end{proof}

\begin{cor}\label{cor:conflationt1}
	Suppose that $A$ is representation directed. Then the set of all $\deg_\V (\eta)$ as $\eta$ ranges over the almost-split conflations of $K^{[-1,0]}(\proj A)$ is a subset of $\compat_\phi$ consisting of strongly compatible elements. The same conclusion holds true if more generally, every almost-split conflation in $K^{[-1,0]}(\proj A)$ is a mutation conflation.
\end{cor}
\begin{proof}
	Suppose that every almost-split conflation is a mutation conflation. Then these conflations are compatible by Proposition~\ref{prop:mutation}. The general claim then follows from Theorem~\ref{thm:t1conflation}. 

	The claim regarding representation directed algebras follows as a special case of the general claim by means of Theorem~\ref{thm:directed}.
\end{proof}

\subsection{Canonical toric specializations}\label{sec:canonicaldegen}
Throughout, we fix a $\tau$-tilting finite algebra $A$, and let $\phi=\phi_A$ be the induced compatibility pairing on $\Delta(A)$. 
Recall from \S\ref{sec:toric} that certain subsets $\Omega$ of $\omega_\phi\cap \ZZ^\V$ give rise to toric specializations of $\B(A)\to \cS(A)$ via Theorem~\ref{thm:toric}.
It turns out that in many instances there is a canonical toric specialization of this form:

\begin{thm}\label{thm:toricdegen}
	Let $A$ be an LRD. Then the set
	\[
		\Omega_A=\{\deg_\V (\eta)\ |\ \eta\ \textrm{an almost-split conflation}\}
	\]
	is a strongly compatible toric set contained in $\omega_\phi$, and $\ZZ \Omega_A$ is a saturated sublattice of $\ZZ^\V$. Moreover, if every almost-split conflation is compatible, then 
$\Omega_A$ is contained in $\compat_\phi$.
\end{thm}

Before proceeding with the proof, we introduce some useful related concepts and notation, see \cite[\S3 and \S4]{PPPP}. Let $\C=K^{[-1,0]}(\proj A)$ and denote by $K_0(\C)$ the Grothendieck group of $\C$, i.e~the abelian group generated by indecomposable objects of $\C$ modulo relations coming from conflations. The group $K_0(\C)$ is free of rank equal to the rank of $A$, and a basis for $K_0(\C)$ is given by the classes of the indecomposable projective objects in $\C$.

We may also consider the split Grothendieck group $K_0^{\SP}(\C)$ generated by indecomposable objects of $\C$ modulo relations coming from split conflations; this is naturally identified with $\ZZ^\V$. We consider the natural map 
\[
		\bsg:\ZZ^\V\cong K_0^{\SP}(\C)\to K_0(\C).
	\]
The images of the indecomposable presilting objects in $\C$ under $\bsg$ are called the $g$-vectors of $A$; they are all non-zero. For each maximal face $f$ of $\Delta(A)$, the cone
\[
	\RR_{\geq 0}\{\bsg(e_v)\}_{v\in f}
\]
is a pointed polyhedral cone in $K_0(\C)\otimes \RR$ and the collection of all such cones form the maximal cones in a complete fan called the $g$-fan of $A$.
See e.g.~\cite{gfan}.

\begin{proof}
	It follows immediately from Lemma~\ref{lemma:compatible} that 
	$\Omega_A$ is contained in $\omega_\phi$, and in fact consists of strongly compatible elements. Moreover, if every almost-split conflation is compatible, it follows from Corollary~\ref{cor:conflationt1} that $\Omega_A$ is contained in $\compat_\phi$. It remains to check that $\Omega_A$ satisfies the hypotheses of Definition~\ref{defn:toric} and that $\ZZ \Omega_A$ is a saturated sublattice of $\ZZ^\V$.

	Let $r$ be the rank of $A$, i.e.~ $r=\dim \Delta+1$. There is exactly one almost-split conflation for every non-injective object of $K^{[-1,0]}(\proj A)$, for a total of $\#\V-r$, so the size of $\Omega_A$ is as in Definition~\ref{defn:toric}.

We will now apply \cite[Theorem 4.13]{PPPP} to the category $\C=K^{[-1,0]}(\proj A)$. In the notation of loc.~cit.~we have that $K_0^{\SP}(\C)=\ZZ^\V$. 
	By \cite[Theorem 4.13]{PPPP}, the kernel of $\bsg$ has a basis given by $\deg_\V (\eta)$, as $\eta$ ranges over the almost split conflations, in other words, by $\Omega_A$. Moreover, for any conflation $\eta'$, $\deg_\V (\eta')$ is a non-negative integral linear combination of the degrees of the almost split conflations.

Considering incompatible $X,Y\in \V$, we may assume without loss of generality that $\Hom(w,v[1])\neq 0$. We thus have a non-split conflation
\[
\eta':\qquad X\rightarrowtail E \twoheadrightarrow Y.
\]
By Lemma~\ref{lemma:deg} below, we have that $\deg_\V (\eta')\neq 0$.
Expressing $\deg_\V (\eta')\neq 0$ as a non-negative integral linear combination of the degrees of the almost split conflations and adding $\deg_\V (E)$ to both sides, it follows that $e_X+e_Y$ is the sum of some element of $\Omega_A$ with an element of the semigroup $\ZZ_{\geq 0}\Omega_A+\ZZ_{\geq 0}^\V$, showing condition 
\eqref{condition:one} of Definition~\ref{defn:toric}.

We next show that $\Omega_A$ satisfies \eqref{condition:extra} of Definition~\ref{defn:toric}. Since $\bsg$ maps basis vectors of $\ZZ^\V$ to non-zero, and collections of basis vectors corresponding to maximal faces of $\Delta(A)$ to a common (pointed) cone in the $g$-fan, it follows that for any non-zero $\bu\in\ZZ_{\geq 0}^\V$ with $|\bu|\in \Delta(A)|$, $\bsg(\bu)\neq 0$. 
Thus, such $\bu$ are not in the kernel of $\bsg$. Since $\Omega_A$ is contained in the kernel, it follows that $\bu$ is not in the semigroup (or even group) generated by $\Omega_A$.

Finally, since $\Omega_A$ is a basis of the kernel of $\bsg$, $\ZZ \Omega_A$ is a saturated sublattice of $\ZZ^\V$ and condition \eqref{condition:two} of Definition~\ref{defn:toric} follows.
\end{proof}

\begin{lemma}\label{lemma:deg}
	Consider a non-split conflation $\eta$ in $K^{[-1,0]}(\proj A)$. Then $\deg_\V (\eta)\neq 0$.
\end{lemma}
\begin{proof}
We work in the triangulated category $K^b(\proj A)$ and may realize $\eta$ as a short exact sequence of complexes
$0\to X\to  Y \to Z\to 0$.

Assume that $\deg_\V (\eta)=0$, in which case $Y$ is homotopic to $X\oplus Z$.
Applying $\Hom(Z,-)$ we have the long exact sequence
\[
	\begin{tikzcd}
		& \arrow[d, phantom, ""{coordinate, name=Z1}] &{\Hom(Z,Z[-1])}\arrow[dll, "\delta_{-1}",rounded corners,
to path={ -- ([xshift=2ex]\tikztostart.east)
|- (Z1) [near end]\tikztonodes
-| ([xshift=-2ex]\tikztotarget.west)
-- (\tikztotarget)}] \\
	{\Hom(Z,X)} & {\Hom(Z,Y)} \arrow[d, phantom, ""{coordinate, name=Z}] & \Hom(Z,Z) \arrow[dll, "\delta_0", rounded corners,
to path={ -- ([xshift=2ex]\tikztostart.east)
|- (Z) [near end]\tikztonodes
-| ([xshift=-2ex]\tikztotarget.west)
-- (\tikztotarget)}] \\
	{\Hom(Z,X[1])}&
	\arrow[from=2-1, to=2-2]
	\arrow[from=2-2, to=2-3]
\end{tikzcd}.
\]
Since $\Hom(Z,Y)\cong \Hom(Z,X)\oplus \Hom(Z,Z)$ this implies
\[
	0=\dim_\KK \Image(\delta_{-1})+\dim_\KK \Image(\delta_0),
\]
in particular, $\delta_0=0$. 
But the image of the identity $Z\to Z$ under $\delta_0$ is precisely the class of the conflation $\eta$ in $\Hom(Z,X[1])$, contradicting the hypothesis that $\eta$ as non-split. Hence, we must in fact have $\deg_\V(\eta)=0$.
\end{proof}

By Theorems~\ref{thm:toric} and \ref{thm:toricdegen}, for any LRD algebra $A$, the universal compatible algebra $\B(A)\to \cS(A)$ admits a toric specialization in the sense of \S\ref{sec:toric}. We call this the \emph{canonical} toric specialization of $\B(A)\to \cS(A)$. 
\begin{rem}\label{rem:gpolytope}
	Let $X_A$ be the total space of the canonical toric specialization of $\B(A)\to \cS(A)$ for an LRD algebra $A$, that is, $X_A$ is 
the affine toric variety whose weight cone has generators given by the elements of $\Omega_A$ and the standard basis vectors of $\ZZ^\V$.
This is acted on by the torus $\TT=\spec \KK[\ZZ^\V]$.

There is another natural toric variety one may associate to $A$: the complete toric variety $X(\Sigma_A)$ determined by the $g$-fan $\Sigma_A$ of $A$.
This toric variety $X(\Sigma_A)$ is quite different from $X_A$, in particular, the former has dimension equal to the rank of $A$, and the latter dimension equal to the number of isomorphism classes of indecomposable presilting objects in $K^{[-1,0]}(\proj A)$. 

Nonetheless, these toric varieties may be related as follows. Let $X_A^\vee$ be the normal toric variety whose cone of one-parameter subgroups is the weight cone of $X_A$; this is a toric variety acted on by the dual torus $\TT^\vee=\ZZ^\V\otimes \KK^*$.
Let $H$ be the torus generated by the one-parameter subgroups of $\TT^\vee$ corresponding to the elements of $\Omega_A$. Then $X(\Sigma_A)$ is the quotient under the $H$-action of a certain $\TT^\vee$-invariant open subset of $X_A^\vee$.
This follows from \cite[Theorem 4.13]{PPPP} and standard considerations in toric geometry, cf.~\cite[Proposition 2.3.1.6]{coxbook}.
\end{rem}

We can now leverage our results on toric specializations to give a sufficient criterion for $\cS(A)$ to be a domain.
\begin{cor}\label{cor:domain}
	Let $A$ be a locally representation directed algebra. Suppose that $\B(A)$ is an integral domain. Then $\cS(A)$ is also an integral domain.
\end{cor}
\begin{proof}
	This follows directly from Theorem~\ref{thm:toricdegen} and Theorem~\ref{thm:domain1}.
\end{proof}

\begin{ex}
	We come back to the case where $A$ is the preprojective algebra of type $A_2$ started in Example~\ref{ex:preprojective_A2_family}. The Auslander-Reiten quiver of $K^{[-1,0]}(\proj A)$ (cf.~discussion following statement of Theorem~\ref{thm:pseudo} below) is depicted in Figure~\ref{fig:arquiver_preprojective_A2}. 
    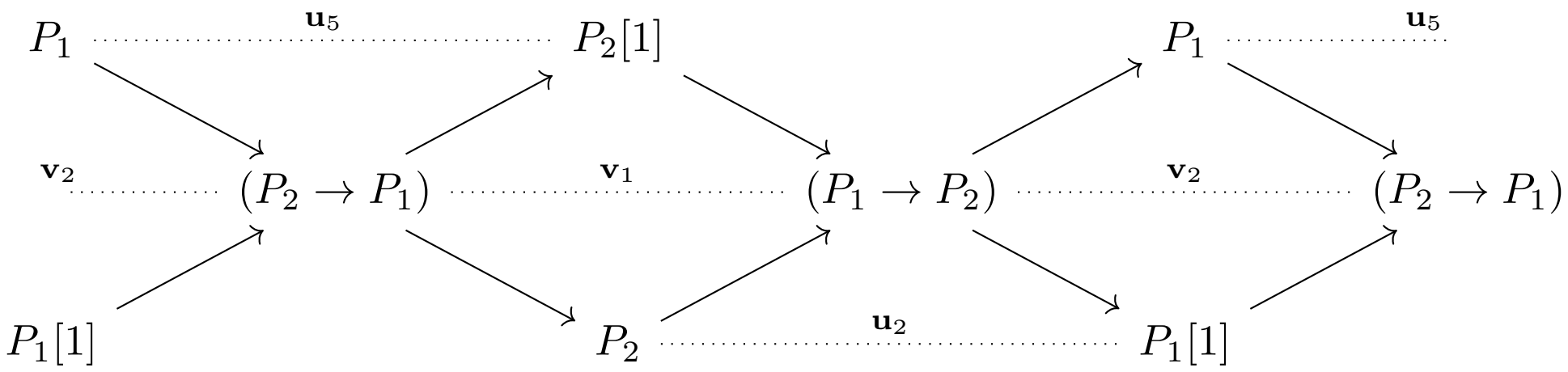
\begin{figure}
        \centering
        \begin{tikzcd}[ampersand replacement=\&]
	 {P_1} \& \& {P_2[1]}  \&\&   {P_1}\& {} \\
	 {} \& {(P_2\to P_1)} \&\& {(P_1\to P_2)} \& \& {(P_2\to P_1)}\\
	 {P_1[1]} \& \& {P_2}  \&\&   {P_1[1] } \& \\
	\arrow["\bu_5",dotted, no head, from=1-1, to=1-3]
    \arrow[from=1-1, to=2-2]
    \arrow[from=2-2, to=1-3]
    \arrow[from=3-1, to=2-2]
    \arrow[from=2-2, to=3-3]
    \arrow["\bv_1", dotted, no head, from=2-2, to=2-4]
    \arrow[from=1-3, to=2-4]
    \arrow[from=3-3, to=2-4]
    \arrow[from=2-4, to=1-5]
     \arrow["\bu_2",dotted, no head, from=3-3, to=3-5]
    \arrow[from=2-4, to=3-5]
    \arrow["\bv_2",dotted, no head, from=2-4, to=2-6]
    \arrow[from=1-5, to=2-6]
    \arrow[from=3-5, to=2-6]
    \arrow["\qquad \qquad \bu_5",dotted, no head, from=1-5, to=1-6]
    \arrow["\bv_2 \qquad \qquad",dotted, no head, from=2-1, to=2-2]
\end{tikzcd}
\caption{The Auslander-Reiten quiver of $K^{[-1,0]}(\proj A)$ for the preprojective algebra of type $A_2$.}
        \label{fig:arquiver_preprojective_A2}
    \end{figure}
Recall that in this case there are only two strongly compatible elements, namely 
    \[
	    \bu_2= e_{{P_2}}+e_{{P_1[1]}}-e_{{P_1\to P_2}}  \qquad \text{and} \qquad \bu_5= e_{{P_1}}+e_{{P_2[1]}}-e_{{P_2\to P_1}}.
    \]
    These elements are associated to the almost split conflations indicated in Figure~\ref{fig:arquiver_preprojective_A2}.
    The other two almost split conflations have $\ZZ^\V$-degrees
    \[
	    \bv_1= e_{{P_1\to P_2}}+ e_{{P_2\to P_1}}-e_{{P_2}}-e_{P_2[1]} \qquad \text{and} \qquad \bv_2= e_{{P_1\to P_2}}+ e_{{P_2\to P_1}}-e_{{P_1}}-e_{P_1[1]}.
    \]

Taking deformation parameters $\bs_1,\bs_2,\bt_2,\bt_5$ corresponding to $\bv_1,\bv_2,\bu_2,\bu_5$, the canonical toric specialization of Theorem~\ref{thm:toricdegen} has coordinate ring
\[
\Q
=\Lambda[\bz_{v}\mid v\in \V]/\langle f'_1,\dots,f'_9\rangle,
\]
where
\begin{align*}
	f'_1 &= \bz_{_{P_1[1]}}\bz_{_{P_2\to P_1}}
	-\bz_{_{P_2[1]}}\bs_1\bt_2,\\
f'_2 &= \bz_{_{P_1\to P_2}}\bz_{_{P_2\to P_1}}
       -\bs_1\bs_2\bt_2\bt_5,\\
f'_3 &= \bz_{_{P_2}}\bz_{_{P_2\to P_1}}
       -\bz_{_{P_1}}\bs_2\bt_2,\\
       f'_4 &= \bz_{_{P_1\to P_2}}\bz_{_{P_2[1]}}
       -\bz_{_{P_1[1]}}\bs_2\bt_5,\\
       f'_5 &= \bz_{_{P_2}}\bz_{_{P_2[1]}}
       -\bs_2\bt_2\bt_5,\\
       f'_6 &= \bz_{_{P_1}}\bz_{_{P_2[1]}}
       -\bz_{_{P_2\to P_1}}\bt_5,\\
       f'_7 &= \bz_{_{P_2}}\bz_{_{P_1[1]}}
       -\bz_{_{P_1\to P_2}}\bt_2,\\
       f'_8 &= \bz_{_{P_1}}\bz_{_{P_1[1]}}
       -\bs_1\bt_2\bt_5,\\
f'_9 &= \bz_{_{P_1}}\bz_{_{P_1\to P_2}}
       -\bz_{_{P_2}}\bs_1\bt_5.
\end{align*}
Here $\Lambda=\KK[\bs_1,\bs_2,\bt_2,\bt_5]$.
These equations follow from looking at the linear relations among the basis vectors $e_v$ and $\bu_2,\bu_5,\bv_1,\bv_2$.

By Theorem~\ref{thm:toric}, this toric specialization must be induced from the universal compatible algebra $\B(A)\to\cS(A)$. By comparing the $f_i$ and $f_i'$, it is straightforward to see that the inducing map is the ring homomorphism
\begin{align*}
	\KK[\bt_1,\ldots,\bt_6]/
{\bigl(
\bt_3\bt_4-\bt_1\bt_6,\;
\bt_2\bt_3-\bt_5\bt_6,\;
\bt_4\bt_5-\bt_1\bt_2
\bigr)}
&\to \Lambda
\end{align*}
sending
\begin{align*}
\bt_1&\mapsto \bs_1\bt_5\\
\bt_2&\mapsto\bt_2\\
\bt_3&\mapsto \bs_2\bt_5\\
\bt_4&\mapsto \bs_1\bt_2\\
\bt_5&\mapsto \bt_5\\
\bt_6&\mapsto \bs_2\bt_2.
\end{align*}

In this example, $\spec \cS(A)\to \spec \B(A)$ was already a flat map of toric varieties, but the base $\spec \B(A)$ was singular. The canonical toric specialization corresponds to a birational (but not proper) morphism resolving the singularities of the base.
\end{ex}

\subsection{Prescriptive toric sets}\label{sec:prescriptive}
What kind of information about $A$ can we recover from a toric set $\Omega$, for instance, the canonical toric set $\Omega_A$ of Theorem~\ref{thm:toricdegen}? By Proposition~\ref{prop:Scomplex}, the complex $\Delta(A)$ is determined by $\Omega$.
Asking for more, recall from Definition~\ref{defn:prescriptive} that a \emph{prescriptive} toric set $\Omega$ of strongly compatible elements determines the compatibility pairing $\phi_A$ up to scaling. 

We suspect that for $A$ connected and LRD, the canonical toric set $\Omega_A$ is prescriptive. We can prove this  under the stronger hypothesis that $A$ is connected and representation directed. In that case,  $\Omega_A\subseteq \compat_\phi$ by Theorem~\ref{thm:directed}.

\begin{thm}\label{thm:prescriptive}
	Let $A$ be a connected representation-directed finite dimensional algebra. Let $\Omega_A$ be the toric set of Theorem~\ref{thm:toricdegen} corresponding to Auslander-Reiten sequences. Then  $\Omega_A$ is prescriptive (cf.~Definition~\ref{defn:prescriptive}).
\end{thm}
\begin{proof}
	Let $C$ be a symmetric $\V\times\V$ matrix with $(v,w)$-entry equal to $0$ if $v,w$ are compatible and equal to the non-zero unknown $c_{vw}=c_{wv}$ if $v,w$ are incompatible. Let $C_v$ denote the $v$th row of $C$. We will show that the equations
\begin{equation}\label{eqn:cv}C_v\cdot \bu =0\qquad \textrm{for all}\ \bu\in \Omega_A\ \textrm{and}\ v\in\V\setminus|\bu^+|\end{equation}
in the unknowns $c_{vw}$ uniquely determine $C$ up to a constant factor. This will show the theorem.

Since $A$ is representation directed, we may order the set $\V$ such that if $v,w\in\V$ and $w\prec v$ then there are no morphisms from $v$ to $w$.

We first claim that if $v$ is an indecomposable projective object of $K^{[-1,0]}(\proj A)$, then the equations \eqref{eqn:cv} determine the row $C_v$ up to scaling by a constant factor.
Indeed, we only need to consider $c_{vw}$ for $w\in \V$ not compatible with $v$. This implies that $w$ is not projective, hence for each such $w$ there is $\bu(w)\in \Omega_A$ such that $|\bu(w)^+|=\{w,\tau(w)\}$. Here $\tau$ is the Auslander-Reiten translation of $K^{[-1,0]}(\proj A)$.

We now consider the equations \eqref{eqn:cv} for our fixed $v$ and for $\bu=\bu(w)$ with $w$ incompatible with $v$ and $\tau(w)\neq v$. The partial order implies that this system of equations has full rank. Since there is one equation less than the number of $w$ incompatible with $v$, we obtain that $C_v$ is determined up to a  scalar multiple.

The rows $C_v$ are also determined up to scalar multiple when $v$ is an indecomposable injective object. The argument is similar to above, except that we consider \eqref{eqn:cv} for $\bu=\bu(w)$ with $w$ incompatible with $v$, and $\tau(v)\neq w$, and $\bu(w)\in \Omega_A$ such that $|\bu(w)^+|=\{w,\tau^{-1}(w)\}$.

We now observe that if we know the row $C_v$ for $v$ projective, then we also know the row $C_{v[1]}$. Indeed, $v[1]$ is injective, hence $C_{v[1]}$ is determined up to scaling. Moreover, $v,v[1]$ are incompatible, so the equality $c_{v[1]v}=c_{vv[1]}$ determines the scaling factor.
In a similar fashion if we know the row $C_{v[1]}$, then we know the row $C_v$.

We next claim that if we know the row $C_v$ for $v$ projective, we also know the row $C_w$ for any other projective $w$. Since $A$ is connected, it suffices to show this claim when there is a nonzero morphism from $v$ to $w$, or from $w$ to $v$. Suppose there is a nonzero morphism $v\to w$. Then both $v$ and $w$ are incompatible with $v[1]$. 
We have that $C_{v[1]}$ is known by the above, so $c_{v[1]w}=c_{wv[1]}$ is known, and so $C_w$ is also known. A similar argument applies when we instead have a map from $w$ to $v$.

To summarize so far, we have seen that all rows $C_{v}$ with $v$ either projective or injective are determined up to a single scalar.
We claim now that this is true for arbitrary $v$, and prove this by induction using our order on the set $\V$. The smallest $v$ is necessarily projective, so the base case is taken care of. Consider arbitrary $v\in \V$, and suppose that we have determined all $C_{v'}$ with $v'\prec v$. Take $w\in \V$ incompatible with $v$. We have determined $c_{vw}=c_{wv}$ by induction if $w\prec v$, and by previous arguments if $w$ is injective. It remains to consider those incompatible $w$ with $v\prec w$ but $w$ not injective. For any such $w$, let $\bu(w)$ be such that $|\bu(w)^+|=\{w,\tau^{-1}(w)\}$. We consider the resulting equations 
\eqref{eqn:cv} for our fixed $v$ and for $\bu=\bu(w)$ as $w$ ranges over all $w\in \V$ with $v\prec w$, $w$ incompatible with $v$, and $w$ not injective. By our order on $\V$, this system has full rank, and so the $c_{vw}$ are also determined.
\end{proof}

\subsection{Recovering locally representation directed algebras}\label{sec:pseudo}
Let $A$ be a locally representation directed algebra.
In good situations, we can recover even more information about $A$ from the canonical toric set $\Omega_A$ than just $\Delta(A)$ and $\phi(A)$.

Fix now a flag complex $\Delta$ that is a sphere and a compatibility pairing $\phi$. 
\begin{defn}\label{defn:labeled}
A \emph{$\phi$-labeled algebra} is a pair $(A,\rho)$ consisting of a $\tau$-tilting finite algebra $A$ together with an isomorphism $\rho:\Delta(A)\to \Delta$ such that for all $X,Y\in\Delta(A)$, 
\[
\phi_A(X,Y)=\phi(\rho(X),\rho(Y)).
\]
An isomorphism of $\phi$-labeled algebras $(A,\rho)$, $(A',\rho')$ is an isomorphism $A\to A'$ such that the induced isomorphism $\Delta(A)\to\Delta(A')$ is compatible with the maps $\rho,\rho'$.
\end{defn}
\noindent When no confusion can arise, we may simply refer to a $\phi$-labeled algebra as $A$, leaving the labeling $\rho$ implicit.

\begin{rem}\label{rem:op}
	Let $A$ be a $\tau$-tilting finite algebra, and let $A^\op$ be the opposite algebra.
	Then the functor $\Hom_A(-,A)$ gives a duality between the categories $\Proj A$ and $\Proj A^\op$.
    This extends to give a duality  between the categories $K^b{(\proj A)}$ and $K^b(\proj A^\op)$.
    Under this duality, a complex $P^{-1}\to P^0\in K^{[-1,0]}(\proj A)$ is taken to a complex supported in degrees $0$ and $1$. Hence, composing with the shift functor $[1]$
	\[
		X\mapsto \DD(X)=\Hom_A(X,A)[1]
	\]
gives a duality $\DD$ between $K^{[-1,0]}(\proj A)$ and $K^{[-1,0]}(\proj A^\op)$.
Moreover, 
\[
	\dim_\KK \Hom_{K^b(\proj A)}(X,Y[1])=\dim _\KK \Hom_{K^b(\proj A^\op)}(\DD(Y),\DD(X)[1])
\]
so $\DD$ gives a canonical identification of $\Delta(A)$ with $\Delta(A^\op)$ that is compatible with $\phi_A$ and $\phi_{A^\op}$. 
	
As a consequence of this, given a $\phi$-labelling $\rho:\Delta(A)\to \Delta$ of $A$, we also obtain a canonical labelling $\rho^\op=\rho\circ \DD^{-1}$ of $A^\op$. We call $(A^\op,\rho^\op)$ the opposite $\phi$-labeled algebra of $(A,\rho)$. 
\end{rem}

Consider a vector $\bu\in \omega_\phi\cap \{-1,0,1\}^\V$ with $\#|\bu^+|=2$. We define the \emph{mesh} of $\bu$ to be the graph whose vertices  are the elements of $\V$ in the support of $\bu$, and with an edge between $v,w$ if $\bu_v$ and $\bu_w$ have opposite signs. An orientation of the mesh\footnote{If $\bu^-=0$, then the mesh consists solely of two isolated vertices. An orientation of the mesh just involves declaring one vertex to be the source and the other to be the sink.}
is an orientation of the edges such that the elements of $|\bu^+|$ are the unique source $v$  and sink $w$ of the directed graph. There are exactly two possible orientations. If we have fixed an orientation, we define $\tau(w)=v$, where $w$ is the sink and $v$ is the source.\footnote{The reason that we will only need to consider meshes with a single arrow between any two vertices is because we are working in the representation finite case, see Lemma~\ref{lemma:2cycle}.}
\begin{defn}\label{defn:pseudo}
A finite set $\Omega\subseteq \omega_\phi\cap \ZZ^\V$
is \emph{pseudo Auslander-Reiten}
if \begin{enumerate}
	\item For each $\bu\in \Omega$, $\bu\in\{-1,0,1\}^\V$ and $\#|\bu^+|=2$;
	\item Each $v\in \V$ appears in $|\bu^+|$ for at least one and at most two different $\bu\in \Omega$;
	\item The meshes coming from $\bu \in \Omega$ can be oriented in such a way that:
		\begin{enumerate}
			\item For all $v\in \V$, $v$ is the sink of at most one mesh and the source of at most one mesh.
			\item Any (unoriented) edge appearing in two meshes has the same orientation.
			\item If $v$ is a source (respectively sink) of a fixed oriented mesh, then all oriented edges with $v$ as source (respectively target) belong to the given mesh.
\end{enumerate}
\end{enumerate}
The quiver resulting from a choice of orientations satisfying the above is called a \emph{pseudo Auslander-Reiten quiver} for $\Omega$. It comes equipped with a map $\tau$ from the set of all vertices appearing as sinks in meshes to the set of all vertices appearing as sources in meshes.
A vertex is projective (respectively injective) if it is not the sink (respectively source) of any oriented mesh. We extend $\tau$ to projective vertices by defining $\tau(v)=0$ for $v$ projective.
\end{defn}
\begin{rem}\label{rem:pseudo} If $\Omega$ is pseudo Auslander-Reiten, then every pseudo Auslander-Reiten quiver for $\Omega$ has the same underlying undirected graph. Any two such quivers differ from each other by reversing the direction of the arrows in some number of connected components in the underlying undirected graph. In particular, if the underlying graph is connected, there are exactly two pseudo Auslander-Reiten quivers for a pseudo Auslander-Reiten toric set $\Omega$.
\end{rem}

The following is our main result of the section:
\begin{thm}\label{thm:pseudo}
	Let $\Delta$ be a flag complex that is a sphere and is not a join of two lower-dimensional complexes. Let $\phi$ be a compatibility pairing for $\Delta$.
Then there is an injective map
\begin{equation}
	\Big\{\parbox{3cm}{$\phi$-labeled basic LRD algebras}\Big\}\Big/\sim\ \longrightarrow \ \Big\{\parbox{4.5 cm}{strongly compatible pseudo Auslander-Reiten toric sets}\Big\}\tag{$\dagger$}\label{eqn:dagger}
\end{equation}
taking a $\phi$-labeled algebra $(A,\rho)$ to the image under $\rho$ of the degrees of the almost-split conflations of $K^b{[-1,0]}(\proj A)$. Here, $\sim$ is the equivalence relation generated by isomorphism of $\phi$-labeled algebras and taking opposites.

Moreover, if $A$ is a $\phi$-labeled LRD algebra with every almost-split conflation a mutation conflation, then its image under \eqref{eqn:dagger} is a toric subset of $\compat_\phi$. 
\end{thm}

\noindent{We say that a toric set $\Omega$ is \emph{Auslander-Reiten} if it is in the image of the map of the theorem.

We interpret Theorem~\ref{thm:pseudo} to say that for any basic LRD algebra $A$, its universal compatible algebra $\B(A)\to \cS(A)$ contains the information of \emph{all} basic LRD algebras $A'$ whose compatibility pairing agrees with $\phi_A$ under some bijection between the indecomposable objects of $K^{[-1,0]}(\proj A)$ and  $K^{[-1,0]}(\proj A')$. Indeed, each such $A'$ determines a toric specialization of $\B(A)\to \cS(A)$, and by the theorem we may recover $A'$ up to isomorphism and taking opposites from the toric set underlying this toric specialization. This is most salient when we restrict our attention to LRD algebras with the property that every almost-split conflation is a mutation conflation, and $A$ such that every element of $\compat_{\phi_A}$ is strongly compatible. In this situation, all the toric specializations of interest are obtained simply by setting some of the deformation parameters $\bt_\bu$, $\bu\in\compat_{\phi_A}$ equal to zero, cf.  Remark~\ref{rem:onlyprimitive}.

Before proving Theorem \ref{thm:pseudo} below, we recall some facts about Auslander-Reiten quivers.
Recall that the Auslander-Reiten quiver $\widetilde\Gamma(A)$ of $K^{[-1,0]}(\proj A)$ is the quiver whose vertices are isomorphism classes of indecomposable  objects of $K^{[-1,0]}(\proj A)$. For indecomposable $X,Y$, the number of arrows in $\widetilde \Gamma(A)$ from $[X]$ to $[Y]$ is 
\[
\dim_\KK \rad(X,Y)/\rad^2(X,Y)
\]
where $\rad(X,Y)$ is the space of non-invertible maps $X\to Y$, and $\rad^2(X,Y)$ is the space of maps $X\to Y$ that factor as a composition of two non-invertible maps. See \cite{AR_extriangulated} for details.\footnote{Since we are working over an algebraically closed field, the multiplicity that one typically associates to each vertex of $\widetilde \Gamma(A)$ will always be one.}
The  Auslander-Reiten quiver $\Gamma(A)$ of $\Mod A$ is the quiver obtained from $\widetilde\Gamma(A)$ by deleting all injective vertices.
We note that the Auslander-Reiten translation $\tau$ (see \S\ref{sec:conflations}) gives a bijection between the sets of non-projective vertices and non-injective vertices of 
$\widetilde\Gamma(A)$.

\begin{rem}\label{rem:reverse}
	Given a finite dimensional algebra $A$, under the bijection of indecomposable objects of $K^{[-1,0]}(\proj A)$ and $K^{[-1,0]}(\proj A^\op)$ induced by $\DD$, the Auslander-Reiten quiver $\widetilde\Gamma(A^\op)$ of $K^{[-1,0]}(\proj A^\op)$ is obtained from  $\widetilde\Gamma(A)$ by reversing all arrows. Indeed, this follows immediately from the duality of categories between  $K^{[-1,0]}(\proj A)$ and $K^{[-1,0]}(\proj A^\op)$.
\end{rem}

We need to know a bit more about the structure of $\widetilde\Gamma(A)$ when $A$ is representation finite:
\begin{lemma}\label{lemma:2cycle}
Let $A$ be a representation finite algebra.
\begin{enumerate}
	\item The number of arrows between any two vertices of $\widetilde\Gamma(A)$ is either $0$ or $1$.
	\item If $A$ is LRD, then there are no two-cycles in $\widetilde\Gamma(A)$.
\end{enumerate}
\end{lemma}
\begin{proof}
	Let $X,Y$ be two vertices of $\widetilde\Gamma (A)$. We start with the first claim, considering arrows from $X$ to $Y$. Since there are no maps between projective and injectives in $K^{[-1,0]}(\proj A)$, we may assume that $X,Y$ are both non-injective or both non-projective.

	If $X,Y$ are both non-injective, then this follows from \cite[\S3.5]{riedtmann}. If $X,Y$ are both non-projective, we may instead consider $\widetilde\Gamma (A^\op)$ and apply Remark~\ref{rem:reverse}. The first claim follows.

For the second claim, suppose that $X,Y$ are distinct; we show there is no two-cycle with vertices $X$ and $Y$. Again, we may assume that $X,Y$ are both non-injective or both non-projective.
Suppose first that $X,Y$ are both non-injective. In $\Mod A$, any arrow in $\Gamma(A)$ corresponds to either an injection or a surjection, hence a two-cycle must compose to give a non-zero non-isomorphism in $\Mod A$ from $H^0(X)$ or $H^0(Y)$ to itself. But this is impossible: since $A$ is LRD, \cite{draxler} implies $\Hom_A(M,M)\cong \KK$ for any indecomposable $M$ in $\Mod A$.

Finally, if instead $X,Y$ are both non-projective, we may apply the same argument in $K^{[-1,0]}(\proj A^\op)$ after applying $\DD$. \end{proof}

When $A$ is representation finite, the almost-split conflations can easily be read off of $\widetilde\Gamma(A)$: for $Z$ non-projective, the corresponding almost-split 
conflation \[X \rightarrowtail \bigoplus_i Y_i \twoheadrightarrow Z\] has middle term equal to the direct sum of all indecomposables $Y_i$ with an arrow in $\widetilde\Gamma(A)$ to $Z$. This is equivalently the direct sum of all indecomposables $Y_i$ with an arrow from $X=\tau(Z)$; this also uniquely determines $X$. The maps in the conflation correspond exactly to the above-mentioned arrows.
See e.g.~\cite{AR_extriangulated}.

\begin{rem}\label{rem:ARconnected}
	Assume that $A$ is connected and representation finite. Then $\Gamma(A)$ is connected by \cite[IV.5.4]{ASS}. 

It follows that for $A$ basic, connected, and representation finite, $\widetilde\Gamma(A)$ is also connected unless $A$ is a path algebra of type $A_1$.
Indeed, using Remark~\ref{rem:reverse}, every vertex of $\widetilde\Gamma(A)$ can be viewed as belonging to either $\Gamma(A)$ or $\Gamma(A^\op)$, so $\widetilde\Gamma(A)$ has at most two connected components. But if we are not in the $A_1$-case, $\widetilde\Gamma(A)$ has a vertex that is neither injective nor projective, i.e. belongs to both $\Gamma(A)$ and $\Gamma(A^\op)$, so $\widetilde\Gamma(A)$ is connected.
\end{rem}

We now prove Theorem~\ref{thm:pseudo}.
\begin{proof}[Proof of Theorem~\ref{thm:pseudo}]
	We first will show that the map described in the theorem is well-defined. 
Fix an LRD algebra $A$ with labelling $\rho$.	By Theorem~\ref{thm:toricdegen}, the image of the canonical toric set $\Omega_A$ in $\ZZ^\V$ is a strongly compatible toric set.
We claim that the image of $\Omega_A$ in $\ZZ^\V$ is also pseudo Auslander-Reiten. The first condition of Definition~\ref{defn:pseudo} follows from the above description of almost-split conflations in the representation finite case. The second condition follows from the fact that Auslander-Reiten translation $\tau$ and its inverse $\tau^{-1}$ are injective, and that there are no injective-projective objects in $K^{[-1,0]}(\proj A)$.
The third condition of Definition~\ref{defn:pseudo} again follows from the structure of the extended Auslander-Reiten quiver for $\Mod A$, and the fact that for $A$ LRD, $\widetilde\Gamma(A)$ has no two-cycles, see Lemma~\ref{lemma:2cycle}.

To complete the proof that the map is well-defined, we need to show that the images of $\Omega_A$ and $\Omega_{A'}$ in $\ZZ^\V$ agree if $(A,\rho)$ and $(A',\rho')$ are isomorphic $\phi$-labeled LRD algebras, or $(A',\rho')$ is the opposite of $(A,\rho)$. For $(A,\rho)$ and $(A',\rho')$ isomorphic this is immediate. For $(A',\rho')$ the opposite of $(A,\rho)$, under the identification of vertices obtained by $\rho'^{-1}\circ \rho$, $\widetilde\Gamma(A')$ is obtained from $\widetilde\Gamma(A)$ simply by reversing all arrows (cf. Remark~\ref{rem:reverse}). It follows from the description of almost-split conflations in terms of the Auslander-Reiten quiver that the images of $\Omega_A$ and $\Omega_{A'}$ agree.

Having shown that the map is well-defined, we now show that it is injective. Let $\Omega$ be a strongly compatible pseudo Auslander-Reiten toric set that arises as the image of the canonical toric set $\Omega_A$ for some $\phi$-labeled LRD algebra $(A,\rho)$. Since $\Delta$ is not a join of lower-dimensional complexes, $A$ is connected (Lemma~\ref{lemma:connectedjoin}). By Remark~\ref{rem:ARconnected}, $\widetilde\Gamma(A)$ is connected as well, unless it consists of two isolated vertices. By Remark~\ref{rem:pseudo}, it follows that there are precisely two possible pseudo Auslander-Reiten quivers for $\Omega$: the image of  $\widetilde\Gamma(A)$ under the map induced by $\rho$, and the image of $\widetilde\Gamma(A^\op)$ under the map induced by $\rho^\op$. Since any representation finite algebra in characteristic zero is standard, i.e.~ its module category is determined by its Auslander-Reiten quiver \cite{standard}, it follows that the only $\phi$-labeled basic algebras mapping to $\Omega$ are isomorphic to $(A,\rho)$ or its opposite.
\end{proof}

\begin{rem}
	The motivating example for Theorem~\ref{thm:pseudo} is the set of cluster-tilted algebras for some connected Dynkin quiver $Q$ not equal to $A_1$, see \S\ref{sec:cluster-tilted}. By Theorem~\ref{thm:cluster-tilted-complex}, we may view these all as $\phi$-labeled algebras, where $\phi$ is the compatibility degree for the cluster algebra $\A(Q)$. The universal compatible algebra for any of these cluster-tilted algebras is identified with the cluster algebra with universal coefficients of type $Q$ (Remark~\ref{rem:cluster-tilted}). See Remark \ref{rem:a1} for how to deal with the $A_1$-case.

Toric specializations of cluster algebras have been extensively studied, see e.g. \cite{Bos22,toric_degenerations,NObodies,BMN21,FO25,GKS20,GHKK,RW19}. In particular, for any choice of cluster of the cluster algebra $\A(Q)$, there is a toric specialization of $\A(Q)^\univ$, see \cite[Theorem 0.9 and \S8]{GHKK}. As in \S\ref{sec:cluster-tilted}, these clusters correspond to cluster-tilting objects, and hence to different choices of cluster-tilted algebras for $Q$. It is straightforward to verify that, under the identification of $\A(Q)^\univ$ with the universal compatible algebra of any cluster-tilted algebra for $Q$, the toric specialization of $\A(Q)^\univ$ coming from some cluster coincides with the canonical toric specialization of $\cS(A)$ for the cluster-tilted algebra $A_T$ corresponding to this cluster.
\end{rem}

We illustrate this interpretation of Theorem~\ref{thm:pseudo} with a further example:
\begin{ex}\label{ex:a4rad}
	We consider the flag simplicial complex $\Delta$ with vertex set $\V=\{1,\ldots,13\}$, and edge adjacency matrix in Table~\ref{table:matrix}.
This is a four-dimensional sphere; indeed we will see below that $\Delta=\Delta(A)$ for a $\tau$-tilting finite algebra $A$.
	We also view this matrix as encoding a compatibility pairing $\phi$ on $\Delta$, i.e. the pairing of Example~\ref{ex:trivial}.

	\begin{table}
	\[
\left(		\begin{array}{c c c c c c c c c c c c c}
0&1&0&0&0&1&0&0&0&0&0&0&1\\
      1&0&1&1&0&0&1&0&0&1&0&0&0\\
      0&1&0&1&1&0&0&1&0&0&1&0&0\\
      0&1&1&0&1&1&0&0&1&0&0&1&0\\
      0&0&1&1&0&1&1&0&0&1&0&0&1\\
      1&0&0&1&1&0&1&0&0&0&1&0&0\\
      0&1&0&0&1&1&0&1&0&0&0&1&0\\
      0&0&1&0&0&0&1&0&1&0&0&0&0\\
      0&0&0&1&0&0&0&1&0&1&0&0&0\\
      0&1&0&0&1&0&0&0&1&0&1&0&0\\
      0&0&1&0&0&1&0&0&0&1&0&1&0\\
      0&0&0&1&0&0&1&0&0&0&1&0&1\\
      1&0&0&0&1&0&0&0&0&0&0&1&0
\end{array}\right).
	\]
	\caption{Edge adjacency matrix for Example \ref{ex:a4rad}}\label{table:matrix}
\end{table}

	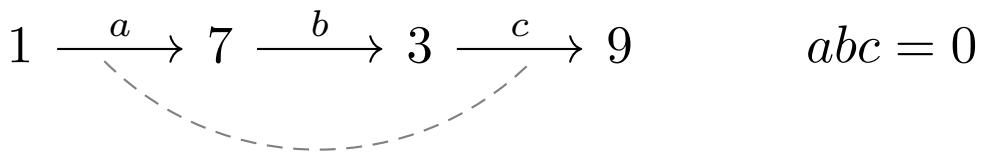
\begin{figure}
	\[
\begin{tikzcd}[ampersand replacement=\&,
execute at end picture={
	 \centerarc[gray,densely dashed](-1.15,1.3)(-135:-45:2)
  }
	]
	1 \& 7 \& 3  \& 9 \&{abc=0}
	\arrow["a", from=1-1, to=1-2]
	\arrow["b", from=1-2, to=1-3]
	\arrow["c", from=1-3, to=1-4]
\end{tikzcd}
	\]
	\caption{Quiver with relations for $A_4/\rad^3$ (Example~\ref{ex:a4rad})}\label{fig:a4rad}
\end{figure}

We let $A$ be the path algebra of the quiver $Q$ pictured in Figure~\ref{fig:a4rad}, modulo the relation $abc=0$; this is simply the algebra of type $A_4$ modulo the cube of the radical ideal. The Auslander-Reiten quiver of $K^{[-1,0]}(\proj A)$ is pictured in Figure~\ref{fig:a4radAR}. In the top of the figure, vertices are labeled by indecomposable two-term silting complexes; in the bottom of the figure, vertices are labeled by $1,\ldots,13$ to give a $\phi$-labelling of $A$.
We have denoted the projective vertices in bold and the injective vertices in gray.
We see from the Auslander-Reiten quiver that $A$ is representation directed, so in particular it is LRD.

The $\phi$-labelling of $A$ explains why we labeled the vertices of the quiver $Q$ by $1,7,3,9$. Indeed, the vertices labeled respectively $1,7,3,9$ in the Auslander-Reiten quiver correspond exactly to the indecomposable projectives at the corresponding vertex of $Q$. Note that once we have labeled the image of the indecomposable projectives of $A$ in $\Delta$, the images of the other indecomposable presilting objects are uniquely determined.

	\begin{figure}
\begin{tikzcd}[ampersand replacement=\&,column sep=.1cm,row sep=scriptsize]
	\&\& P_7 \&\& P_9[1] \&\&\&\&\&\&\&\& \\
	\\
	\\
	\& P_3 \&\& (P_9\to P_7) \&\& (P_3\to P_1) \&\& P_7[1] \\
	P_9 \&\& (P_9\to P_3) \&\& (P_3\to P_7) \&\& (P_7\to P_1) \&\& P_1[1] \\
	\\
	\&\&\&\& P_1 \&\& P_3[1] \\
	\&\&\&\&\&\&\&\&\&\&\&\& {{}}
	\arrow["{\bu_7}", dotted, no head, from=1-3, to=1-5]
	\arrow[from=1-3, to=4-4]
	\arrow[from=1-5, to=4-6]
	\arrow[from=4-2, to=1-3]
	\arrow["{\bu_3}", dotted, no head, from=4-2, to=4-4]
	\arrow[from=4-2, to=5-3]
	\arrow[from=4-4, to=1-5]
	\arrow["{\bu_4}", dotted, no head, from=4-4, to=4-6]
	\arrow[from=4-4, to=5-5]
	\arrow[from=4-4, to=7-5]
	\arrow["{\bu_5}", dotted, no head, from=4-6, to=4-8]
	\arrow[from=4-6, to=5-7]
	\arrow[from=4-6, to=7-7]
	\arrow[from=4-8, to=5-9]
	\arrow[from=5-1, to=4-2]
	\arrow["{\bu_9}"', dotted, no head, from=5-1, to=5-3]
	\arrow[from=5-3, to=4-4]
	\arrow["{\bu_{10}}"', dotted, no head, from=5-3, to=5-5]
	\arrow[from=5-5, to=4-6]
	\arrow["{\bu_{11}}"', dotted, no head, from=5-5, to=5-7]
	\arrow[from=5-7, to=4-8]
	\arrow["{\bu_{12}}"', dotted, no head, from=5-7, to=5-9]
	\arrow[from=7-5, to=4-6]
	\arrow["{\bu_1}", dotted, no head, from=7-5, to=7-7]
	\arrow[from=7-7, to=4-8]
\end{tikzcd}
\begin{tikzcd}[ampersand replacement=\&,column sep=tiny,row sep=scriptsize]
	\&\& \bf 7 \&\& \color{lightgray}8 \&\&\&\&\&\&\&\& \\
	\\
	\\
	\& \bf 3 \&\& 4 \&\& 5 \&\&\color{lightgray} 6 \\
	\bf 9 \&\& 10 \&\& 11 \&\& 12 \&\& \color{lightgray}13 \\
	\\
	\&\&\&\& \bf 1 \&\& \color{lightgray}2 \\
	\&\&\&\&\&\&\&\&\&\&\&\& {{}}
	\arrow["{\bu_7}", dotted, no head, from=1-3, to=1-5]
	\arrow[from=1-3, to=4-4]
	\arrow[from=1-5, to=4-6]
	\arrow[from=4-2, to=1-3]
	\arrow["{\bu_3}", dotted, no head, from=4-2, to=4-4]
	\arrow[from=4-2, to=5-3]
	\arrow[from=4-4, to=1-5]
	\arrow["{\bu_4}", dotted, no head, from=4-4, to=4-6]
	\arrow[from=4-4, to=5-5]
	\arrow[from=4-4, to=7-5]
	\arrow["{\bu_5}", dotted, no head, from=4-6, to=4-8]
	\arrow[from=4-6, to=5-7]
	\arrow[from=4-6, to=7-7]
	\arrow[from=4-8, to=5-9]
	\arrow[from=5-1, to=4-2]
	\arrow["{\bu_9}"', dotted, no head, from=5-1, to=5-3]
	\arrow[from=5-3, to=4-4]
	\arrow["{\bu_{10}}"', dotted, no head, from=5-3, to=5-5]
	\arrow[from=5-5, to=4-6]
	\arrow["{\bu_{11}}"', dotted, no head, from=5-5, to=5-7]
	\arrow[from=5-7, to=4-8]
	\arrow["{\bu_{12}}"', dotted, no head, from=5-7, to=5-9]
	\arrow[from=7-5, to=4-6]
	\arrow["{\bu_1}", dotted, no head, from=7-5, to=7-7]
	\arrow[from=7-7, to=4-8]
\end{tikzcd}
\caption{Auslander-Reiten quiver and labelling for two-term category of $A_4/\rad^3$ (Example~\ref{ex:a4rad})}\label{fig:a4radAR}
\end{figure}
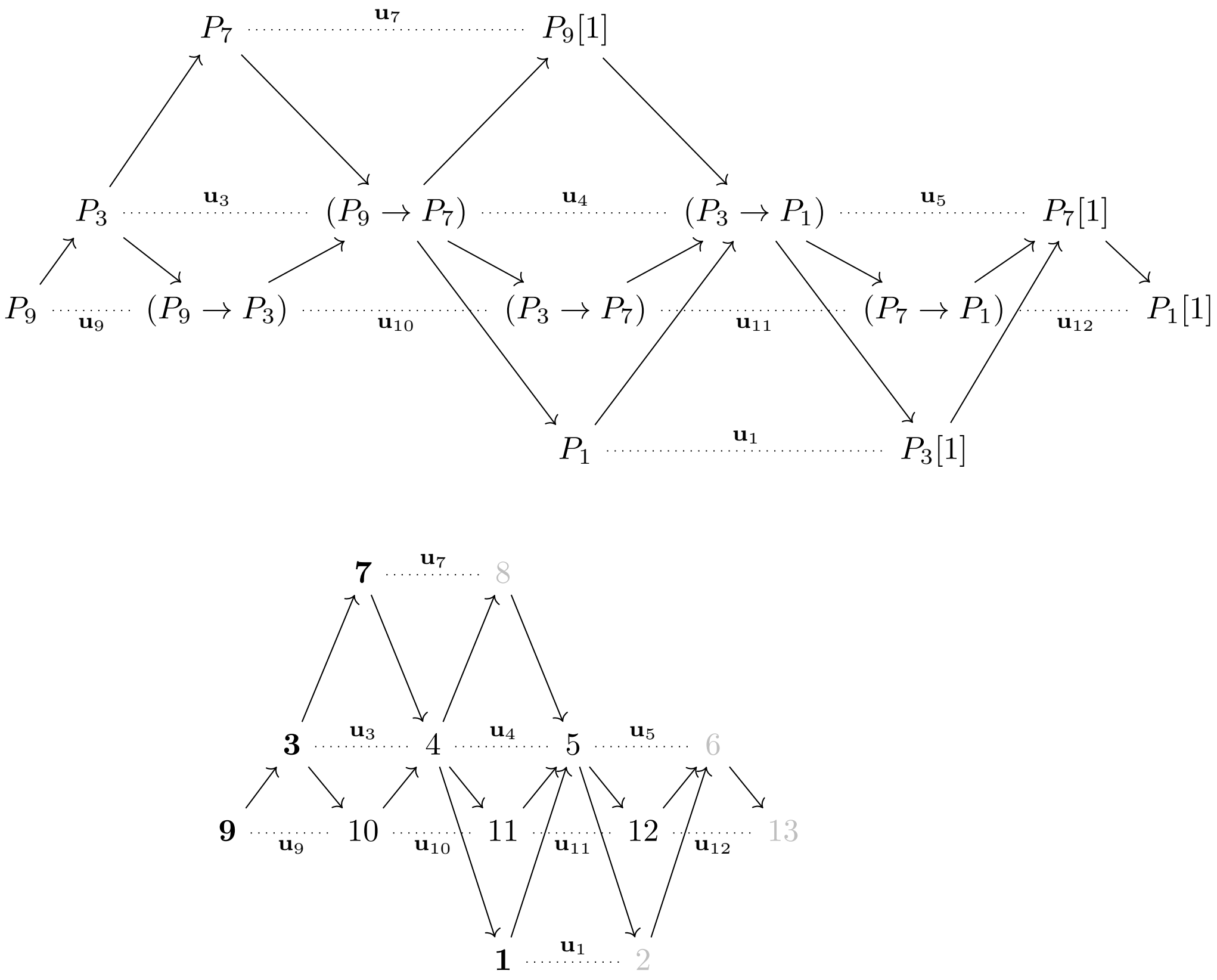

\begin{table}
      \begin{align*}
	      &\bu_{1}=e_{1}+e_{2}-e_{5}
	      &&\bu_{9}=e_{9}+e_{10}-e_{3}\\ 
	      &\bu_2=e_{2}+e_{3}-e_{6}-e_{9} 
	      &&\bu_{10}=e_{10}+e_{11}-e_{4}\\ 
	      &\bu_{3}=e_{3}+e_{4}-e_{7}-e_{10}
	      &&\bu_{11}=e_{11}+e_{12}-e_{5}\\
	      &\bu_{4}=e_{4}+e_{5}-e_{1}-e_{8}-e_{11}
	      &&\bu_{12}=e_{12}+e_{13}-e_{6}\\
	      &\bu_5=e_{5}+e_{6}-e_{2}-e_{12}\\
	      &\bu_6=e_{6}+e_{7}-e_{3}-e_{13}\\
	      &\bu_{7}=e_{7}+e_{8}-e_{4}
      \end{align*}
\caption{Elements of $\compat_\phi$ in Example~\ref{ex:a4rad}}\label{table:a4rad}

      \end{table}
The elements of $\compat_\phi$ are listed in Table~\ref{table:a4rad}.
It is straightforward to check that all elements of $\compat_\phi$ are strongly compatible.

One may compute e.g.~using \cite{iltenjsag} that for the universal compatible algebra associated to $\phi$ (and hence of $A$) we have
$\B(A)=\KK[\bt_1,\ldots,\bt_7,\bt_9,\bt_{10},\bt_{11}]$, and $\cS(A)$ is the quotient of $\B(A)[\bz]=\B(A)[\bz_1,\ldots,\bz_{13}]$ by
the ideal generated by the polynomials listed in Table~\ref{table:a4rad2}.

\begin{table}
  \[\begin{array}{ll}
   \bz_{12}\bz_{13}-\bt_{12}\bz_{6}&\bz_{5}\bz_{13}-\bt_{5}\bt_{12}\bz_{2}\\
      \bz_{1}\bz_{13}-\bt_{1}\bt_{5}\bt_{12}&\bz_{11}\bz_{12}-\bt_{11}\bz_{5}-\bt_{3}\bt_{6}\bt_{10}\bt_{12}\\
      \bz_{7}\bz_{12}-\bt_{6}\bt_{12}\bz_{3}-\bt_{4}\bt_{7}\bt_{11}\bz_{1}&\bz_{4}\bz_{12}-\bt_{4}\bt_{11}\bz_{1}\bz_{8}-\bt_{3}\bt_{6}\bt_{12}\bz_{10}\\
      \bz_{10}\bz_{11}-\bt_{10}\bz_{4}-\bt_{2}\bt_{5}\bt_{9}\bt_{11}&\bz_{6}\bz_{11}-\bt_{5}\bt_{11}\bz_{2}-\bt_{3}\bt_{6}\bt_{10}\bz_{13}\\
      \bz_{3}\bz_{11}-\bt_{3}\bt_{10}\bz_{7}-\bt_{2}\bt_{5}\bt_{11}\bz_{9}&\bz_{9}\bz_{10}-\bt_{9}\bz_{3}\\
      \bz_{5}\bz_{10}-\bt_{4}\bt_{10}\bz_{1}\bz_{8}-\bt_{2}\bt_{5}\bt_{9}\bz_{12}&\bz_{2}\bz_{10}-\bt_{2}\bt_{9}\bz_{6}-\bt_{1}\bt_{4}\bt_{10}\bz_{8}\\
      \bz_{8}\bz_{9}-\bt_{3}\bt_{7}\bt_{9}&\bz_{4}\bz_{9}-\bt_{3}\bt_{9}\bz_{7}\\
      \bz_{7}\bz_{8}-\bt_{7}\bz_{4}&\bz_{3}\bz_{8}-\bt_{3}\bt_{7}\bz_{10}\\
      \bz_{6}\bz_{7}-\bt_{6}\bz_{3}\bz_{13}-\bt_{1}\bt_{4}\bt_{5}\bt_{7}\bt_{11}&\bz_{5}\bz_{7}-\bt_{4}\bt_{7}\bz_{1}\bz_{11}-\bt_{2}\bt_{5}\bt_{6}\bt_{12}\bz_{9}\\
      \bz_{2}\bz_{7}-\bt_{2}\bt_{6}\bz_{9}\bz_{13}-\bt_{1}\bt_{4}\bt_{7}\bz_{11}&\bz_{5}\bz_{6}-\bt_{5}\bz_{2}\bz_{12}\\
      \bz_{4}\bz_{6}-\bt_{3}\bt_{6}\bz_{10}\bz_{13}-\bt_{1}\bt_{4}\bt_{5}\bt_{11}\bz_{8}&\bz_{1}\bz_{6}-\bt_{1}\bt_{5}\bz_{12}\\
      \bz_{4}\bz_{5}-\bt_{4}\bz_{1}\bz_{8}\bz_{11}-\bt_{2}\bt_{3}\bt_{5}\bt_{6}\bt_{9}\bt_{12}&\bz_{3}\bz_{5}-\bt_{2}\bt_{5}\bz_{9}\bz_{12}-\bt_{3}\bt_{4}\bt_{7}\bt_{10}\bz_{1}\\
      \bz_{3}\bz_{4}-\bt_{3}\bz_{7}\bz_{10}&\bz_{2}\bz_{4}-\bt_{1}\bt_{4}\bz_{8}\bz_{11}-\bt_{2}\bt_{3}\bt_{6}\bt_{9}\bz_{13}\\
      \bz_{2}\bz_{3}-\bt_{2}\bz_{6}\bz_{9}-\bt_{1}\bt_{3}\bt_{4}\bt_{7}\bt_{10}&\bz_{1}\bz_{2}-\bt_{1}\bz_{5}    
  \end{array}\]   
\caption{Syzygies for the universal compatible algebra in Example~\ref{ex:a4rad}}\label{table:a4rad2}
\end{table}

      Either from the universal compatible algebra and Remark~\ref{rem:onlyprimitive}, or directly from the definition, it is straightforward to check that the toric subsets of $\compat_\phi$ are the unions of $\{\bu_1,\bu_3,\bu_5,\bu_7,\bu_9,\bu_{12}\}$
      with
      \[
	      \{\bu_2,\bu_4,\bu_{11}\},\  \{\bu_4,\bu_{10},\bu_{11}\},\  \{\bu_{4},\bu_6,\bu_{10}\},\ \{\bu_2,\bu_6,\bu_{10}\},\ \{\bu_2,\bu_6,\bu_{11}\}.
      \]
      We conclude from Theorem~\ref{thm:pseudo} that up to isomorphism and taking opposites, there are at most five $\phi$-labeled algebras with the property that every almost-split conflation is a mutation conflation. The algebra $A$ corresponds to the toric set involving $\bu_4,\bu_{10},\bu_{11}$; that is precisely the canonical toric set of $A$.

      It turns out that all five of these toric sets are in fact Auslander-Reiten. Consider for example the toric set involving $\bu_2,\bu_4,\bu_{11}$. A pseudo Auslander-Reiten quiver for this toric set is pictured in Figure~\ref{fig:a4radAR2}, again with projective vertices in bold and injective vertices in gray.
      This is in fact the Auslander-Reiten quiver for $K^{[-1,0]}(\proj A')$, with $A'$ the path algebra with relations pictured in Figure~\ref{fig:philaba}.
Paths that compose to zero are denoted by the dashed gray arcs.

      In a similar fashion, one may check that the remaining three toric sets are also Auslander-Reiten. Corresponding path algebras with relations are pictured in the remaining subfigures of Figure~\ref{fig:philab}. To see the Auslander-Reiten quivers in these cases, see the discussion in Example~\ref{ex:a4radtilting}.
We thus conclude that, up to isomorphism and taking opposites, there are precisely five $\phi$-labeled algebras.
      \begin{figure}
\begin{tikzcd}[ampersand replacement=\&,column sep=.1cm,row sep=small]
	\& {{}} \&\color{lightgray} 8 \&\&\&\&\&\&\&\&\&\&\&\&\&\&\&\& \\
	\\
	\\
	{{}} \& 4 \&\& 5 \&\&\color{lightgray} 6 \&\& \bf 7 \&\&\color{lightgray} 8 \\
	{{}} \&\& 11 \&\& 12 \&\& \color{lightgray}13 \\
	\\
	\&\& \bf 1 \&\& 2 \&\& 3 \&\& 4 \&\& 5 \&\& \color{lightgray}6 \&\& \bf 7 \&\&\color{lightgray} 8 \\
	\&\&\&\&\& \bf 9 \&\&\color{lightgray} 10 \&\& \bf 11 \&\& 12 \&\&\color{lightgray} 13 \\
	\\
	\&\&\&\&\&\&\&\&\&\bf  1 \&\& 2 \&\& 3 \&\& 4 \&\& 5 \& {{}} \\
	\&\&\&\&\&\&\&\&\&\&\&\& \bf 9 \&\& \color{lightgray}10 \&\& \bf 11 \& {{}} \& {{}} \\
	\\
	\&\&\&\&\&\&\&\&\&\&\&\&\&\&\&\& \bf 1 \& {{}}
	\arrow[dotted, no head, from=1-2, to=1-3]
	\arrow[from=1-3, to=4-4]
	\arrow[dotted, no head, from=4-1, to=4-2]
	\arrow[from=4-2, to=1-3]
	\arrow["{\bu_{4}}", dotted, no head, from=4-2, to=4-4]
	\arrow[from=4-2, to=5-3]
	\arrow[from=4-2, to=7-3]
	\arrow["{\bu_5}", dotted, no head, from=4-4, to=4-6]
	\arrow[from=4-4, to=5-5]
	\arrow[from=4-4, to=7-5]
	\arrow[from=4-6, to=5-7]
	\arrow[from=4-6, to=7-7]
	\arrow["{\bu_7}", dotted, no head, from=4-8, to=4-10]
	\arrow[from=4-8, to=7-9]
	\arrow[from=4-10, to=7-11]
	\arrow[from=5-3, to=4-4]
	\arrow["{\bu_{11}}"', dotted, no head, from=5-3, to=5-5]
	\arrow[from=5-5, to=4-6]
	\arrow["{\bu_{12}}"', dotted, no head, from=5-5, to=5-7]
	\arrow[from=7-3, to=4-4]
	\arrow["{\bu_1}", dotted, no head, from=7-3, to=7-5]
	\arrow[from=7-5, to=4-6]
	\arrow["{\bu_2}", dotted, no head, from=7-5, to=7-7]
	\arrow[from=7-5, to=8-6]
	\arrow[from=7-7, to=4-8]
	\arrow["{\bu_3}", dotted, no head, from=7-7, to=7-9]
	\arrow[from=7-7, to=8-8]
	\arrow[from=7-9, to=4-10]
	\arrow["{\bu_4}", dotted, no head, from=7-9, to=7-11]
	\arrow[from=7-9, to=8-10]
	\arrow[from=7-9, to=10-10]
	\arrow["{\bu_5}", dotted, no head, from=7-11, to=7-13]
	\arrow[from=7-11, to=8-12]
	\arrow[from=7-11, to=10-12]
	\arrow[from=7-13, to=8-14]
	\arrow[from=7-13, to=10-14]
	\arrow["{\bu_7}", dotted, no head, from=7-15, to=7-17]
	\arrow[from=7-15, to=10-16]
	\arrow[from=7-17, to=10-18]
	\arrow[from=8-6, to=7-7]
	\arrow["{\bu_9}"', dotted, no head, from=8-6, to=8-8]
	\arrow[from=8-8, to=7-9]
	\arrow[from=8-10, to=7-11]
	\arrow["{\bu_{11}}"', dotted, no head, from=8-10, to=8-12]
	\arrow[from=8-12, to=7-13]
	\arrow["{\bu_{12}}"', dotted, no head, from=8-12, to=8-14]
	\arrow[from=10-10, to=7-11]
	\arrow["{\bu_1}", dotted, no head, from=10-10, to=10-12]
	\arrow[from=10-12, to=7-13]
	\arrow["{\bu_2}", dotted, no head, from=10-12, to=10-14]
	\arrow[from=10-12, to=11-13]
	\arrow[from=10-14, to=7-15]
	\arrow["{\bu_3}", dotted, no head, from=10-14, to=10-16]
	\arrow[from=10-14, to=11-15]
	\arrow[from=10-16, to=7-17]
	\arrow["{\bu_4}", dotted, no head, from=10-16, to=10-18]
	\arrow[from=10-16, to=11-17]
	\arrow[from=10-16, to=13-17]
	\arrow[dotted, no head, from=10-18, to=10-19]
	\arrow[from=11-13, to=10-14]
	\arrow["{\bu_9}"', dotted, no head, from=11-13, to=11-15]
	\arrow[from=11-15, to=10-16]
	\arrow[from=11-17, to=10-18]
	\arrow[dotted, no head, from=11-17, to=11-19]
	\arrow[from=13-17, to=10-18]
	\arrow[dotted, no head, from=13-17, to=13-18]
\end{tikzcd}
  \caption{Pseudo Auslander-Reiten quiver for Example~\ref{ex:a4rad}}\label{fig:a4radAR2}
    \end{figure}
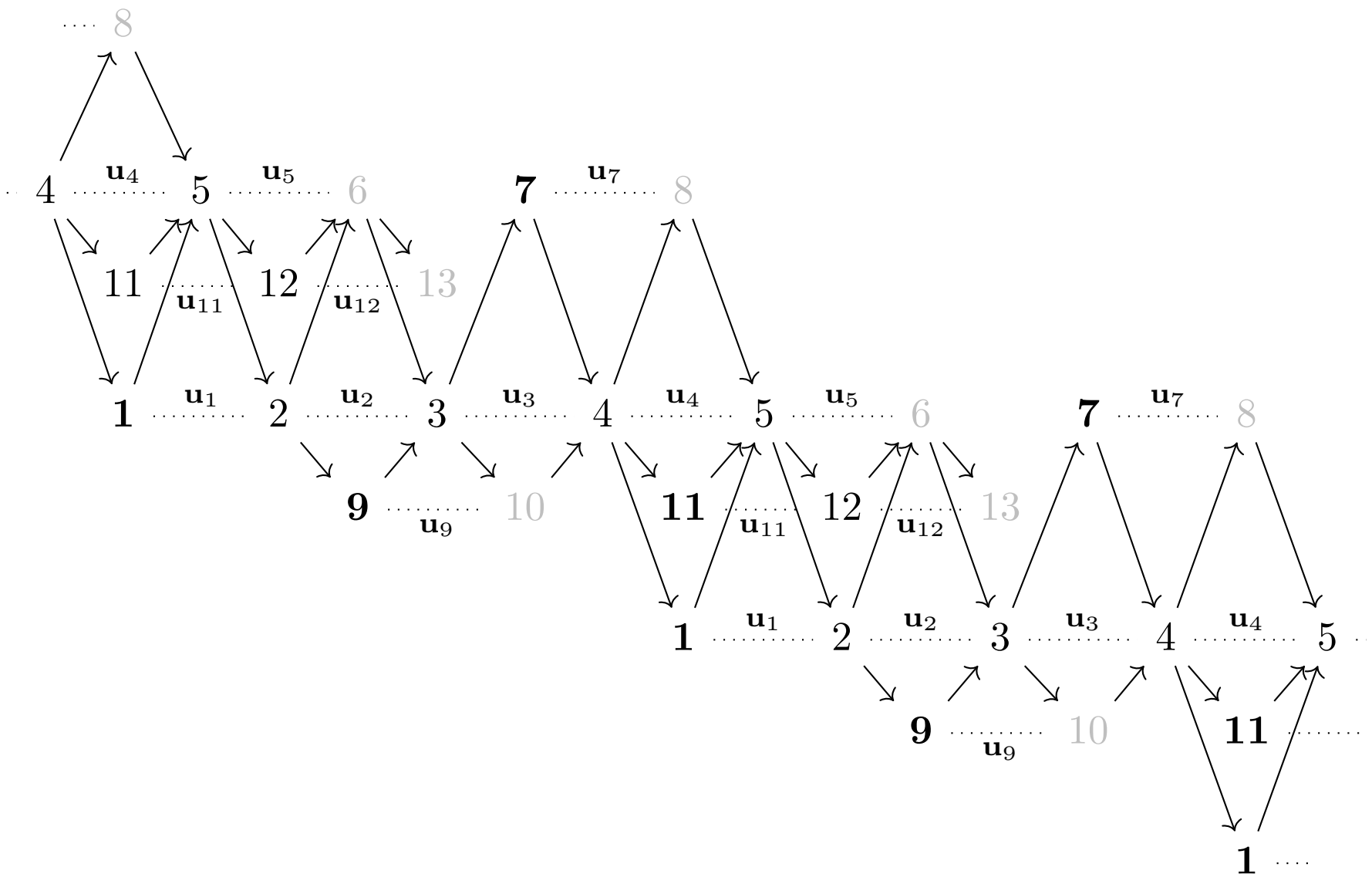

    \begin{figure}
	    \begin{subfigure}[t]{0.45\textwidth}
\center
\begin{tikzcd}[ampersand replacement=\&,column sep=.5cm, row sep=.5cm,
 execute at end picture={
	 \centerarc[gray,densely dashed](\tikzcdmatrixname-1-1)(-45:0:.6)
	 \centerarc[gray,densely dashed](\tikzcdmatrixname-1-3)(225:180:.6)
	 \centerarc[gray,densely dashed](\tikzcdmatrixname-2-2)(45:135:.5)
	 \centerarc[gray,densely dashed](\tikzcdmatrixname-2-2)(270:135:.3)
  }
	]
	9 \&\& 11 \\
	\& 7 \\
	\& 1
	\arrow["b", from=1-1, to=1-3]
	\arrow["c", from=1-3, to=2-2]
	\arrow["a", from=2-2, to=1-1]
	\arrow["d", from=3-2, to=2-2]
\end{tikzcd}\\
$ab=bc=ca=da=0$
\caption{}\label{fig:philaba}
\end{subfigure}
	    \begin{subfigure}[t]{0.45\textwidth}
\center
\begin{tikzcd}[ampersand replacement=\&,column sep=.5cm, row sep=.5cm,
         execute at end picture={
	 \centerarc[gray,densely dashed](\tikzcdmatrixname-1-1)(-45:0:.6)
	 \centerarc[gray,densely dashed](\tikzcdmatrixname-1-3)(225:180:.6)
	 \centerarc[gray,densely dashed](\tikzcdmatrixname-2-2)(45:135:.5)
	 \centerarc[gray,densely dashed](\tikzcdmatrixname-2-2)(45:-90:.3)
  }
	]
	12 \&\& 1 \\
	\& 3 \\
	\& 9
	\arrow["b", from=1-1, to=1-3]
	\arrow["c", from=1-3, to=2-2]
	\arrow["a", from=2-2, to=1-1]
	\arrow["d", from=2-2, to=3-2]
\end{tikzcd}\\
	$ab=bc=ca=cd=0$
	\caption{}
\end{subfigure}
	    \begin{subfigure}[t]{0.45\textwidth}
		    \center
\begin{tikzcd}[ampersand replacement=\&,column sep=.5cm, row sep=.5cm,
execute at end picture={
	 \centerarc[gray,densely dashed](\tikzcdmatrixname-1-2)(270:180:.4)
  }
	]
	1 \& 5 \& 12 \\
	\& 9
	\arrow["a"', from=1-2, to=1-1]
	\arrow["b"', from=1-3, to=1-2]
	\arrow["c"', from=2-2, to=1-2]
\end{tikzcd}\\
	$ca=0$
	\caption{}
\end{subfigure}
	    \begin{subfigure}[t]{0.45\textwidth}
		    \center
\begin{tikzcd}[ampersand replacement=\&,column sep=.5cm, row sep=.5cm,
	execute at end picture={
	 \centerarc[gray,densely dashed](\tikzcdmatrixname-1-2)(270:180:.4)
  }
]
	9 \& 5 \& 11 \\
	\& 1
	\arrow["a", from=1-1, to=1-2]
	\arrow["b", from=1-2, to=1-3]
	\arrow["c", from=1-2, to=2-2]
\end{tikzcd}\\
$ac=0$
	\caption{}
\end{subfigure}
\caption{Other $\phi$-labeled algebras for Example~\ref{ex:a4rad}}\label{fig:philab}
    \end{figure}
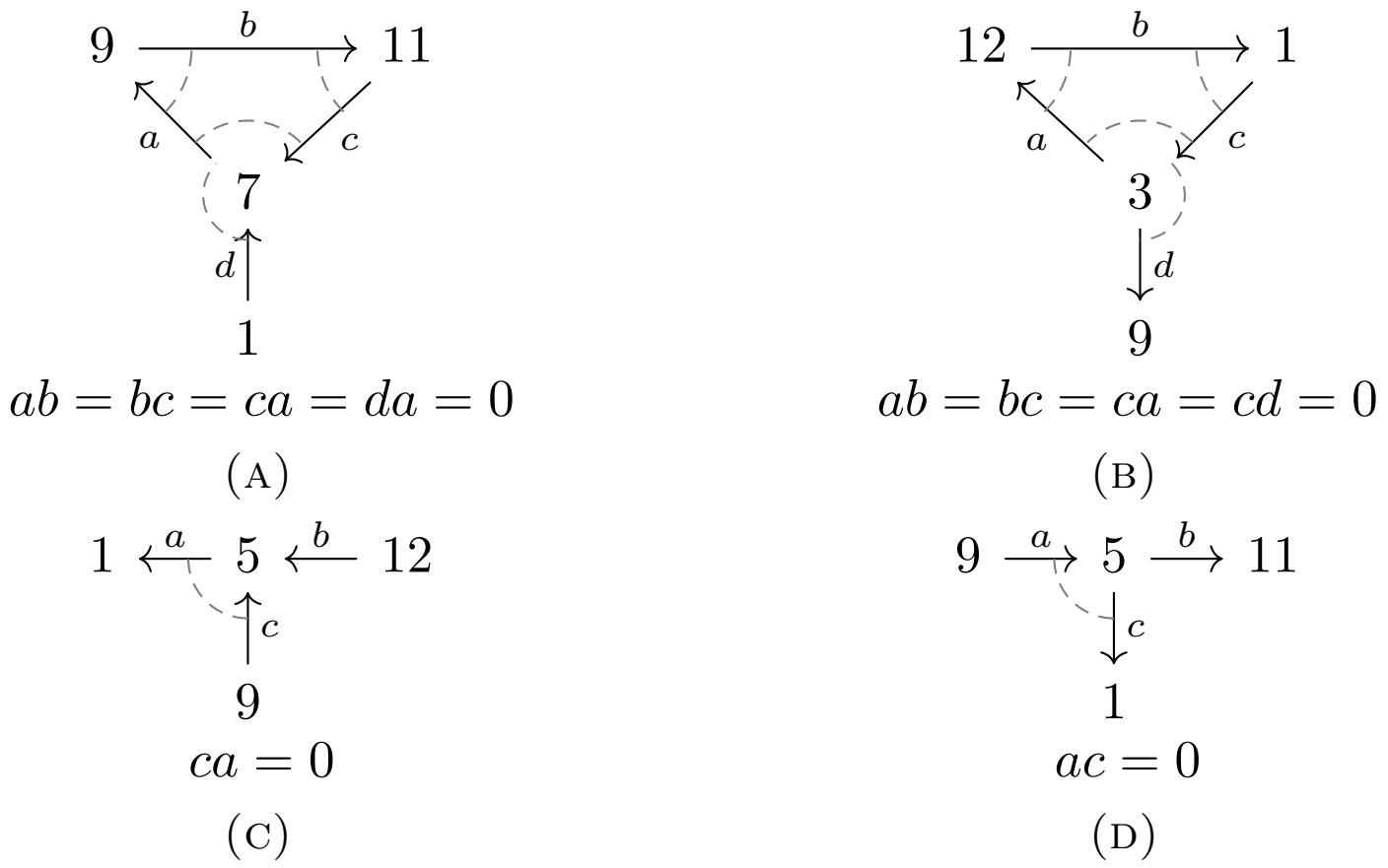

\end{ex}

\subsection{Towards generalized cluster-tilting}\label{sec:pseudocluster}
Fix a flag complex $\Delta$ that is a sphere, and let $\phi$ be a compatibility pairing.
Given two basic $\phi$-labeled algebras $A$ and $A'$, is it possible to construct $A$ via some kind of (generalized) tilting  on $A'$? We believe that this is too much to ask in general, but we are able to prove some results in this direction.

Of course, we can reconstruct any basic algebra $A$ itself as the opposite of the endomorphism algebra of $A$. 
Hence, we can reconstruct $A$ by from $\Hom_A(P,P')$ as $P,P'$ range over all indecomposable projectives in $\Mod A$.
If we are only interested in the dimensions of these spaces of homomorphisms, it turns out that, apart from the compatibility pairing $\phi$ and the labelling $\rho:\Delta(A)\to \Delta$, we only need to know how Auslander-Reiten translation acts in $K^{[-1,0]}(\proj A)$:
\begin{prop}
Let $(A,\rho)$ be a $\phi$-labeled algebra and let $\tau_A$ denote Auslander-Reiten translation in $K^{[-1,0]}(\proj A)$. Then for indecomposable projective modules $P,P'\in \Mod A$, we have
\[
	\dim_\KK \Hom_A(P,P')=\phi(\rho(P),\rho(\tau_A^{-1} P')).
\]
\end{prop}
\begin{proof}
We have
\begin{align*}
	\dim_\KK \Hom_A(P,P')&=\dim_\KK\Hom(\tau_A^{-1}P',P[1])\\
	&=\dim_\KK\Hom(\tau_A^{-1}P',P[1])+\dim_\KK\Hom(P,\tau_A^{-1}P'[1])\\
	&=\phi(\rho(P),\rho(\tau_A^{-1} P')).
\end{align*}
with the first equality following 
from \eqref{eqn:homtau}
and the second equality following from $\Hom(P,\tau_A^{-1}P'[1])=0$ since $P$ is projective.
\end{proof}

The model situation for a close connection between two $\phi$-labeled algebras $A,A'$ occurs in the situation of cluster-tilted algebras of finite cluster type, where both $A,A'$ occur as endomorphism algebras of objects in the same category, see \S\ref{sec:cluster-tilted}. In the following, we generalize this to LRD algebras that are not necessarily cluster-tilted.

\begin{defn}
	Let $\Omega\subseteq \compat_\phi$ be a set that is maximal with respect to the property of being pseudo Auslander-Reiten, and choose orientations of its meshes as in Definition~\ref{defn:pseudo}. Let $\Gamma(\Omega)$ be the associated pseudo Auslander-Reiten quiver. The \emph{pseudo cluster category} $\C_\Omega$ for $\Omega$ with this choice of orientations is defined to be the \emph{mesh category}\footnote{cf.~\cite[\S I.5.6]{happel}} of $\Gamma(\Omega)$, that is, objects are the vertices of $\Gamma(\Omega)$, and morphisms are paths in $\Gamma(\Omega)$ subject to the relations that for any oriented mesh, the sum of the paths from source to sink is zero.
The \emph{fixed injectives} of $\C_\Omega$ are simply the injective or projective vertices of $\Gamma(\Omega)$.

A \emph{basic cluster-tilting object} $T$ in $\C_\Omega$ is a basic object of the pseudo cluster category such that the corresponding vertices of $\Gamma(\Omega)$
are precisely the projective vertices for a pseudo Auslander-Reiten subquiver of $\Gamma(\Omega)$ coming from an Auslander-Reiten toric subset $\Omega'$ of $\Omega$.
Notice that any such $T$ includes the fixed projectives as summands.
\end{defn}

\begin{thm}\label{thm:pseudocluster}
Let $\Omega\subseteq \compat_\phi$ be maximal pseudo Auslander-Reiten, and fix a choice of orientations of its meshes. Let $I$ be the direct sum of the fixed injectives of $\C_\Omega$, and let $T$ be any basic cluster-tilting object in the pseudo cluster category $\C_\Omega$. 
\begin{enumerate}
	\item\label{claim:tiltingone} The algebra
\[
	A_T=\End_{\C_\Omega}(T)^\op
\]
is a $\phi$-labeled basic LRD algebra satisfying that every almost-split conflation in the category $K^{[-1,0]}(\proj A_T)$ is a mutation conflation.
\item\label{claim:tiltingtwo} The category $\Mod A_T$ is equivalent to the quotient of $\C_\Omega$ by the summands of $\tau(T)\oplus I$.
\item\label{claim:tiltingthree} We have that $T$ satisfies $\Hom_{\C_\Omega}(T,\tau (T)\oplus I)=0$.
	\end{enumerate}
	Furthermore, every $\phi$-labeled basic LRD algebra satisfying that every almost-split conflation is a mutation is isomorphic to an algebra of the form $A_T$ for some choice of $\Omega$, orientation of its meshes, and choice of basic cluster-tilting object $T$.
\end{thm}

\begin{proof}
	Fix a basic cluster-tilting object $T$. By definition of cluster-tilting objects in $\C_\Omega$ and Theorem~\ref{thm:pseudo}, there exists a basic LRD algebra $A$ such that $\widetilde\Gamma(A)$ is a subquiver of $\Gamma(\Omega)$, and the projective vertices of $\widetilde\Gamma(A)$ are precisely the summands of $T$. Moreover, every almost-split conflation in $K^{[-1,0]}(\proj A)$ is a mutation conflation.

	By construction, the summands of $\tau T$ are precisely the injectives in $\widetilde\Gamma(A)$ that are not fixed injectives of $C_\Omega$.
Moreover, $\Gamma(\Omega)$ differs from $\widetilde\Gamma(A)$ only by adding meshes whose sources are elements of $\tau T$.
Since $\Omega$ is pseudo Auslander-Reiten, this means that the only arrows belonging to $\Gamma(\Omega)$ not belonging to $\widetilde\Gamma(A)$ are arrows whose source is an injective object in $\widetilde\Gamma(A)$.

The ring $\End_{\C_\Omega}(T)$ is naturally isomorphic to the endomorphism ring of $T$ in the mesh category of $\Gamma(A)$. Indeed, this follows from the fact that in $K^{[-1,0]}(\proj A)$, there are no morphisms from projective to injective objects, and by the discussion above, any irreducible morphism in $\C_\Omega$ that did not exist in $K^{[-1,0]}(\proj A)$ has an injective object of $K^{[-1,0]}(\proj A)$ as its domain.
Since $A$ is representation finite, the mesh category of $\Gamma(A)$ is equivalent to $\Mod A$ (\cite{standard}), hence we obtain
\[\End_{\C_\Omega}(T)=
\End_{\Mod A}(T)
\]
where on the right we are viewing $T$ as the direct sum of the indecomposable projectives in $A$.
Taking opposites and using that $A$ is basic, we obtain $A_T=A$, showing claim \eqref{claim:tiltingone} of the theorem.

As noted above, the category $\Mod A$ is equivalent to the mesh category of $\Gamma(A)$, but this is equal to the mesh category of $\widetilde\Gamma(A)$ quotiented by the injective objects of $\widetilde\Gamma(A)$, i.e.~ by $\tau (T)\oplus I$. Again, the only irreducible morphisms in $\C_\Omega$ not in the mesh category of $\widetilde\Gamma(A)$ have an element of $\tau (T)$ or $I$ as their domain, hence the quotient of $\C_\Omega$ by the summands of $\tau (T)\oplus I$ agrees with $\Mod A$, showing claim \eqref{claim:tiltingtwo}.

For claim \eqref{claim:tiltingthree}, we already noted in $K^{[-1,0]}(\proj A)$, there are no maps from an indecomposable projective (i.e. a summand of $T$) to an indecomposable injective (i.e. a summand of $\tau(T)\oplus I$). In $\C_\Omega$, the only extra maps we added factor through $\tau(T)\oplus I$, and the claim follows.

For the final claim of the theorem, fix any $\phi$-labeled basic LRD algebra $A$ where very almost-split conflation is a mutation. Then by Theorem~\ref{thm:pseudo}, $\Omega_A$ is pseudo Auslander-Reiten and contained in $\compat_\phi$. Taking $\Omega$ to be any maximal pseudo Auslander-Reiten subset of $\compat_\phi$ containing $\Omega_A$, and choosing orientations compatible with $\Gamma(A)$, we obtain a pseudo cluster category $\C_\Omega$ such that the indecomposable projectives of $A$ are a cluster-tilting object $T$ satisfying $A_T=A$.
\end{proof}

\begin{ex}\label{ex:clustercluster}
	The motivating example for a pseudo cluster category is the cluster category of a connected Dynkin quiver $Q$. 
Let $\Delta$ be the cluster complex for $\A(Q)$, and $\phi$ the compatibility pairing coming from the compatibility degree. Suppose that $Q$ is not of type $A_1$.
Then the entire set $\Omega=\compat_\phi$ is pseudo Auslander-Reiten, and the cluster category $\C_Q$ is equivalent to $\C_{\compat_\phi}$.\footnote{We choose the orientation of the meshes consistent with the Auslander-Reiten quiver $\Gamma(\KK Q)$.} Indeed, every Auslander-Reiten translation in $\C_Q$ appears as an Auslander-Reiten translation in $K^{[-1,0]}(\proj A)$ for some cluster-tilted algebra $A_T$, and hence the $\ZZ^\V$-degree of the corresponding almost-split conflation belongs to $\Omega$ by Theorem~\ref{thm:toricdegen} and Lemma~\ref{lemma:clustermutation}. It follows from Theorem~\ref{thm:clustercase} that every element of $\Omega$ arises this way. Thus, the Auslander-Reiten quiver of $\C_Q$ agrees with $\Gamma(\Omega)$. Finally, by \cite{cluster_cats}, $\C_Q$ is equivalent to its mesh category, hence to $\C_{\compat_\phi}$.

Under the above equivalence, basic cluster-tilting objects of $\C_Q$ agree with basic cluster-tilting objects of $\C_{\compat_\phi}$. Furthermore, any basic object $T$ of $\C_\Omega$ that is maximal with respect to the  condition $\Hom_{\C_{\Omega}}(T,\tau(T))=0$ is cluster-tilting.
\end{ex}

In general, we cannot expect that all of $\compat_\phi$ is pseudo Auslander-Reiten, in which case there will be multiple choices for pseudo cluster categories for $\phi$-labeled algebras; see Example~\ref{ex:introex}. However, there are interesting non-cluster-tilting examples where there is still just a single pseudo cluster category:

\begin{ex}\label{ex:a4radtilting}
	We let $\Delta$ and $\phi$ be as in Example~\ref{ex:a4rad}. This is the case of an algebra of type $A_4$ modulo the cube of the radical ideal. It is straightforward to check that the entire set $\compat_\phi$ is pseudo Auslander-Reiten, cf.~Example~\ref{ex:a4rad}. The resulting pseudo Auslander-Reiten quiver (with orientation consistent with the algebra $A$ from Example~\ref{ex:a4rad}) is pictured in Figure~\ref{fig:pseudocluster}.
	The fixed projectives are in bold, the fixed injectives in gray, and the non-fixed projectives that belong to a basic cluster-tilting object are in blue. Any basic cluster-tilting object $T$ has two indecomposable objects in addition to the fixed projectives; these pairs are exactly the edges pictured in Figure~\ref{fig:pseudoclusterpentagram}. The complex pictured there is in fact exactly the link of $\{1,9\}$ in $\Delta$.

	The algebras $A_T$ resulting from the basic cluster-tilting objects $T$ are exactly the path algebras with relations  from Example~\ref{ex:a4rad} pictured in Figures~\ref{fig:a4rad} and \ref{fig:philab}.
	In particular, we can view all of the Auslander-Reiten quivers for the two-term categories of those algebras as subquivers of the quiver $\Gamma(\compat_\phi)$ depicted in Figure~\ref{fig:pseudocluster}.

	This example shares two notable features with the classical cluster-tilted case. Firstly, the entire set $\compat_\phi$ is pseudo Auslander-Reiten, so hence every $\phi$-labeled algebra with every almost-split conflation a mutation is of the form $A_T$ (up to isomorphism and opposites).
	Secondly, the basic cluster-tilting objects $T$ in this example are characterized by the following three properties: $T$ is a basic object with $\dim \Delta+1$ summands, it contains the fixed projectives, and $\Hom_{\C_\Omega}(T,\tau(T)\oplus I)=0$.
\end{ex}
	\begin{figure}
\begin{tikzcd}[ampersand replacement=\&, column sep=.1cm, row sep=small]
	\& {{}} \& \color{lightgray} 8 \&\&\&\&\&\&\&\&\&\&\&\&\&\&\&\& \\
	\\
	\\
	{{}} \& 4 \&\&\color{blue} 5 \&\& 6 \&\& \color{blue} 7 \&\& \color{lightgray}8 \\
	{{}} \&\& \color{blue}11 \&\& \color{blue}12 \&\& \color{lightgray}13 \\
	\\
	\&\& \bf 1 \&\& 2 \&\&\color{blue} 3 \&\& 4 \&\&\color{blue} 5 \&\& 6 \&\& \color{blue}7 \&\& \color{lightgray}8 \\
	\&\&\&\&\&  \bf 9 \&\& 10 \&\& \color{blue}11 \&\& \color{blue}12 \&\& \color{lightgray}13 \\
	\\
	\&\&\&\&\&\&\&\&\&  \bf 1 \&\& 2 \&\& \color{blue}3 \&\& 4 \&\&\color{blue} 5 \& {{}} \\
	\&\&\&\&\&\&\&\&\&\&\&\&  \bf 9 \&\& 10 \&\& \color{blue}11 \& {{}} \& {{}} \\
	\\
	\&\&\&\&\&\&\&\&\&\&\&\&\&\&\&\& \bf 1 \& {{}}
	\arrow[dotted, no head, from=1-2, to=1-3]
	\arrow[from=1-3, to=4-4]
	\arrow[dotted, no head, from=4-1, to=4-2]
	\arrow[from=4-2, to=1-3]
	\arrow["{\bu_{4}}", dotted, no head, from=4-2, to=4-4]
	\arrow[from=4-2, to=5-3]
	\arrow[from=4-2, to=7-3]
	\arrow["{\bu_5}", dotted, no head, from=4-4, to=4-6]
	\arrow[from=4-4, to=5-5]
	\arrow[from=4-4, to=7-5]
	\arrow["{\bu_6}", dotted, no head, from=4-6, to=4-8]
	\arrow[from=4-6, to=5-7]
	\arrow[from=4-6, to=7-7]
	\arrow["{\bu_7}", dotted, no head, from=4-8, to=4-10]
	\arrow[from=4-8, to=7-9]
	\arrow[from=4-10, to=7-11]
	\arrow[dotted, no head, from=5-1, to=5-3]
	\arrow[from=5-3, to=4-4]
	\arrow["{\bu_{11}}"', dotted, no head, from=5-3, to=5-5]
	\arrow[from=5-5, to=4-6]
	\arrow["{\bu_{12}}"', dotted, no head, from=5-5, to=5-7]
	\arrow[from=5-7, to=4-8]
	\arrow[from=7-3, to=4-4]
	\arrow["{\bu_1}", dotted, no head, from=7-3, to=7-5]
	\arrow[from=7-5, to=4-6]
	\arrow["{\bu_2}", dotted, no head, from=7-5, to=7-7]
	\arrow[from=7-5, to=8-6]
	\arrow[from=7-7, to=4-8]
	\arrow["{\bu_3}", dotted, no head, from=7-7, to=7-9]
	\arrow[from=7-7, to=8-8]
	\arrow[from=7-9, to=4-10]
	\arrow["{\bu_4}", dotted, no head, from=7-9, to=7-11]
	\arrow[from=7-9, to=8-10]
	\arrow[from=7-9, to=10-10]
	\arrow["{\bu_5}", dotted, no head, from=7-11, to=7-13]
	\arrow[from=7-11, to=8-12]
	\arrow[from=7-11, to=10-12]
	\arrow["{\bu_6}", dotted, no head, from=7-13, to=7-15]
	\arrow[from=7-13, to=8-14]
	\arrow[from=7-13, to=10-14]
	\arrow["{\bu_7}", dotted, no head, from=7-15, to=7-17]
	\arrow[from=7-15, to=10-16]
	\arrow[from=7-17, to=10-18]
	\arrow[from=8-6, to=7-7]
	\arrow["{\bu_9}"', dotted, no head, from=8-6, to=8-8]
	\arrow[from=8-8, to=7-9]
	\arrow["{\bu_{10}}"', dotted, no head, from=8-8, to=8-10]
	\arrow[from=8-10, to=7-11]
	\arrow["{\bu_{11}}"', dotted, no head, from=8-10, to=8-12]
	\arrow[from=8-12, to=7-13]
	\arrow["{\bu_{12}}"', dotted, no head, from=8-12, to=8-14]
	\arrow[from=8-14, to=7-15]
	\arrow[from=10-10, to=7-11]
	\arrow["{\bu_1}", dotted, no head, from=10-10, to=10-12]
	\arrow[from=10-12, to=7-13]
	\arrow["{\bu_2}", dotted, no head, from=10-12, to=10-14]
	\arrow[from=10-12, to=11-13]
	\arrow[from=10-14, to=7-15]
	\arrow["{\bu_3}", dotted, no head, from=10-14, to=10-16]
	\arrow[from=10-14, to=11-15]
	\arrow[from=10-16, to=7-17]
	\arrow["{\bu_4}", dotted, no head, from=10-16, to=10-18]
	\arrow[from=10-16, to=11-17]
	\arrow[from=10-16, to=13-17]
	\arrow[dotted, no head, from=10-18, to=10-19]
	\arrow[from=11-13, to=10-14]
	\arrow["{\bu_9}"', dotted, no head, from=11-13, to=11-15]
	\arrow[from=11-15, to=10-16]
	\arrow["{\bu_{10}}"', dotted, no head, from=11-15, to=11-17]
	\arrow[from=11-17, to=10-18]
	\arrow[dotted, no head, from=11-17, to=11-19]
	\arrow[from=13-17, to=10-18]
	\arrow[dotted, no head, from=13-17, to=13-18]
\end{tikzcd}
\caption{Pseudo Auslander-Reiten quiver $\Gamma(\compat_\phi)$ in Example~\ref{ex:a4radtilting}}\label{fig:pseudocluster}
	\end{figure}
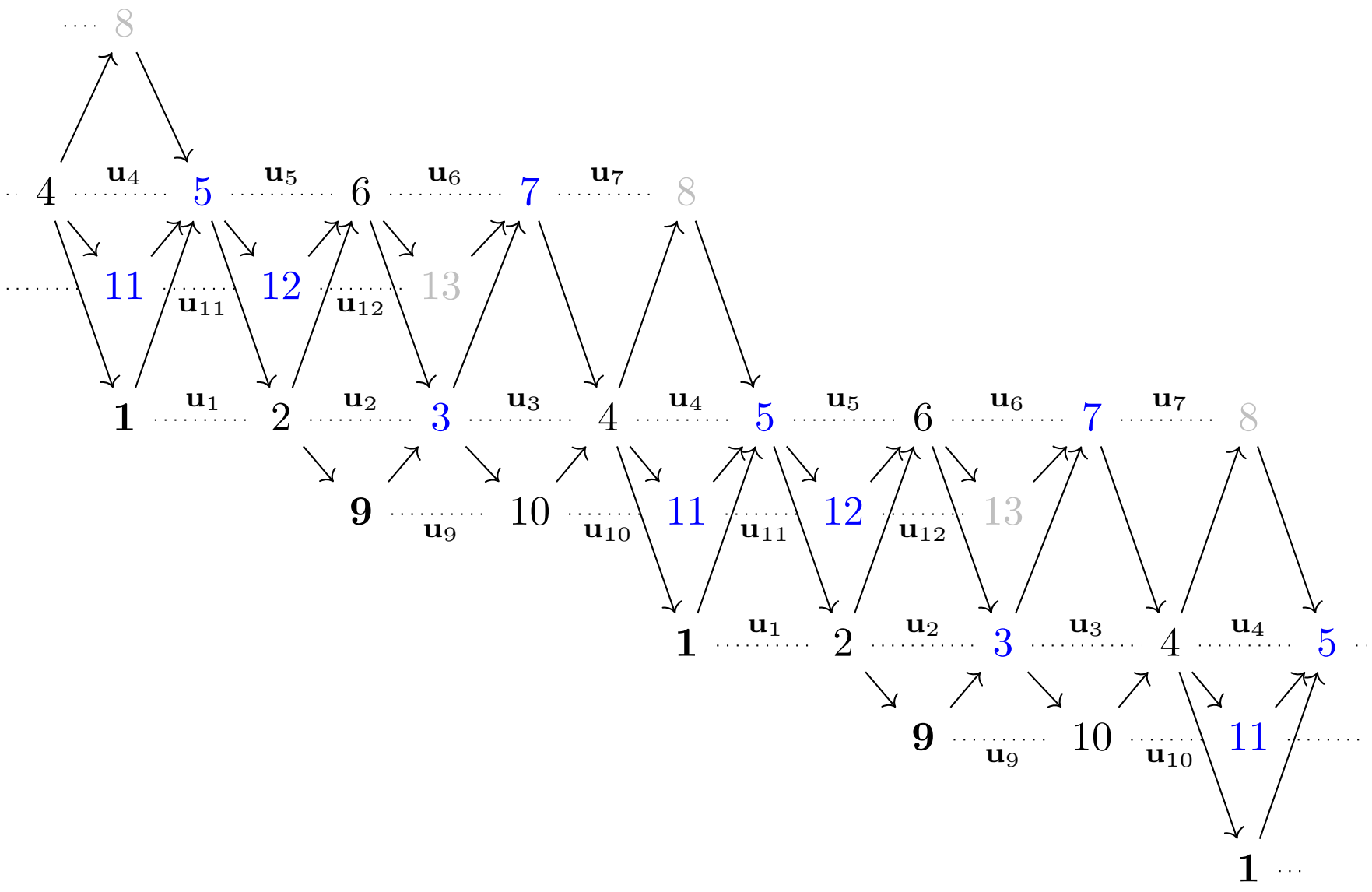
	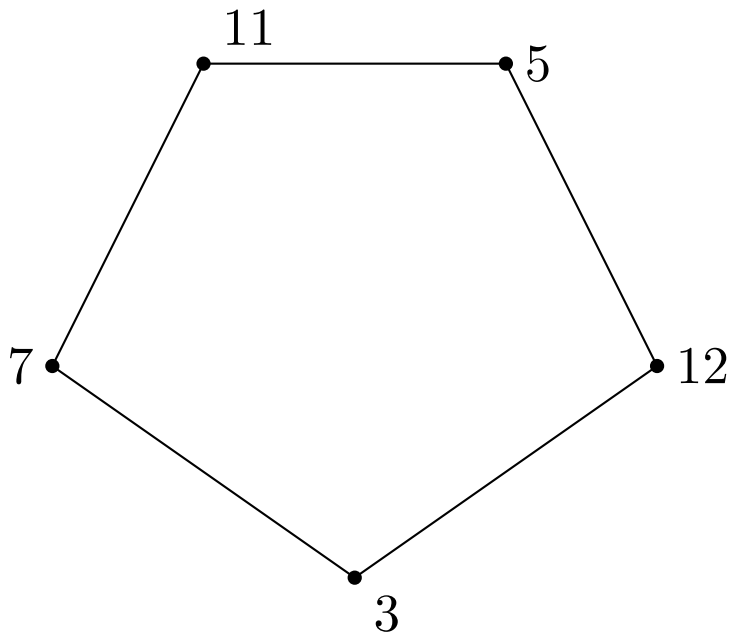
\begin{figure}
\begin{tikzpicture}[scale=2]
		\draw (-.5,1) -- (-1,0) -- (0,-.7) -- (1,0) -- (.5,1) -- (-.5,1);
		\draw[fill] (-.5,1) circle [radius=0.02] node[above right] {$11$}; 
		\draw[fill] (.5,1) circle [radius=0.02] node[right] {$5$}; 
		\draw[fill] (-1,0) circle [radius=0.02] node[left] {$7$}; 
		\draw[fill] (1,0) circle [radius=0.02] node[right] {$12$}; 
		\draw[fill] (0,-.7) circle [radius=0.02] node[below right] {$3$}; 
	\end{tikzpicture}
	\caption{Non-fixed projectives in basic cluster-tilting objects for Example~\ref{ex:a4radtilting}}	\label{fig:pseudoclusterpentagram}
	\end{figure}

\bibliographystyle{alpha}
\bibliography{paper1.bib}

\end{document}